\documentclass[11pt]{amsart}
\usepackage{amssymb,latexsym,amsmath,amsfonts}
\usepackage[mathscr]{eucal}
\usepackage{enumitem}
\usepackage[usenames]{color}
\usepackage{tikz}
\usepackage[colorlinks=true,linkcolor=blue,citecolor=blue,urlcolor=blue]{hyperref}

\allowdisplaybreaks
\numberwithin{equation}{section}
\theoremstyle{definition}
\newtheorem{definition}{Definition}[section]
\newtheorem{example}[definition]{Example}

\theoremstyle{remark}
\newtheorem{remark}[definition]{Remark}

\theoremstyle{plain}
\newtheorem{proposition}[definition]{Proposition}
\newtheorem{theorem}[definition]{Theorem}
\newtheorem{lemma}[definition]{Lemma}
\newtheorem{result}[definition]{Result}
\newtheorem{corollary}[definition]{Corollary}
\newtheorem*{resultstar}{Result}

\newcommand{\unitdisk}{\mathbb{D}}
\newcommand{\ball}{\mathbb{B}}

\newcommand{\koba}{\mathsf{k}}
\newcommand{\dkoba}{\kappa}

\newcommand{\rprt}{\mathsf{Re}}
\newcommand{\iprt}{\mathsf{Im}}
\newcommand{\distance}{\mathrm{dist}}

\newcommand{\Dini}{\mathrm{Dini}}

\newcommand*{\defeq}{\mathrel{\vcenter{\baselineskip0.5ex \lineskiplimit0pt \hbox{\scriptsize.}\hbox{\scriptsize.}}}=}

\newcommand{\gromov}[3]{(#1 | #2)_{#3}}
\newcommand{\mgromov}[3]{(#1 | #2)^{\prime}_{#3}}

\newcommand{\hol}{\mathcal{O}}

\newcommand{\C}{\mathbb{C}}
\newcommand{\R}{\mathbb{R}}

\begin{document}
\title{Bi-H\"older extensions of quasi-isometries of invariant metrics}

\author{Amar Deep Sarkar}

\address{ADS: School of Basic Sciences, Indian Institute of Technology Bhubaneswar, Argul, Khordha, Odisha 752050, India}
\email{amar@iitbbs.ac.in}



\begin{abstract}
In this paper, we show that isometries with respect to invariant metrics between bounded $m$-convex domains extend to bi-H\"older continuous maps up to the boundary, without any boundary regularity assumption. This follows from a more general result regarding the extension of quasi-isometries of the Kobayashi distance between $m$-convexifiable domains. We also prove H\"older and bi-H\"older extension of quasi-isometries for holomorphic homogeneous regular domains of $m$-type with Lipschitz boundary and for $\C$-convexifiable domains of $m$-type with Lipschitz boundary, also when the domains lie in complex Euclidean spaces of different dimensions. In particular, for $m$-convexifiable domains and for $\C$-convexifiable domains of $m$-type with $C^1$- and $C^{1,\Dini}$-smooth boundary, we provide explicit H\"older exponents of the extended maps. As a tool, we formulate a version of the classical technique of integrating derivative bounds for maps which are Lipschitz with respect to invariant distances but are not necessarily smooth. The same technique gives local H\"older extension of proper holomorphic maps under information on the target near a single point of the cluster set. Finally, we generalize the extension of isometries to some type of maps which need not be isometries, which we call partial quasi-isometries, and show that partial $(1,\kappa)$-quasi-isometries from a domain with a good compactification into a domain with a weak visibility property extend continuously up to the boundary. A variant of this argument also applies to proper holomorphic maps.
\end{abstract}

\maketitle

\section{Introduction}\label{S:Introduction}

\noindent Let $\Omega$ be a domain in $\C^d$, $d \geq 1$. Balogh and Bonk \cite{BB00} proved the following interesting result regarding the Kobayashi distance of bounded strongly pseudoconvex domains.

\begin{resultstar}[Balogh--Bonk \cite{BB00}]
Suppose $\Omega$ is a bounded strongly pseudoconvex domain with $C^2$-smooth boundary in $\C^d$. Then the metric space $(\Omega, \koba_{\Omega})$ is Gromov hyperbolic, and the Gromov boundary can be identified with the Euclidean boundary.
\end{resultstar}

They also conjectured that the metric space $(\Omega, \koba_{\Omega})$ is Gromov hyperbolic when $\Omega \subset \C^d$, $d \geq 1$, is a bounded pseudoconvex domain of finite D'Angelo type. In this direction, Zimmer \cite{Zim16} showed that a smoothly bounded convex domain is Gromov hyperbolic if and only if the domain is of finite D'Angelo type. And Fiacchi \cite{Fia22} showed that smoothly bounded pseudoconvex domains of finite D'Angelo type in $\C^2$ are Gromov hyperbolic with respect to the Kobayashi distance. The author \cite[Theorem~1.1]{Sar26} showed that a smoothly bounded $\C$-convex domain is Gromov hyperbolic if and only if it is of finite D'Angelo type. Zimmer, Fiacchi and the author also show that the Gromov boundary can be identified with the Euclidean boundary, and for smoothly bounded $\C$-convex domains of finite type the identification is bi-H\"older \cite[Corollary~6.14]{Sar26}. However, it turns out that the conjecture does not hold in general. Edigarian \cite[Theorem~1.1]{Edi26} constructed a bounded pseudoconvex domain in $\C^3$ with real-analytic boundary of finite D'Angelo type which is not Gromov hyperbolic. One of the important applications of these results is the continuous extension of continuous quasi-isometries up to the boundary of these domains. 
Additionally, Balogh and Bonk \cite[Corollary~6.1]{BB00} show that the boundary map of such a quasi-isometry is a power quasisymmetry with respect to the Carnot--Carath\'eodory metric, and hence bi-H\"older with respect to the Euclidean metric. However, for biholomorphisms, which are isometries, between bounded strongly pseudoconvex domains much better results are known. One of the celebrated results is due to C.~Fefferman \cite{Fef74}. See the survey \cite{For93} for the extension problem of biholomorphic and proper holomorphic maps.

To study continuous extension of Kobayashi (quasi-)isometries, Gromov hyperbolicity and visibility have been used successfully, see for example \cite{Zim16, Zim17, BZ17, BNT22, CMS24, BGNT24, BZ23, Mai20, BGZ21}. In these articles, mostly the continuous extension of quasi-isometries was dealt with.

Recently, Liu, Wang and Zhou \cite[Theorem~1.2]{LWZ22} showed that a Kobayashi isometry between $C^{1,\Dini}$-smooth bounded $m$-convex domains of the same dimension extends to a continuous map up to the boundary, and the extended map, when restricted to the boundary of the respective domains, is bi-H\"older continuous. They show this by establishing a Gehring--Hayman type theorem for such domains \cite[Theorem~1.5]{LWZ22}, and more recent results in this direction can be found in \cite{LPW23, LiPW24, LTW24}. Note that the boundary regularity $C^{1,\Dini}$ for such domains is required in their proof. However, if the isometry is a biholomorphism, then the following follows from a theorem of Mercer \cite[Proposition~2.6]{Mer93a}, applied to the map and to its inverse.
\medskip

\noindent
{\em Every biholomorphism between two bounded $m$-convex domains extends up to their Euclidean closures to a bi-H\"older continuous map (actually a homeomorphism).}
\medskip

We note that there is no regularity assumption on the boundary in Mercer's result for the extension of a biholomorphism. Hence, the following natural question arises.
\medskip

\noindent
{\bf Question 1.}
Suppose that $D, \Omega \subset \C^d$, $d \geq 1$, are bounded $m$-convex domains and $f: D \longrightarrow \Omega$ is a Kobayashi isometry. Is it true that $f$ extends to a bi-H\"older homeomorphism from $\overline{D}$ onto $\overline{\Omega}$? Moreover, if we replace the Kobayashi isometry with the Bergman or K\"ahler--Einstein isometry, what can we say?
\medskip

Note that the continuous extension of isometries with respect to the invariant metrics, such as the Bergman and K\"ahler--Einstein metrics, is mostly addressed in the presence of Gromov hyperbolicity or of boundary regularity. But $m$-convex domains need not be Gromov hyperbolic. For instance, the intersection $\{|z_1|^2+4|z_2|^2<1\}\cap\{4|z_1|^2+|z_2|^2<1\}\subset\C^2$ is $2$-convex, and it is not Gromov hyperbolic by a theorem of Pflug and Zwonek \cite[Corollary~8]{PZ18}, since it is a convex Reinhardt domain whose Minkowski functional is not $C^1$-smooth on $\C^2\setminus\{0\}$.

In this paper, we answer this question positively by proving the following more general result regarding the extension of isometries with respect to the invariant metrics. We refer to Section~\ref{S:Domains} for $m$-convex and $m$-convexifiable domains, and to Section~\ref{S:Preliminaries} for the invariant distances, holomorphic homogeneous regular (HHR) domains and quasi-isometries. A homeomorphism $\overline f$ is called \emph{bi-H\"older} if $\overline f$ and $\overline f^{-1}$ are H\"older continuous, and \emph{$\vartheta$-bi-H\"older} if both are $\vartheta$-H\"older continuous.

\begin{theorem}\label{T:m_convexifiable}
Let $D, \Omega \subset \C^d$, $d \geq 1$, be bounded $m$-convexifiable domains, $m\geq1$, and let $f : D \longrightarrow \Omega$ be a surjective $(\lambda,0)$-quasi-isometry with respect to the Kobayashi distances, for instance a Kobayashi isometry. Then $f$ extends to a bi-H\"older homeomorphism $\overline{f}: \overline{D} \longrightarrow \overline{\Omega}$. Moreover, the following hold.
\begin{enumerate}
\item If $d\geq2$ and $D$ and $\Omega$ are HHR domains, then every surjective $(\lambda,0)$-quasi-isometry $f:D\longrightarrow\Omega$ with respect to the Bergman, the K\"ahler--Einstein or the inner Carath\'eodory distances extends to a bi-H\"older homeomorphism of the closures.
\item If $f$ is a Kobayashi isometry and $D$ and $\Omega$ have $C^{1, \Dini}$-smooth boundary, then $\overline f$ is $1/m$-bi-H\"older.
\item If $f$ is a Kobayashi isometry and $D$ and $\Omega$ have $C^{1}$-smooth boundary, then $\overline f$ is $(1/m - \epsilon)$-bi-H\"older for every $\epsilon\in(0,1/m)$.
\end{enumerate}
\end{theorem}

Bounded convex domains are HHR \cite[Theorem~1.1]{KZ16}, so for bounded $m$-convex domains part~(1) holds without additional assumptions. So Theorem~\ref{T:m_convexifiable} answers Question~1.

\begin{remark}\label{R:intro_m_convex}
\begin{enumerate}
\item We would like to point out that, prior to the above result, we did not even know whether continuous extension of the $(\lambda, 0)$-quasi-isometries with respect to the Kobayashi distance between bounded $m$-convex domains without boundary regularity was possible, including $\lambda = 1$. Bounded convex Gromov hyperbolic domains are $m$-convex for some $m$ \cite[Theorem~5.1(3) and Corollary~6.2]{Zim22}, so Theorem~\ref{T:m_convexifiable} also covers the case $\kappa=0$ of \cite[Corollary~1.12]{LWZ22} and \cite[Corollary~1.7]{BGZ21} for bounded convex domains, and adds bi-H\"older continuity on the closures.
\item Kobayashi isometries need not be holomorphic or antiholomorphic, for instance $(z_1,z_2)\mapsto(z_1,\overline{z_2})$ on the bidisc. There are also non-holomorphic quasi-isometries obtained by modifying a biholomorphism inside a compact subset of the domain (Remark~\ref{R:partial_qi}(4)). Theorem~\ref{T:m_convexifiable} does not use any rigidity of isometries, compare \cite{GS13, Ant17, Edi19}.
\end{enumerate}
\end{remark}

More recently, Liu, Pu and Wang \cite[Theorem~1.2]{LPW23} proved that a quasi-isometry between smoothly bounded pseudoconvex domains of finite D'Angelo type in $\C^2$ extends to a map up to the boundary, and when the map is restricted to the boundary it is bi-H\"older continuous. As of now, other than the holomorphic case and the strongly pseudoconvex and convex Gromov hyperbolic cases \cite[Corollary~6.1]{BB00}, \cite[Corollary~1.12]{LWZ22}, in general nothing is known about the bi-H\"older extension of the $(\lambda, 0)$-quasi-isometries with respect to the Kobayashi distance in dimension more than two. Note that the continuous extension of quasi-isometries between two smoothly bounded pseudoconvex domains of finite D'Angelo type in $\C^2$ already follows immediately from the work of Fiacchi \cite{Fia22}, but not the bi-H\"older extension. The relevance of HHR domains can be seen in the next natural question.
\medskip

\noindent
{\bf Question 2.}
Suppose that $D, \Omega \subset \C^d$, $d \geq 1$, are smoothly bounded pseudoconvex domains of finite D'Angelo type which are HHR domains. Let $f: D \longrightarrow \Omega$ be a surjective Kobayashi $(\lambda, 0)$-quasi-isometry, for some $\lambda \geq 1$. Is it true that $f$ extends to a bi-H\"older homeomorphism from $\overline{D}$ onto $\overline{\Omega}$?
\medskip

In this paper, we also give a positive answer to Question~2.

\begin{theorem}\label{T:finite_type}
Let $D, \Omega \subset \C^d$, $d \geq 1$, be smoothly bounded pseudoconvex domains of finite D'Angelo type which are HHR domains. Let $f : D \longrightarrow \Omega$ be a surjective $(\lambda, 0)$-quasi-isometry with respect to the Kobayashi distance or, if $d\geq2$, with respect to the Bergman, the K\"ahler--Einstein or the inner Carath\'eodory distance. Then $f$ extends to a bi-H\"older homeomorphism $\overline f: \overline D \longrightarrow \overline \Omega$.
\end{theorem}

\begin{remark}\label{R:HHR_finite_type}
\begin{enumerate}
\item All smoothly bounded $\C$-convex domains of finite type are examples of such domains \cite[Theorem~1]{NA17b}, and so are the smoothly bounded strongly pseudoconvex domains \cite[Theorem~1.3]{DGZ16}. We also note that, for HHR domains, a $(\lambda, 0)$-quasi-isometry with respect to the Bergman metric, the K\"ahler--Einstein metric or the inner Carath\'eodory distance is a $(\lambda_0, 0)$-quasi-isometry of the Kobayashi distance for some $\lambda_0 \geq \lambda$ (Lemma~\ref{L:HHR_quasi_isometries}). So it is enough to prove the above result for the Kobayashi distance.
\item The HHR assumption is a real hypothesis. 
Forn\ae ss and Rong \cite[Theorem~1]{FR18} give smooth pseudoconvex boundary points of finite Bloom--Graham type in $\C^3$ near which the squeezing function is not bounded below, and they state an analogue for $d\geq4$ \cite[Theorem~2]{FR18}. For $d=2$, Forn\ae ss and Wold ask whether the squeezing function of every smoothly bounded pseudoconvex domain is bounded away from zero \cite[Problem~4.3]{FW18}, and finite type domains in $\C^2$ are known to be weakly HHR \cite[Section~1.3]{Zim26}. However, in $\C^2$ the Kobayashi part of Theorem~\ref{T:finite_type} holds without the HHR assumption, by an estimate of Catlin \cite{Cat89} (Theorem~\ref{T:finite_type_C2}).
\end{enumerate}
\end{remark}

As it turns out, we can prove the above result with just Lipschitz boundary regularity, and with the D'Angelo finite type condition replaced by the $m$-type condition (Definition~\ref{D:m_type}), which can be defined for domains with no regularity assumption.

\begin{theorem}\label{T:Lipschitz_m_type}
Let $D, \Omega \subset \C^d$, $d \geq 1$, be bounded domains with Lipschitz boundary which are of $m$-type, $m\geq1$.
\begin{enumerate}
\item If $D$ and $\Omega$ are HHR domains, then every surjective $(\lambda, 0)$-quasi-isometry $f : D \longrightarrow \Omega$ with respect to the Kobayashi distance or, if $d\geq2$, with respect to the Bergman, the K\"ahler--Einstein or the inner Carath\'eodory distance, extends to a bi-H\"older homeomorphism $\overline f: \overline D \longrightarrow \overline \Omega$.
\item If $D$ and $\Omega$ are $\C$-convexifiable, then every surjective Kobayashi $(\lambda,0)$-quasi-isometry $f : D \longrightarrow \Omega$ extends to a bi-H\"older homeomorphism $\overline f: \overline D \longrightarrow \overline \Omega$. If, in addition, $f$ is a Kobayashi isometry and $D$ and $\Omega$ have $C^{1,\Dini}$-smooth (resp. $C^1$-smooth) boundary, then $\overline f$ is $1/(2m)$-bi-H\"older (resp. $(1/(2m)-\epsilon)$-bi-H\"older for every $\epsilon\in(0,1/(2m))$).
\end{enumerate}
\end{theorem}

\begin{remark}\label{R:Lipschitz_m_type}
Smoothly bounded pseudoconvex domains of finite D'Angelo type are of $m$-type for some $m$ (Lemma~\ref{L:finite_type_m_type}), so Theorem~\ref{T:Lipschitz_m_type}(1) contains Theorem~\ref{T:finite_type}. Part~(2) applies, for instance, to bounded $\C$-convex domains with Lipschitz boundary whose Kobayashi distance is Gromov hyperbolic, which are of $m$-type for some $m$ by \cite[Theorem~1.6]{Sar26} and \cite[Proposition~1]{NPZ11}. In $\C$, bounded domains with Lipschitz boundary are of $1$-type (Remark~\ref{R:sources_m_type}(3)), and the proof of part~(1) does not use the HHR assumption when $d=1$. So, for domains in $\C$, the above result says that every surjective quasi-isometry of the hyperbolic distances between bounded domains with Lipschitz boundary extends to a bi-H\"older homeomorphism of the closures.
\end{remark}

Up to this point, the results have been established under the assumption that the domains $D$ and $\Omega$ are subsets of complex Euclidean spaces of the same dimension. This requirement, however, is no longer essential when considering extensions of quasi-isometries. Our next result shows this. In fact, it holds for the partial quasi-isometries of Definition~\ref{D:partial_quasi_isometry}.

\begin{theorem}\label{T:different_dimensions}
Let $D\subset\C^{d_1}$ and $\Omega\subset\C^{d_2}$ be bounded domains, and let $f:D\longrightarrow\Omega$ be a $(\lambda,0)$-quasi-isometric embedding of the Kobayashi distances. Suppose that $\Omega$ is of $m$-type and satisfies the interior cone condition with aperture $\pi a$, $a\in(0,1)$, near every boundary point (Definition~\ref{D:interior_cone}), and that one of the following holds.
\begin{enumerate}[label=(\alph*)]
\item $D$ is an HHR domain with Lipschitz boundary.
\item $D$ is $m'$-convexifiable for some $m'\geq1$.
\item $D$ is $\C$-convexifiable, has Lipschitz boundary and is of $m'$-type for some $m'\geq1$.
\end{enumerate}
Then $f$ extends to a H\"older continuous map $\overline f:\overline D\longrightarrow\overline\Omega$ with $\overline f(\partial D)\subset\partial\Omega$. Moreover, in case (b) (resp. (c)), $\overline f$ is $1/(\lambda m)$-H\"older (resp. $1/(2\lambda m)$-H\"older) continuous if $\partial\Omega$ is $C^{1,\Dini}$-smooth, and $(1/(\lambda m)-\epsilon)$-H\"older (resp. $(1/(2\lambda m)-\epsilon)$-H\"older) continuous for every small $\epsilon>0$ if $\partial\Omega$ is $C^1$-smooth.
\end{theorem}

The results presented above are global in nature and concern bounded domains. When the domains are unbounded, it is natural to ask about the behavior of these maps near a single boundary point. For unbounded domains, the squeezing function may not be useful, so instead of the HHR condition we use the logarithmic growth of the Kobayashi distance near the boundary point (Definition~\ref{D:log_growth}). We also have another local result concerning the extension of Kobayashi quasi-isometries, which differs somewhat in flavor from the previous results. This is in the spirit of a result by Forstneri\v{c} and Rosay \cite{FR87}. Here $C(f,p)$ denotes the cluster set of $f$ at $p$ (Section~\ref{S:Preliminaries}). We do not assume that $f$ maps a neighborhood of $p$ into a small neighborhood of $q$, since this follows from the theorem.

\begin{theorem}\label{T:local_Holder}
Let $D\subset\C^{d_1}$ and $\Omega\subset\C^{d_2}$ be Kobayashi hyperbolic domains, let $f:D\longrightarrow\Omega$ be a partial $(\lambda,\kappa)$-quasi-isometry of the Kobayashi distances, $p\in\partial D$ and $q\in C(f,p)$. Suppose that $\partial D$ is Lipschitz near $p$ and $D$ has lower $\beta$-log growth near $p$, and that $\Omega$ is of $m$-type and has upper $\alpha$-log growth near $q$. Then there is a neighborhood $W$ of $p$ such that $f$ extends to a $\vartheta$-H\"older continuous map on $\overline{W\cap D}$ with $\overline f(p)=q$, where $\vartheta\defeq\min\{\beta/(\alpha\lambda m),1\}$.
\end{theorem}

The upper growth near $q$ holds under an interior cone condition near $q$ (Lemma~\ref{L:cone_growth}), and the hypotheses on $\Omega$ say that the points of $\partial\Omega$ near $q$ are local Goldilocks points in the sense of Bharali and Zimmer \cite[Definition~1.3]{BZ23}. The lower growth near $p$ holds, for instance, if $D$ is convexifiable and weakly visible near $p$ (Proposition~\ref{P:localized_lower}), or if $D$ is an HHR domain with Lipschitz boundary (Corollary~\ref{C:HHR_lower_growth}). Note that in Theorem~\ref{T:local_Holder}, unlike Theorem~\ref{T:Lipschitz_m_type}, we assume the lower growth near $p$, but we relax the (global) HHR condition. A version with a Dini-type lower bound in place of the $m$-type condition is Theorem~\ref{T:local_Holder_Dini}.

Next, we prove a local version of the extension theorem which, to the best of our knowledge, has not been observed before, and which will be used later. It concerns partial $(1,\kappa)$-quasi-isometries, and it does not need any lower bound for the Kobayashi--Royden metric of the target. We say that $D$ has a \emph{good compactification near} $p\in\partial D$ if there is a neighborhood $U_0$ of $p$ such that, for every $p'\in U_0\cap\partial D$, the Gromov product $\gromov{z}{w}{o}$ of $\koba_D$ tends to infinity as $z,w\to p'$ (Definition~\ref{D:good_point}).

\begin{theorem}\label{T:local_continuous}
Let $D \subset \C^{d_1}$ and $\Omega \subset \C^{d_2}$ be bounded domains, let $f : D \longrightarrow \Omega$ be a partial $(1,\kappa)$-quasi-isometry of the Kobayashi distances, $p\in\partial D$ and $q\in C(f,p)$. Suppose that $\partial D$ is Lipschitz near $p$, that $D$ has a good compactification near $p$, and that $\Omega$ is weakly visible near $q$. Then there exist neighborhoods $U$ of $p$ and $\mathscr{U}$ of $q$ such that $f(U \cap D) \subset \mathscr{U}\cap\Omega$ and $f$ extends to a continuous map $\overline f: U \cap \overline D \longrightarrow \mathscr{U} \cap \overline \Omega$.
\end{theorem}

\begin{remark}\label{R:local_continuous}
The theorem above shows that the condition $f(U \cap D) \subset \mathscr{U} \cap \Omega$ can be proved if $D$ has a good compactification near the boundary point $p$ and $\Omega$ is weakly visible near any one of the points of the cluster set $C(f, p)$. We have seen a few examples of domains, such as bounded convex domains with $C^{1,\Dini}$-smooth boundary, which have a good compactification near every boundary point (Lemma~\ref{L:good_points}). But a priori it is not clear why they will not have $(\lambda,\kappa)$-almost-geodesic loops at a boundary point for $\lambda>1$. That is to say, we do not know whether or not they have the visibility property for $(\lambda,\kappa)$-almost-geodesics with $\lambda>1$. In such cases, we also give an extension result, but only for $\lambda=1$. The global version is Proposition~\ref{P:metric_extension}.
\end{remark}

The same method applies to proper holomorphic maps, which satisfy the Lipschitz condition of partial quasi-isometries with $\lambda=1$, and for which the boundary distance estimate comes from a Hopf lemma. We obtain the following quantitative local extension theorem. It needs information on the target only near one cluster point.

\begin{theorem}\label{T:proper_Holder}
Let $D, \Omega \subset \C^{d}$ be domains, $f : D \longrightarrow \Omega$ a proper holomorphic map, $p \in \partial D$ and $q\in C(f,p)$. Suppose that
\begin{enumerate}
\item $\partial D$ is Lipschitz near $p$, and there exist a continuous negative plurisubharmonic function $\rho$ on $D$, an open neighborhood $U$ of $p$ and $s \in (0, 1]$ such that $\rho\geq -\delta_D^s$ on $U \cap D$,
\item either $\Omega$ satisfies the interior cone condition with aperture $\pi a$ near $q$ for some $a\in(0,1)$, or $\partial\Omega$ is $C^{1,\Dini}$-smooth near $q$ and $a\defeq1$,
\item $\Omega$ is of $m$-type near $q$.
\end{enumerate}
Then there exists a neighborhood $W$ of $p$ such that $f$ extends to an $sa/m$-H\"older continuous map on $\overline{W\cap D}$ with $\overline f(p)=q$. In particular, $C(f,p)=\{q\}$.
\end{theorem}

Condition~(2) holds with $a=\frac2\pi\arctan(1/L)$ if $\partial\Omega$ is Lipschitz near $q$ with constant $L$, and condition~(1) holds with $s=1$ for bounded convex domains, and with some $s\in(0,1)$ for every bounded pseudoconvex domain with Lipschitz boundary by a theorem of Harrington \cite{Har08}. The $m$-type condition may be replaced by any Dini-type lower bound (Theorem~\ref{T:proper_Holder_general}). Theorem~\ref{T:proper_Holder} recovers, locally and for sources with Lipschitz boundary, the H\"older-$\frac12$ extension of proper holomorphic maps between bounded strongly pseudoconvex domains \cite{Hen73, Pin74, For93} and the theorem of Mercer \cite[Proposition~2.6]{Mer93a}, and it is a quantitative local theorem in the spirit of Forstneri\v{c} and Rosay \cite[Theorem~1.1]{FR87} (Remark~\ref{R:proper_comparison}). Without a lower bound for the Kobayashi--Royden metric of the target, we use a modified Gromov product, implicit in the work of Nikolov and Andreev \cite[Proposition~12]{NA17a}, and obtain the following.

\begin{theorem}\label{T:proper_visible}
Let $D,\Omega\subset\C^{d}$ be domains with $\Omega$ bounded, $f: D \longrightarrow \Omega$ a proper holomorphic map, $p\in\partial D$ and $q\in C(f,p)$. Suppose that
\begin{enumerate}
\item $\partial D$ is $C^{1,\Dini}$-smooth near $p$, and there exist a continuous negative plurisubharmonic function $\rho$ on $D$ and a neighborhood $U$ of $p$ such that $\rho \geq -\delta_D$ on $U\cap D$,
\item $\partial\Omega$ is $C^{1,\Dini}$-smooth near $q$, and $\Omega$ is convexifiable and weakly visible near $q$.
\end{enumerate}
Then there is a neighborhood $V$ of $p$ such that $f$ extends to a continuous map from $D\cup (V\cap\partial D)$ into $\overline\Omega$. Moreover, if $\Omega$ is of $m$-type near $q$, then $f$ is $1/m$-H\"older continuous near $p$.
\end{theorem}

As a consequence, every proper holomorphic map from a bounded domain with $C^{1,\Dini}$-smooth boundary admitting such a function $\rho$ into a bounded convexifiable weak visibility domain with $C^{1,\Dini}$-smooth boundary, for instance a convexifiable Gromov model domain, extends to a continuous surjective map between the closures (Corollary~\ref{C:proper_global}).

The classical technique for the extension of a biholomorphic map or a proper holomorphic map is to control the derivative of the map, using a lower bound for the Kobayashi--Royden metric of the target and a Hopf lemma, and to integrate this bound by Hardy--Littlewood type techniques, see \cite{Hen73, HL32, Kra76, Mer93a, Kha16}. But, in its classical form, it cannot be applied to isometries with respect to invariant metrics. The main obstruction is the differentiability of these isometries, and it is also not known how the Kobayashi--Royden pseudometric behaves under an isometry, which is also essential, as seen in the classical case, to control the derivative. We overcome this by working along curves. A map which is Lipschitz with respect to the Kobayashi distances is locally Lipschitz, and along every absolutely continuous curve its derivative satisfies Henkin's estimate (Lemma~\ref{L:Henkin_derivative_bound}). We integrate this bound along the images of curves in the source which leave the boundary at a linear rate (Condition~{\bf (*)}, Definition~\ref{D:Condition_star}). Let us summarize the main points in comparison with the previous results.
\begin{enumerate}
\item We do not assume any boundary regularity of the convex domains. For example, a non-empty intersection of finitely many $m$-convex domains is an $m$-convex domain, and it is included in our case.
\item We show that the extended map is bi-H\"older on the whole closures, whereas in \cite{BB00, LWZ22, LPW23} the restriction of the extension to the boundary is shown to be bi-H\"older continuous. For rough quasi-isometries, which are allowed in \cite{BB00, LPW23}, only the boundary map can be continuous.
\item A larger class of domains than in the previous results can be accommodated, for example, HHR domains of $m$-type with Lipschitz boundary, and $\C$-convexifiable domains of $m$-type with Lipschitz boundary.
\item The domains we consider can live in different dimensions.
\item The H\"older exponent in the $C^{1,\Dini}$-smooth case is exactly $1/m$ on the whole closure.
\item The isometries with respect to the Bergman and K\"ahler--Einstein distances and the inner Carath\'eodory distance of HHR domains also extend up to the boundary as bi-H\"older homeomorphisms.
\item Proper holomorphic maps are treated by the same method, with information on the target only near one cluster point.
\end{enumerate}

We prove the following more general result for domains in Riemannian manifolds $(X,g)$ and $(Y,h)$. We write $\delta_D(z)\defeq d_g(z,\partial D)$, and a \emph{Finsler pseudometric} on $D$ is a Borel function $F:TD\longrightarrow[0,+\infty)$ with $F(z;tv)=|t|F(z;v)$.

\begin{theorem}\label{T:Main_Theorem_Manifold}
Let $D \subset X $ and $\Omega \subset Y$ be domains in Riemannian manifolds $(X,g)$ and $(Y,h)$, let $d_D$ and $d_\Omega$ be pseudodistances and $F_D$ and $F_\Omega$ Finsler pseudometrics on $D$ and $\Omega$ such that $d_D$ is bounded above by the $F_D$-length of piecewise $C^1$ curves and $d_\Omega$ is bounded below by the infimum of the $F_\Omega$-lengths of piecewise $C^1$ curves. Let $f : D \longrightarrow \Omega$ be a map and $p \in \partial D$. Suppose that there exist an open neighborhood $U$ of $p$, an open set $\mathscr{U}\subset Y$, and constants $\lambda\geq 1$ and $A, c, C_0,\theta>0$ such that
\begin{enumerate}
\item $f(U \cap D) \subset \mathscr{U} \cap \Omega$, and $D$ satisfies Condition~{\bf (*)} near $p$,
\item $F_D(z;v) \leq A\, \|v\|_g\, \delta_D(z)^{-1}$ for all $z \in U\cap D$ and $v\in T_zX$,
\item there is a continuous non-decreasing function $\phi: [0, +\infty) \longrightarrow [0,+\infty)$ with $\phi(r)>0$ for $r>0$, satisfying the Dini condition $\int_{0}^{1} \phi(r)r^{-1}\, dr < +\infty$, such that $r\mapsto \phi(r^\theta)/r$ is non-increasing near $0$ and $F_\Omega(w; v) \geq c\, \|v\|_h\, \phi(\delta_{ \Omega}(w) )^{-1}$ for all $w \in \mathscr{U}\cap\Omega$ and $v\in T_wY$,
\item $d_\Omega(f(x), f(y)) \leq \lambda\, d_D(x, y)$ and $\delta_{\Omega}(f(x)) \leq C_0\,\delta_{D}(x)^{\theta}$ for all $x, y \in U \cap D$.
\end{enumerate}
Then there exist a neighborhood $W$ of $p$ and $C>0$ such that, for all $z, w \in W \cap D$,
\[
d_{h}(f(z), f(w)) \leq C \int_{0}^{d_{g}(z, w)} \frac{\phi(C_0r^{\theta})}{r}\, dr .
\]
In particular, if $(Y,h)$ is complete, then $f|_{W \cap D}$ extends to a continuous map $\overline f: \overline{W \cap D} \longrightarrow \overline \Omega$ with the same modulus of continuity and $\overline f(\overline{W\cap D}\cap\partial D)\subset\partial\Omega$.
\end{theorem}

For $\phi(r)=r^{1/m}$, which forces $\theta\leq m$, the modulus is $(m/\theta)C_0^{1/m}d_g(z,w)^{\theta/m}$. The second inequality in (4) is the coarse substitute for the Hopf lemma. It holds with $\theta=\beta/(\alpha\lambda)$ whenever $\koba_\Omega(f(o),f(z))\geq\lambda^{-1}\koba_D(o,z)-\kappa$, $\koba_D(o,z)\geq\beta\log(1/\delta_D(z))-C$ and $\koba_\Omega(o',w)\leq\alpha\log(1/\delta_\Omega(w))+C$ (Lemma~\ref{L:delta_comparison_log}), and for proper holomorphic maps it follows from a Hopf lemma (Lemma~\ref{L:delta_comparison_proper}). As a corollary we obtain a global version for bounded domains (Theorem~\ref{T:Global_Kobayashi}), and for the log-type convex domains of Liu and Wang \cite{LW21} the modulus of continuity is $\lesssim|\log t|^{-\nu}$ (Corollary~\ref{C:moduli}). Note that the theorem uses only two properties of $f$, the Lipschitz bound for the distances and the comparison of boundary distances. Under the logarithmic growth estimates above, the latter holds for every map which is Lipschitz for the Kobayashi distances and whose distance from a base point is bounded below, and such maps need not be quasi-isometries. We call such maps {\em partial quasi-isometries} (Definition~\ref{D:partial_quasi_isometry}). Proper holomorphic maps also have such a property (Corollary~\ref{C:proper_partial}), and this is one of the important observations of this paper.

\noindent{\bf Outline and organization.} The proofs of the global theorems all follow the same pattern. A partial quasi-isometry is Lipschitz for the Kobayashi distances, so it satisfies Henkin's derivative bound along absolutely continuous curves. The logarithmic growth of the Kobayashi distance on the two domains gives the comparison of boundary distances, and the $m$-type condition of the target turns the derivative bound into an integrable function along the curves of Condition~{\bf (*)}, which gives the H\"older estimate. The HHR, convexity and visibility assumptions enter only through the logarithmic growth estimates. Section~\ref{S:Preliminaries} contains preliminaries, Section~\ref{S:Domains} the classes of domains, and Section~\ref{S:Estimates} the boundary estimates and the Hopf lemmas. Section~\ref{S:General} proves Theorem~\ref{T:Main_Theorem_Manifold}, Section~\ref{S:Proofs_global} the global theorems and Theorem~\ref{T:proper_Holder}, and Section~\ref{S:Gromov} the local results.

\section{Preliminaries}\label{S:Preliminaries}

\subsection{Notations and conventions}
\begin{itemize}
\item $\|z\|$ is the Euclidean norm, $B(z,r)$ the open ball, $\ball_d$ the unit ball and $\unitdisk$ the unit disc. Throughout, $D\subset\C^{d_1}$ is the source and $\Omega\subset\C^{d_2}$ the target of a map, and all domains have non-empty boundary.
\item For a domain $\Omega\subset\C^d$, $z\in\Omega$ and $v\in\C^d\setminus\{0\}$, we put $\delta_\Omega(z)\defeq\distance(z,\partial\Omega)$ and $\delta_\Omega(z;v) \defeq \sup\{r>0 : z+\zeta v/\|v\| \in \Omega \text{ for all } \zeta\in\C,\ |\zeta|<r\}$. The function $\delta_\Omega$ is $1$-Lipschitz.
\item A constant $\kappa\geq0$ without subscript is always an additive constant. For a map $f:D\longrightarrow\Omega$ and $p\in\partial D$, the \emph{cluster set} $C(f,p)$ is the set of all limits of sequences $f(z_n)$ with $z_n\to p$.
\item For a metric space $(X,d)$ and $o,x,y\in X$, the \emph{Gromov product} is $\gromov{x}{y}{o}\defeq\frac12\big(d(o,x)+d(o,y)-d(x,y)\big)$. Then $\gromov{x}{x}{o}=d(o,x)$ and $|\gromov{x}{y}{o}-\gromov{x}{y}{o'}|\leq d(o,o')$. We write $A\lesssim B$ if $A\leq CB$ for a constant $C>0$ independent of the relevant variables.
\end{itemize}

\subsection{Invariant metrics}
Let $\Omega \subset \C^d$ be a domain. The \emph{Kobayashi--Royden pseudometric} and the \emph{Kobayashi (pseudo)distance} are
\begin{gather*}
\dkoba_{\Omega} (z; v) \defeq \inf\{\alpha > 0 : \exists\, \varphi \in \hol(\unitdisk, \Omega),\ \varphi(0)= z ,\ \alpha\,\varphi^{\prime}(0) = v\},\\
\koba_{\Omega}(z, w) \defeq \inf_\gamma \int_{0}^1 \dkoba_{\Omega}(\gamma(t); \gamma^{\prime}(t) )\, dt ,
\end{gather*}
where the infimum is taken over all piecewise $C^1$-smooth curves $\gamma$ in $\Omega$ from $z$ to $w$. We call $\dkoba_\Omega$ the Kobayashi--Royden metric. The domain $\Omega$ is \emph{Kobayashi hyperbolic} if $\koba_\Omega$ is a distance, for instance if $\Omega$ is bounded.

\begin{result}\label{R:Kobayashi_facts}
Let $\Omega \subset \C^d$ be a domain.
\begin{enumerate}
\item $\dkoba_\Omega$ is upper semicontinuous, $\koba_\Omega$ agrees with Kobayashi's original definition \cite[Theorem~1]{Roy71}, and the infimum may be taken over absolutely continuous curves \cite[Theorem~3.1]{Ven89}.
\item If $F : \Omega_1\longrightarrow\Omega_2$ is holomorphic, then $\koba_{\Omega_2}(F(z),F(w))\leq\koba_{\Omega_1}(z,w)$ and $\dkoba_{\Omega_2}(F(z);F^\prime(z)v)$ $\leq\dkoba_{\Omega_1}(z;v)$.
\item $\dkoba_\Omega(z;v)\leq \|v\|/\delta_\Omega(z)$. If $\Omega$ is bounded, then $\dkoba_\Omega(z;v)\geq \|v\|/\mathrm{diam}(\Omega)$ and $\koba_\Omega(z,w)\geq \|z-w\|/\mathrm{diam}(\Omega)$.
\item \emph{(Royden's localization lemma \cite[Lemma~2]{Roy71}.)} If $U\subset\C^d$ is open, $z\in U\cap\Omega$ and $(U\cap\Omega)_z$ is the component of $U\cap\Omega$ containing $z$, then $\dkoba_{(U\cap\Omega)_z}(z;v)\leq \coth\big(\koba_\Omega(z,\Omega\setminus U)\big)\,\dkoba_\Omega(z;v)$.
\end{enumerate}
\end{result}

\begin{lemma}\label{L:Royden_localization}
Let $\Omega\subset\C^d$ be a bounded domain and let $V\Subset U$ be open sets in $\C^d$. Then there exists $C\geq 1$ such that $\dkoba_{(U\cap\Omega)_z}(z;v)\leq C\,\dkoba_\Omega(z;v)$ for all $z\in V\cap\Omega$ and $v\in\C^d$.
\end{lemma}
\begin{proof}
By Result~\ref{R:Kobayashi_facts}(3), $\koba_\Omega(z,\Omega\setminus U)\geq \distance(V,\C^d\setminus U)/\mathrm{diam}(\Omega)\defeq r>0$ for $z\in V\cap\Omega$, and Result~\ref{R:Kobayashi_facts}(4) gives the claim with $C=\coth r$.
\end{proof}

\subsubsection*{The Carath\'eodory, Bergman and K\"ahler--Einstein metrics}
We write $\gamma_\Omega$ for the Carath\'eodory--Reiffen pseudometric, $c_\Omega$ for the Carath\'eodory distance and $c^i_\Omega$ for the inner Carath\'eodory distance, the integrated form of $\gamma_\Omega$, so that $c_\Omega\leq c^i_\Omega\leq\koba_\Omega$ \cite[Section~2.7]{JP13}. By an isometry with respect to the Carath\'eodory metric we mean an isometry for $c^i_\Omega$. For a bounded domain $\Omega$, $b_\Omega$ is the Bergman metric \cite[Chapter~12]{JP13}, and if $\Omega$ is also pseudoconvex, $g_\Omega$ is its unique complete K\"ahler--Einstein metric, normalized by $\mathrm{Ric}(\omega_{g_\Omega})=-(d+1)\,\omega_{g_\Omega}$ \cite{CY80, MY83}; other normalizations change only constants. The Bergman and K\"ahler--Einstein distances are the integrated forms of $b_\Omega$ and $g_\Omega(\cdot,\cdot)^{1/2}$.

\subsection{Almost-geodesics, visibility and Gromov products}
Let $\Omega\subset\C^d$ be a Kobayashi hyperbolic domain. A curve $\sigma: [0, T] \longrightarrow \Omega$ is a \emph{geodesic} of $(\Omega, \koba_{\Omega})$ if $\koba_{\Omega}(\sigma(s), \sigma(t)) = |t - s|$ for all $s, t \in [0,T]$. Following Bharali and Zimmer \cite[Definition~4.1]{BZ17}, for $\lambda \geq 1$ and $\kappa \geq 0$ an absolutely continuous curve $\sigma: I \longrightarrow \Omega$ is a \emph{$(\lambda, \kappa)$-almost-geodesic} if
\[
\lambda^{-1} |t - s| - \kappa \leq \koba_{\Omega}(\sigma(s), \sigma(t)) \leq \lambda |t - s| + \kappa\quad\text{for all } s,t\in I,
\]
and $\dkoba_{\Omega}(\sigma(t); \sigma^{\prime}(t)) \leq \lambda$ for almost every $t \in I$. For every $\kappa>0$, any two points of $\Omega$ are joined by a $(1,\kappa)$-almost-geodesic \cite[Proposition~4.4]{BZ17}, \cite[Proposition~5.3]{BZ23}.

\begin{definition}\label{D:visibility}
Let $\Omega\subset\C^d$ be a Kobayashi hyperbolic domain and let $\xi\neq\eta$ be points of $\partial\Omega$. The pair $\{\xi,\eta\}$ has the \emph{$(\lambda,\kappa)$-visibility property} if there exist neighborhoods $V_\xi$ of $\xi$ and $V_\eta$ of $\eta$ with disjoint closures and a compact set $K\subset\Omega$ such that every $(\lambda,\kappa)$-almost-geodesic $\sigma:[a,b]\longrightarrow\Omega$ with $\sigma(a)\in V_\xi$ and $\sigma(b)\in V_\eta$ meets $K$. The pair is \emph{weakly visible} if it has the $(1,\kappa)$-visibility property for every $\kappa>0$, and \emph{visible} if it has the $(\lambda,\kappa)$-visibility property for all $\lambda\geq1$ and $\kappa>0$. The domain $\Omega$ is a \emph{(weak) visibility domain} if every pair of distinct boundary points is (weakly) visible, and $\Omega$ is \emph{weakly visible near} $q\in\partial\Omega$ if every pair of distinct points of $\mathscr U\cap\partial\Omega$ is weakly visible for some neighborhood $\mathscr U$ of $q$.
\end{definition}

These notions were studied in \cite{BZ17, BZ23, BM21, CMS24, Sar23, NOT24}. Visibility controls the Gromov product \cite[Proposition~3.1]{CMS24}, \cite[Proposition~2.4]{BNT22}.

\begin{lemma}\label{L:visibility_Gromov}
Let $\Omega\subset\C^d$ be a Kobayashi hyperbolic domain, $o\in\Omega$, and let $\xi\neq\eta$ be points of $\partial\Omega$ such that $\{\xi,\eta\}$ has the $(1,\kappa)$-visibility property for some $\kappa>0$. Then $\limsup_{x\to\xi,\, y\to\eta}\gromov{x}{y}{o}<+\infty$ for the Gromov product of $\koba_\Omega$.
\end{lemma}
\begin{proof}
Let $V_\xi, V_\eta, K$ be as in Definition~\ref{D:visibility}, $x\in V_\xi\cap\Omega$, $y\in V_\eta\cap\Omega$, and let $\sigma:[a,b]\longrightarrow\Omega$ be a $(1,\kappa)$-almost-geodesic from $x$ to $y$ with $x_0\defeq\sigma(t_0)\in K$. Then $\koba_\Omega(x,y)\geq (t_0-a)+(b-t_0)-\kappa\geq \koba_\Omega(x,x_0)+\koba_\Omega(x_0,y)-3\kappa$, and the triangle inequality gives $\gromov{x}{y}{o}\leq \max_{K}\koba_\Omega(o,\cdot)+3\kappa/2$.
\end{proof}

A metric space $(X,d)$ is \emph{Gromov hyperbolic} if there is $\delta_G\geq0$ with $\gromov{x}{y}{o}\geq\min\{\gromov{x}{z}{o},\gromov{z}{y}{o}\}-\delta_G$ for all $x,y,z,o\in X$. A sequence $(x_n)$ \emph{converges at infinity} if $\gromov{x_n}{x_m}{o}\to\infty$, and two such sequences $(x_n),(y_n)$ are \emph{equivalent} if $\gromov{x_n}{y_n}{o}\to\infty$. The \emph{Gromov boundary} $\partial_GX$ is the set of equivalence classes, with the topology on $X\cup\partial_GX$ described in \cite[Chapter~III.H, Section~3]{BH99}. A domain is \emph{Gromov hyperbolic} if it is Kobayashi hyperbolic and $(\Omega,\koba_\Omega)$ is Gromov hyperbolic.

\begin{definition}[{Bracci--Gaussier--Nikolov--Thomas \cite[Definition~1.3]{BGNT24}}]\label{D:Gromov_model}
A domain $\Omega\subset\C^d$ is a \emph{Gromov model domain} if it is Gromov hyperbolic and the identity map of $\Omega$ extends to a homeomorphism from $\Omega\cup\partial_G\Omega$ onto $\overline\Omega$.
\end{definition}

Bounded strongly pseudoconvex domains with $C^2$-smooth boundary \cite{BB00}, smoothly bounded convex domains of finite type \cite{Zim16}, bounded Gromov hyperbolic convex domains \cite[Theorem~1.5]{BGZ21}, smoothly bounded pseudoconvex domains of finite type in $\C^2$ \cite{Fia22}, and bounded Gromov hyperbolic $\C$-convex domains with Lipschitz boundary \cite[Proposition~4.4]{BGNT24} are Gromov model domains. A bounded Gromov model domain is Cauchy complete for $\koba_\Omega$ and a weak visibility domain \cite[Theorem~1.11]{BZ23}.

\subsection{Holomorphic homogeneous regular (HHR) domains}
The following notion was introduced by Liu, Sun and Yau \cite{LSY04}, and by Yeung \cite{Yeu09} as the uniform squeezing property.

\begin{definition}\label{D:HHR}
A bounded domain $\Omega \subset \C^d$ is \emph{holomorphic homogeneous regular} (HHR) if there exists $s > 0$ such that for every $z \in \Omega$ there is a holomorphic embedding $\varphi_z: \Omega \longrightarrow \C^d$ with $\varphi_z(z) = 0$ and $s\ball_d \subset \varphi_z(\Omega) \subset \ball_d$.
\end{definition}

There is a large class of HHR domains. For example, bounded convex domains \cite[Theorem~1.1]{KZ16}, bounded $\C$-convex domains \cite[Theorem~1]{NA17b}, bounded strongly pseudoconvex domains with $C^2$-smooth boundary \cite[Theorem~1.3]{DGZ16}, bounded homogeneous domains and bounded domains covering a compact K\"ahler manifold \cite[Proposition~1(a) and (c)]{Yeu09}, and the Teichm\"uller spaces of hyperbolic Riemann surfaces \cite[Section~2]{LSY05}, \cite[Proposition~1(d)]{Yeu09} are HHR. All HHR domains are pseudoconvex \cite[Theorem~1(b)]{Yeu09}, but the converse fails (Remark~\ref{R:HHR_finite_type}).

\begin{result}[Yeung {\cite{Yeu09}}, Deng--Guan--Zhang {\cite{DGZ12}}]\label{R:Yeung}
Let $\Omega\subset\C^d$, $d\geq2$, be an HHR domain. Then the Kobayashi, Carath\'eodory and Bergman metrics of $\Omega$ are complete \cite[Theorems~4.5 and 4.7]{DGZ12}, and there exists $C_\Omega\geq1$ such that $C_\Omega^{-1}\dkoba_\Omega(z;v)\leq F(z;v)\leq C_\Omega\dkoba_\Omega(z;v)$ for all $z\in\Omega$ and $v\in\C^d$, where $F$ is any of $\gamma_\Omega$, $b_\Omega$ or $g_\Omega(\cdot,\cdot)^{1/2}$ \cite[Theorem~2(a)]{Yeu09}.
\end{result}

\subsection{Quasi-isometries and partial quasi-isometries}
Let $(X,d_X)$ and $(Y,d_Y)$ be metric spaces, $\lambda\geq1$ and $\kappa\geq0$. A map $f: X\longrightarrow Y$ is a \emph{$(\lambda,\kappa)$-quasi-isometric embedding} if $\lambda^{-1} d_X(x,y)-\kappa\leq d_Y(f(x),f(y))\leq\lambda d_X(x,y)+\kappa$ for all $x,y\in X$. A surjective $(\lambda,0)$-quasi-isometric embedding is called a \emph{surjective $(\lambda,0)$-quasi-isometry}. It is bijective, and its inverse is again one. Isometries are assumed to be surjective. The following class of maps is central here.

\begin{definition}\label{D:partial_quasi_isometry}
Let $(X,d_X)$ and $(Y,d_Y)$ be metric spaces, $\lambda\geq1$, $\kappa\geq0$, and $o\in X$. A map $f: X\longrightarrow Y$ is a \emph{partial $(\lambda,\kappa)$-quasi-isometry} (with base point $o$) if
\begin{enumerate}
\item $d_Y(f(x),f(y))\leq\lambda\, d_X(x,y)$ for all $x,y\in X$, and
\item $d_Y(f(o),f(x))\geq\lambda^{-1}d_X(o,x)-\kappa$ for all $x\in X$.
\end{enumerate}
\end{definition}

\begin{remark}\label{R:partial_qi}
\begin{enumerate}
\item If (2) holds for $o$, it holds for every $o^\prime$ with $\kappa$ replaced by $\kappa+(\lambda+\lambda^{-1})d_X(o,o^\prime)$.
\item Every $(\lambda,0)$-quasi-isometric embedding is a partial $(\lambda,0)$-quasi-isometry, but a partial quasi-isometry need not be a quasi-isometric embedding, and it need not be injective.
\item Every holomorphic map satisfies (1) with $\lambda=1$ for the Kobayashi distances (Result~\ref{R:Kobayashi_facts}(2)), and (2) is a quantitative form of properness. So partial quasi-isometries are the coarse counterpart of proper holomorphic maps (Corollary~\ref{C:proper_partial}).
\item Let $\varphi:D\longrightarrow D$ be a $C^1$-diffeomorphism of a bounded domain $D\subset\C^d$ which is the identity outside a compact set $K\subset D$. On $K$ the Kobayashi--Royden metric is comparable to the Euclidean norm, so $\dkoba_D(\varphi(z);\varphi^\prime(z)v)\leq\lambda\dkoba_D(z;v)$ for some $\lambda\geq1$, and the same holds for $\varphi^{-1}$. Integrating along curves shows that $\varphi$ is a surjective $(\lambda,0)$-quasi-isometry of $\koba_D$. If $F:D\longrightarrow\Omega$ is a biholomorphism, then $F\circ\varphi$ is a surjective $(\lambda,0)$-quasi-isometry of the Kobayashi distances, and it is not holomorphic unless $\varphi$ is.
\end{enumerate}
\end{remark}

\begin{lemma}[{compare \cite[Section~2.5]{LWZ22}}]\label{L:HHR_quasi_isometries}
Let $D, \Omega\subset\C^d$, $d\geq2$, be HHR domains, and let $f : D\longrightarrow\Omega$ be a $(\lambda,0)$-quasi-isometric embedding with respect to the Bergman, the K\"ahler--Einstein or the inner Carath\'eodory distances. Then $f$ is a $(\lambda C_DC_\Omega,0)$-quasi-isometric embedding with respect to the Kobayashi distances, with $C_D,C_\Omega$ as in Result~\ref{R:Yeung}.
\end{lemma}
\begin{proof}
Integrating Result~\ref{R:Yeung} along curves (Result~\ref{R:Kobayashi_facts}(1)) gives $C_D^{-1}\koba_D\leq d^F_D\leq C_D\koba_D$ for the relevant distance $d^F$, and similarly on $\Omega$. Hence $\koba_\Omega(f(x),f(y))\leq C_\Omega d^F_\Omega(f(x),f(y))\leq \lambda C_\Omega C_D\koba_D(x,y)$, and the lower bound is proved in the same way.
\end{proof}

\section{Classes of domains}\label{S:Domains}

\subsection{Lipschitz domains}\label{SS:Lipschitz}
Following \cite[Definition~1.2.1.1]{Gri85}, we give a definition of Lipschitz domains. Write $z=(z_1,\dots,z_d)\in\C^d$, let $H\defeq\{z\in\C^d:\iprt(z_d)=0\}$, $e\defeq\sqrt{-1}\,e_d$ and $B_H(0,r)\defeq H\cap B(0,r)$. Then $e$ is a unit vector orthogonal to $H$ for the real inner product $\rprt\langle\cdot,\cdot\rangle$, and $\sqrt{-1}\,e=-e_d\in H$.

\begin{definition}\label{D:Lipschitz}
Let $\Omega\subset\C^d$ be a domain and $p\in\partial\Omega$. We say that $\partial\Omega$ is \emph{Lipschitz near} $p$ if there exist a unitary map $\mathcal A$ of $\C^d$, constants $r, s_0>0$ and an $L$-Lipschitz function $\chi: B_H(0,r)\longrightarrow\R$ with $\chi(0)=0$ such that $\Psi(\zeta,t)\defeq p+\mathcal A\big(\zeta+(\chi(\zeta)+t)\,e\big)$, $\zeta\in B_H(0,r)$, $|t|<s_0$, and $\mathcal C\defeq\Psi\big(B_H(0,r)\times(-s_0,s_0)\big)$ satisfy
\[
\mathcal C\cap\Omega=\Psi\big(B_H(0,r)\times(0,s_0)\big)\quad\text{and}\quad \mathcal C\cap\partial\Omega=\Psi\big(B_H(0,r)\times\{0\}\big).
\]
We call $(\Psi,\mathcal C)$ a \emph{Lipschitz chart} at $p$ with constant $L$. If $\chi$ can be chosen of class $C^1$ (resp. $C^1$ with Dini continuous gradient), we say that $\partial\Omega$ is \emph{$C^1$-smooth} (resp. \emph{$C^{1,\Dini}$-smooth}) near $p$. A bounded domain has Lipschitz (resp. $C^1$-, $C^{1,\Dini}$-smooth) boundary if this holds near every boundary point.
\end{definition}

That is, after a unitary change of coordinates, $\mathcal C\cap\Omega$ is the region above the graph of a Lipschitz function. We write $b(\zeta)\defeq\Psi(\zeta,0)\in\partial\Omega$ and $\mathbf n\defeq\mathcal Ae$, so that $\Psi(\zeta,t)=b(\zeta)+t\mathbf n$ and $\|b(\zeta)-b(\eta)\|\leq\sqrt{1+L^2}\,\|\zeta-\eta\|$. If $\partial\Omega$ is $C^1$-smooth near $p$, then $L$ can be taken as small as we wish.

\begin{lemma}\label{L:Lipschitz_chart}
Let $(\Psi,\mathcal C)$ be a Lipschitz chart at $p\in\partial\Omega$ with constant $L$, and let $c_L\defeq(1+L^2)^{-1/2}$. Then there exist $r_2\in(0,r)$ and $s_2\in(0,s_0]$ such that $c_L\, t\leq\delta_\Omega\big(b(\zeta)+t\mathbf n\big)\leq t$ for all $\zeta\in B_H(0,r_2)$ and $t\in(0,s_2)$.
\end{lemma}
\begin{proof}
Fix $r_2\in(0,r)$ and $s_2^\prime\in(0,s_0)$, let $\varepsilon_0\defeq\distance\big(\Psi(\overline{B_H(0,r_2)}\times[0,s_2^\prime]),\partial\Omega\setminus\mathcal C\big)>0$ and $s_2\defeq\min\{s_2^\prime,\varepsilon_0,r_2/2\}$.

Let $x=b(\zeta)+t\mathbf n$ and $y\in\partial\Omega$. Clearly $\delta_\Omega(x)\leq t$. If $y\notin\mathcal C$, then $\|x-y\|\geq\varepsilon_0\geq t$. If $y=b(\eta)$, then, with $u\defeq\|\zeta-\eta\|$, $\|x-y\|^2=u^2+\big(t+\chi(\zeta)-\chi(\eta)\big)^2\geq u^2+(t-Lu)_+^2\geq t^2/(1+L^2)$.
\end{proof}

If $h\in H$ and $\tau>L\|h\|$ are small, then $b(\zeta)+\mathcal Ah+\tau\mathbf n=\Psi\big(\zeta+h,\tau+\chi(\zeta)-\chi(\zeta+h)\big)$ with $\tau+\chi(\zeta)-\chi(\zeta+h)\geq\tau-L\|h\|>0$, so a Lipschitz domain contains, near $p$, the truncated cones $b(\zeta)+\{\mathcal Ah+\tau\mathbf n:h\in H,\ \tau>L\|h\|\}$ with the fixed axis $\mathbf n$. This shows that Lipschitz domains satisfy the uniform interior cone condition. The converse is also true, see \cite[Theorem~1.2.2.2]{Gri85}, whose proof is local. Bounded convex domains have Lipschitz boundary \cite[Corollary~1.2.2.3]{Gri85}. Intersections give further examples.

\begin{lemma}\label{L:intersection_Lipschitz}
Let $\Omega_1,\dots,\Omega_k\subset\C^d$ be domains such that $\Omega\defeq\bigcap_j\Omega_j$ is a domain, and let $p\in\partial\Omega$. Let $J_p$ be the set of $j$ with $p\in\partial\Omega_j$, and suppose that, for $j\in J_p$, $\partial\Omega_j$ is $C^1$-smooth near $p$ with a $C^1$ defining function $\varrho_j$ (so that $\Omega_j=\{\varrho_j<0\}$ near $p$, $\nabla\varrho_j\neq0$ there, and $d\varrho_j(x)u=\rprt\langle u,\nabla\varrho_j(x)\rangle$) and that the gradients $\nabla\varrho_j(p)$, $j\in J_p$, are linearly independent over $\R$, or more generally that there is a unit vector $v$ with $\rprt\langle v,\nabla\varrho_j(p)\rangle<0$ for all $j\in J_p$. Then $\partial\Omega$ is Lipschitz near $p$.
\end{lemma}
\begin{proof}
If the gradients are independent, there is $v$ with $\rprt\langle v,\nabla\varrho_j(p)\rangle=-1$ for $j\in J_p$. By continuity there are $r,\varepsilon>0$ such that $\rprt\langle u,\nabla\varrho_j(x)\rangle<-\varepsilon$ for $j\in J_p$, $\|x-p\|<r$ and $\|u-v\|<\varepsilon$, and such that $B(p,r)\subset\Omega_j$ for $j\notin J_p$. For $\xi\in\overline\Omega\cap B(p,r/2)$, $\|u-v\|<\varepsilon$ and $0<t<r/4$, the mean value theorem gives $\varrho_j(\xi+tu)<\varrho_j(\xi)-t\varepsilon\leq0$ for $j\in J_p$, so $\xi+tu\in\Omega$. So $\Omega$ satisfies the uniform cone condition near $p$ with the fixed axis $v$, and $\partial\Omega$ is Lipschitz near $p$ by the proof of \cite[Theorem~1.2.2.2]{Gri85}.
\end{proof}

\subsection{Condition {\bf (*)}}
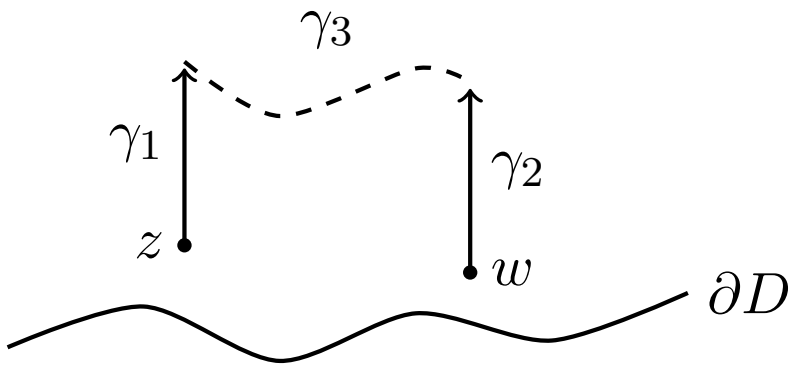
\begin{figure}[ht]
\centering
\begin{tikzpicture}[scale=0.9]
\draw[thick] plot[smooth] coordinates {(0,0.2) (1,0.5) (2,0.1) (3,0.45) (4,0.25) (5,0.6)};
\node at (5.45,0.6) {$\partial D$};
\coordinate (z) at (1.3,0.95); \coordinate (w) at (3.4,0.75);
\draw[->,thick] (1.3,0.95) -- (1.3,2.25);
\draw[->,thick] (3.4,0.75) -- (3.4,2.1);
\draw[thick,dashed] plot[smooth] coordinates {(1.3,2.3) (2,1.9) (3,2.25) (3.4,2.15)};
\fill (z) circle (1.5pt) node[left] {$z$};
\fill (w) circle (1.5pt) node[right] {$w$};
\node[left] at (1.3,1.7) {$\gamma_1$};
\node[right] at (3.4,1.5) {$\gamma_2$};
\node[above] at (2.35,2.25) {$\gamma_3$};
\end{tikzpicture}
\caption{The curves of Condition~{\bf (*)} in a Lipschitz chart.}\label{F:condition_star}
\end{figure}

The following definition is motivated by a condition used by Krantz \cite[Lemma~4.7]{Kra76} and Mercer \cite[Lemma~2.5]{Mer93a}, which is needed for the Hardy--Littlewood type argument. The two points are first moved away from the boundary at a linear rate and then joined at a height comparable to their distance (Figure~\ref{F:condition_star}).

\begin{definition}\label{D:Condition_star}
Let $D$ be a domain in a Riemannian manifold $(X,g)$ and $p\in\partial D$. We say that $D$ satisfies \emph{Condition~{\bf (*)} near $p$} if there exist open neighborhoods $W\Subset U^\prime$ of $p$ and $C_*\geq1$ such that for all $z,w\in W\cap D$, with $\ell\defeq d_g(z,w)$, there exist absolutely continuous curves $\gamma_1,\gamma_2,\gamma_3:[0,1]\longrightarrow U^\prime\cap D$ with $\gamma_1(0)=z$, $\gamma_2(0)=w$, $\gamma_3(0)=\gamma_1(1)$, $\gamma_3(1)=\gamma_2(1)$, such that for all $t\in[0,1]$
\[
\delta_D(\gamma_1(t))\geq \frac{\delta_D(z)+t\ell}{C_*},\qquad \delta_D(\gamma_2(t))\geq \frac{\delta_D(w)+t\ell}{C_*},\qquad \delta_D(\gamma_3(t))\geq\frac{\ell}{C_*},
\]
and $\|\gamma_j^\prime(t)\|_g\leq C_*\,\ell$ for almost every $t$. A bounded domain satisfies Condition~{\bf (*)} if it does so near every boundary point.
\end{definition}

\begin{remark}\label{R:Condition_star}
The neighborhoods in Condition~{\bf (*)} may be shrunk. If $U^{\prime\prime}$ is a neighborhood of $p$ and $B_g(p,(1+4C_*)\varepsilon)\subset U^\prime\cap U^{\prime\prime}$, then Condition~{\bf (*)} holds with the same $C_*$ and with $U^\prime\cap U^{\prime\prime}$ and $W\cap B_g(p,\varepsilon)$, since each $\gamma_j$ has length at most $C_*\ell<2C_*\varepsilon$.
\end{remark}

\begin{lemma}\label{L:Lipschitz_Condition_star}
If $\partial\Omega$ is Lipschitz near $p\in\partial\Omega$, then $\Omega$ satisfies Condition~{\bf (*)} near $p$. In particular, every bounded domain with Lipschitz boundary satisfies Condition~{\bf (*)}.
\end{lemma}
\begin{proof}
Let $(\Psi,\mathcal C)$, $L$, $r_2$ and $s_2$ be as in Lemma~\ref{L:Lipschitz_chart}. Every $x\in\mathcal C\cap\Omega$ is $x=b(\zeta_x)+t_x\mathbf n$. Put $U^\prime\defeq\Psi\big(B_H(0,r_2)\times(-s_2,s_2)\big)$, choose $r_3<r_2$ and $s_3>0$ with $s_3+2(1+L)(r_3+s_3)<s_2$, and put $W\defeq\Psi\big(B_H(0,r_3)\times(-s_3,s_3)\big)$. Let $z\neq w$ in $W\cap\Omega$ and $\ell\defeq\|z-w\|$. Then $\|\zeta_z-\zeta_w\|\leq\ell$ and $|t_z-t_w|\leq \ell+|\chi(\zeta_z)-\chi(\zeta_w)|\leq(1+L)\ell$. Put $T\defeq\max\{t_z,t_w\}+\ell<s_2$ and
\[
\gamma_1(t)\defeq b(\zeta_z)+\big(t_z+t(T-t_z)\big)\mathbf n,\ \gamma_2(t)\defeq b(\zeta_w)+\big(t_w+t(T-t_w)\big)\mathbf n,\ \gamma_3(t)\defeq b\big((1-t)\zeta_z+t\zeta_w\big)+T\mathbf n .
\]
{\em Claim 1.} $\delta_\Omega(\gamma_1(t))\geq c_L(\delta_\Omega(z)+t\ell)$. Indeed, by Lemma~\ref{L:Lipschitz_chart}, $\delta_\Omega(\gamma_1(t))\geq c_L(t_z+t(T-t_z))$, and $t_z\geq\delta_\Omega(z)$ and $T-t_z\geq\ell$.

{\em Claim 2.} $\delta_\Omega(\gamma_2(t))\geq c_L(\delta_\Omega(w)+t\ell)$, in the same way.

{\em Claim 3.} $\delta_\Omega(\gamma_3(t))\geq c_LT\geq c_L\ell$ by Lemma~\ref{L:Lipschitz_chart}.

Finally, $\|\gamma_1^\prime\|=T-t_z\leq(2+L)\ell$ and $\|\gamma_2^\prime\|\leq(2+L)\ell$ by the bound on $|t_z-t_w|$, and $\gamma_3$ is $\sqrt{1+L^2}\,\ell$-Lipschitz. So Condition~{\bf (*)} holds with $C_*\defeq\max\{c_L^{-1},2+L\}$. Only the Lipschitz continuity of $\chi$ was used.
\end{proof}

\begin{lemma}\label{L:delta_comparison_biholo}
Let $\Omega, \Omega^\prime \subset \C^d$ be domains, $p\in\partial\Omega$, $V$ an open ball centered at $p$, and $\psi$ a $C^1$-diffeomorphism from a neighborhood of $\overline V$ onto an open set with $\psi(V\cap\Omega)=\psi(V)\cap\Omega^\prime$. Then there are a neighborhood $W\subset V$ of $p$ and $C\geq1$ with $C^{-1}\delta_{\Omega^\prime}(\psi(z))\leq\delta_\Omega(z)\leq C\delta_{\Omega^\prime}(\psi(z))$ for $z\in W\cap\Omega$.
\end{lemma}
\begin{proof}
By the inverse function theorem, injectivity and compactness, $\psi$ is $\Lambda$-bi-Lipschitz on $\overline V$ for some $\Lambda\geq1$, and $\psi(V\cap\partial\Omega)=\psi(V)\cap\partial\Omega^\prime$. If $R$ is the radius of $V$ and $z\in B(p,R/2)\cap\Omega$, a nearest point $\xi\in\partial\Omega$ to $z$ lies in $V$, so $\delta_{\Omega^\prime}(\psi(z))\leq\|\psi(z)-\psi(\xi)\|\leq\Lambda\delta_\Omega(z)$. Symmetrically, if $B(\psi(p),2R^\prime)\subset\psi(V)$ and $\psi(z)\in B(\psi(p),R^\prime)$, then $\delta_\Omega(z)\leq\Lambda\delta_{\Omega^\prime}(\psi(z))$.
\end{proof}

\begin{lemma}\label{L:Condition_star_invariance}
Let $\Omega, \Omega^\prime, p, V, \psi$ be as in Lemma~\ref{L:delta_comparison_biholo}. If $\Omega^\prime$ satisfies Condition~{\bf (*)} near $\psi(p)$, then $\Omega$ satisfies Condition~{\bf (*)} near $p$.
\end{lemma}
\begin{proof}
Let $\Lambda$, $W$ and $C$ be as in Lemma~\ref{L:delta_comparison_biholo} and its proof. By Remark~\ref{R:Condition_star}, the sets of Condition~{\bf (*)} for $\Omega^\prime$ at $\psi(p)$ may be taken inside $\psi(W)$. For $z,w$ near $p$ let $\widetilde\gamma_j$ be the curves for $\psi(z),\psi(w)$ and $\gamma_j\defeq\psi^{-1}\circ\widetilde\gamma_j$. With $\ell=\|z-w\|$ and $\ell^\prime=\|\psi(z)-\psi(w)\|\in[\Lambda^{-1}\ell,\Lambda\ell]$, we get $\|\gamma_j^\prime\|\leq\Lambda^2C_*\ell$ and, for instance, $\delta_\Omega(\gamma_1(t))\geq C^{-1}\delta_{\Omega^\prime}(\widetilde\gamma_1(t))\geq(\delta_\Omega(z)+t\ell)/(C^2\Lambda C_*)$.
\end{proof}

\subsection{\texorpdfstring{$m$}{m}-convex, convexifiable and \texorpdfstring{$m$}{m}-type domains}

\begin{definition}[{Mercer \cite[Definition~2.7]{Mer93b}}]\label{D:m_convex}
A bounded convex domain $\Omega \subset \C^d$ is \emph{$m$-convex}, $m \geq 1$, if there is $C> 0$ such that $\delta_{\Omega}(z; v) \leq C\, \delta_{\Omega}(z)^{1/m}$ for all $z \in \Omega$ and $v \in \C^d \setminus \{0\}$.
\end{definition}

Strongly convex domains are $2$-convex \cite{Mer93b}, and smoothly bounded convex domains of finite line type $m$ are $m$-convex \cite[Proposition~9.1]{Zim16}. A non-empty intersection of finitely many $m$-convex domains is $m$-convex, since $\delta_{\cap_j\Omega_j}(z;v)\leq\min_j\delta_{\Omega_j}(z;v)\leq C\,\delta_{\cap_j\Omega_j}(z)^{1/m}$.

A generalization of the above definition to non-convex domains would be to ask that $\delta_\Omega(z;v)\leq C\delta_\Omega(z)^{1/m}$ for $z$ near a boundary point. For convex and $\C$-convex domains this condition gives a lower bound for the Kobayashi--Royden metric (Lemma~\ref{L:m_convex_m_type} and Remark~\ref{R:sources_m_type}(1)), and it is this lower bound which our proofs use. So we define the $m$-type condition by the lower bound itself.

\begin{definition}\label{D:m_type}
Let $\Omega\subset\C^d$ be a domain, $\mathscr U\subset\C^d$ open, and $\phi:[0,+\infty)\longrightarrow[0,+\infty)$ continuous and non-decreasing with $\phi(r)>0$ for $r>0$. Then $\Omega$ satisfies a \emph{$\phi$-lower bound on $\mathscr U$} if there exists $c>0$ with
\[
\dkoba_\Omega(w;v)\geq c\,\|v\|\,\phi\big(\delta_\Omega(w)\big)^{-1}\qquad\text{for all } w\in\mathscr U\cap\Omega,\ v\in\C^d .
\]
If $\int_0^1\phi(r)r^{-1}dr<+\infty$ (the Dini condition), this is a \emph{Dini-type lower bound}. For $m\geq1$, $\Omega$ is \emph{of $m$-type near} $q\in\partial\Omega$ if it satisfies a $\phi$-lower bound with $\phi(r)=r^{1/m}$ on a neighborhood of $q$, and a bounded domain is \emph{of $m$-type} if it is of $m$-type near every boundary point.
\end{definition}


\begin{definition}\label{D:convexifiable}
A domain $\Omega \subset \C^d$ is \emph{convexifiable} (resp. \emph{$\C$-convexifiable}, \emph{$m$-convexifiable}) near $p\in\partial\Omega$ if there are a bounded open neighborhood $U$ of $p$ and a biholomorphism $\psi$ from a neighborhood of $\overline U$ onto an open subset of $\C^d$ such that $U\cap\Omega$ is connected and $\psi(U\cap\Omega)$ is a bounded convex (resp. $\C$-convex, $m$-convex) domain. A bounded domain is convexifiable (resp. $\C$-convexifiable, $m$-convexifiable) if it is so near every boundary point.
\end{definition}

Here a domain is $\C$-convex if its intersection with every complex line is connected and simply connected. If $\partial\Omega$ is $C^2$-smooth and strongly pseudoconvex near $p$, then $\Omega$ is $2$-convexifiable near $p$. Indeed, by Narasimhan's lemma \cite{Kra01}, after a local biholomorphism $\psi$ the domain $\psi(\Omega)$ is given near $\psi(p)$ by a $C^2$-smooth function $r$ with positive definite real Hessian, and for small $\varepsilon$ the domain $\psi(U\cap\Omega)$, $U\defeq\psi^{-1}(B(\psi(p),\varepsilon))$, is uniformly convex with defining function $\max\{r(w),\|w-\psi(p)\|^2-\varepsilon^2\}$, hence $2$-convex by Example~\ref{Ex:SHL}(1), Corollary~\ref{C:SHL_two_type} and Lemma~\ref{L:m_convex_m_type}(1). By Lemmas~\ref{L:Lipschitz_Condition_star} and \ref{L:Condition_star_invariance}, bounded convexifiable domains satisfy Condition~{\bf (*)}.

\begin{lemma}\label{L:m_convex_m_type}
Let $\Omega\subset\C^d$ be a bounded domain and $m\geq1$.
\begin{enumerate}
\item If $\Omega$ is convex, then $\Omega$ is $m$-convex if and only if it is of $m$-type. Moreover, if $\Omega$ is $m$-convex with constant $C$, then $\dkoba_\Omega(z;v)\geq \|v\|\,\delta_\Omega(z)^{-1/m}/(2C)$.
\item If $\Omega$ is $m$-convexifiable near $p\in\partial\Omega$, then $\Omega$ is of $m$-type near $p$.
\end{enumerate}
\end{lemma}
\begin{proof}
(1) For bounded convex domains, Graham's estimate \cite{Gra91} (see \cite[Result~2.8]{BZ17}) gives
\[
\frac{\|v\|}{2\,\delta_\Omega(z;v)}\leq\dkoba_\Omega(z;v)\leq\frac{\|v\|}{\delta_\Omega(z;v)} .
\]
The left inequality gives the lower bound. Conversely, the right inequality gives $\delta_\Omega(z;v)\lesssim\delta_\Omega(z)^{1/m}$ near $\partial\Omega$, and on the remaining compact set $\delta_\Omega(z;v)\leq\mathrm{diam}(\Omega)\lesssim\delta_\Omega(z)^{1/m}$.

(2) Let $U,\psi$ be as in Definition~\ref{D:convexifiable}, $G\defeq\psi(U\cap\Omega)$ $m$-convex with constant $C_G$, $V\Subset U$ a ball centered at $p$, and $\Lambda$ a bi-Lipschitz constant of $\psi$ on $\overline V$. For $z\in V\cap\Omega$, Lemma~\ref{L:Royden_localization}, Result~\ref{R:Kobayashi_facts}(2) and part~(1) give $\dkoba_\Omega(z;v)\geq C^{-1}\dkoba_G(\psi(z);\psi^\prime(z)v)\geq\|v\|\delta_G(\psi(z))^{-1/m}/(2CC_G\Lambda)$, and $\delta_G(\psi(z))\lesssim\delta_\Omega(z)$ near $p$ by Lemma~\ref{L:delta_comparison_biholo}.
\end{proof}

The next observation shows that D'Angelo finite type domains are of $m$-type
for some $m\geq1$, with an explicit $m$; see Remark~\ref{R:finite_type_history} for other proofs.

\begin{lemma}\label{L:finite_type_m_type}
Let $\Omega\subset\C^d$ be a bounded pseudoconvex domain with
$C^\infty$-smooth boundary, and let $p\in\partial\Omega$ be a point of finite
D'Angelo type $T$. Then $\Omega$ is of $m$-type near $p$ with $m=2k(k+1)$, for
every integer $k>T^d$. In particular, smoothly bounded pseudoconvex domains of
finite D'Angelo type are of $m$-type for some $m\geq1$.
\end{lemma}
\begin{proof}
By a theorem of Edigarian \cite[Proposition~3.1 and its proof]{Edi26b}, for every integer
$k>T^d$ there are a neighborhood $U$ of $p$ and $c>0$ with
$\dkoba_\Omega(z;v)\geq c\|v\|\delta_\Omega(z)^{-1/(2k(k+1))}$ for
$z\in U\cap\Omega$, which is the $m$-type condition near $p$ with
$m=2k(k+1)$. For the second assertion, cover $\partial\Omega$ by finitely many
such neighborhoods $U_j$ on which $\delta_\Omega<1$, and take $m$ the largest
of their exponents, since $\delta_\Omega^{-1/m_j}\geq\delta_\Omega^{-1/m}$ for
$m_j\leq m$.
\end{proof}
\begin{remark}\label{R:finite_type_history}
Lower bounds of this kind were first obtained by Diederich and Forn\ae ss \cite{DF79} for pseudoconvex
domains with real-analytic boundary, and they used them to prove the H\"older continuity of proper
holomorphic maps onto such domains. Cho \cite{Cho92} proved the lower bound used in
Lemma~\ref{L:finite_type_m_type} near smooth pseudoconvex boundary points of finite type, using the work of
Catlin \cite{Cat87,Cat89}. In \cite[Theorem~9.2]{Cat87}, Catlin asserts that a point of finite type admits
bounded weights that are plurisubharmonic on a full neighborhood of the point and whose Levi forms are
large near the boundary. The Lean~4 formalization \cite{SarLean} of Catlin's work shows that this fails as
printed, and proves a corrected version in which the weights are plurisubharmonic only on
$U\cap\overline\Omega$, where $U$ is a neighborhood of the point. It is shown in \cite[Corollary~1.6]{SarKob},
by an analytic disc argument, that these corrected weights suffice to obtain a lower bound of the form used
in Lemma~\ref{L:finite_type_m_type}, with an explicit exponent. Thus this lower bound can be obtained from a
form of Catlin's theorem whose proof has been checked in Lean~4. A proof that avoids Catlin's work
altogether was given recently by Edigarian \cite[Proposition~3.1]{Edi26b}. From the point of view of the
$\overline\partial$-Neumann problem, McNeal \cite{McN92} showed that if a subelliptic estimate holds near
$p$, then the Bergman metric satisfies a lower bound of the same kind near $p$. Since the Bergman and
Kobayashi metrics are comparable on HHR domains (Result~\ref{R:Yeung}), for such domains a subelliptic
estimate near $p$ also gives the $m$-type condition near $p$.
\end{remark}

\begin{remark}\label{R:sources_m_type}
Further sources of Dini-type lower bounds are the following.
\begin{enumerate}
\item \emph{$\C$-convex domains.} If $\Omega$ is $\C$-convex and contains no complex line, then $\dkoba_\Omega(z;v)\geq\|v\|/(4\delta_\Omega(z;v))$ \cite[Proposition~1]{NPZ11}. Hence a $\C$-convex domain with $\delta_\Omega(z;v)\leq C\delta_\Omega(z)^{1/m}$ is of $m$-type near every boundary point.
\item \emph{Log-type convex domains.} A bounded convex domain is log-type convex \cite[Definition~1.1]{LW21} if $\delta_\Omega(z;v)\leq C|\log\delta_\Omega(z)|^{-(1+\nu)}$ for some $C,\nu>0$. By Graham's estimate it satisfies the Dini-type lower bound with $\phi(r)=2C|\log r|^{-(1+\nu)}$ for small $r$, and it need not be of $m$-type for any $m$.
\item \emph{Planar domains.} In $\C$ the condition $\delta_\Omega(z;v)\leq C\delta_\Omega(z)$ holds for every domain, since there is only one complex direction, but the lower bound of Definition~\ref{D:m_type} needs more. If $\Omega\subset\C$ is hyperbolic with uniformly perfect boundary, then $\dkoba_\Omega(z;v)\geq c|v|/\delta_\Omega(z)$, by a theorem of Beardon and Pommerenke \cite{BP78}, as quoted in \cite[Theorem~1.1]{Sug15}. Integrating this bound along curves shows that such domains have lower log growth globally. In particular, bounded planar domains with Lipschitz boundary are of $1$-type and have lower log growth; for the $1$-type property see also \cite[Lemma~2.5 and the proof of Proposition~2.6]{BZ23}. The punctured disc is not of $1$-type.
\item \emph{Intersections.} If $\Omega_1,\dots,\Omega_k\subset\C^d$ are domains, $\Omega\defeq\bigcap_j\Omega_j$ is a domain, $q\in\partial\Omega$, and each $\Omega_j$ with $q\in\partial\Omega_j$ satisfies a $\phi$-lower bound near $q$, then so does $\Omega$: near $q$ we have $\delta_\Omega=\min\{\delta_{\Omega_j}:q\in\partial\Omega_j\}$, while $\dkoba_\Omega\geq\dkoba_{\Omega_j}$ and $\phi$ is non-decreasing. In particular, a finite intersection of bounded domains of $m$-type is of $m$-type when it is a domain. With Lemmas~\ref{L:intersection_Lipschitz} and \ref{L:finite_type_m_type}, an intersection of finitely many smoothly bounded pseudoconvex domains of finite type whose defining functions have linearly independent gradients at common boundary points has Lipschitz boundary and is of $m$-type, with $m$ the largest of the types, so it can serve as the target in Theorems~\ref{T:different_dimensions} and \ref{T:proper_Holder}.
\end{enumerate}
\end{remark}

\subsection{Strongly hyperconvex Lipschitz domains}\label{SS:SHL}
The following class was introduced by Charabati \cite[Definition~2.1]{Cha15}.

\begin{definition}\label{D:SHL}
A bounded domain $\Omega\subset\C^d$ is \emph{strongly hyperconvex Lipschitz} (SHL) if there exist a neighborhood $\Omega^\prime$ of $\overline{\Omega}$ and a Lipschitz plurisubharmonic function $\rho:\Omega^\prime\longrightarrow\R$ such that $\rho<0$ in $\Omega$, $\partial\Omega=\{\rho=0\}$, and $\rho-c\|z\|^2$ is plurisubharmonic on $\Omega$ for some $c>0$.
\end{definition}

The idea of the following proposition goes back to Sibony \cite{Sib81} (see also \cite[Section~4.2]{JP13}). We state it without any smoothness assumption on $u$, with the Hessian bound on the whole domain, and include the short proof.

\begin{proposition}\label{P:Sibony_estimate}
Let $\Omega\subset\C^d$ be a domain, and let $u:\Omega\longrightarrow[-\infty,0)$ be a plurisubharmonic function such that $u-c\|z\|^2$ is plurisubharmonic for some $c>0$. Then $\dkoba_\Omega(z;v)\geq\sqrt{c}\,\|v\|/\sqrt{-u(z)}$ for every $z\in\Omega$ with $u(z)>-\infty$ and every $v\in\C^d$.
\end{proposition}
\begin{proof}
Put $\widetilde u(w)\defeq u(w)-c\|w-z\|^2$, which is plurisubharmonic. Let $\varphi\in\hol(\unitdisk,\Omega)$ with $\varphi(0)=z$, $\alpha\varphi^\prime(0)=v$, and $\varphi(\zeta)=z+\sum_{k\geq1}a_k\zeta^k$. For $0<\varrho<1$, the sub-mean value property of $\widetilde u\circ\varphi$, $u<0$ and Parseval's identity give
\[
u(z)\leq\frac1{2\pi}\int_0^{2\pi}\widetilde u\big(\varphi(\varrho e^{\sqrt{-1}t})\big)\,dt\leq-c\sum_{k\geq1}\|a_k\|^2\varrho^{2k}\leq-c\,\varrho^2\|\varphi^\prime(0)\|^2 .
\]
Letting $\varrho\to1$ gives $\|v\|/\alpha\leq\sqrt{-u(z)/c}$, and the claim follows.
\end{proof}

\begin{corollary}\label{C:SHL_two_type}
Let $\Omega$, $u$ and $c$ be as in Proposition~\ref{P:Sibony_estimate}, and suppose that $-u(z)\leq M_0\,\delta_\Omega(z)^\tau$ for $z\in\mathscr U\cap\Omega$, where $\mathscr U$ is open and $M_0,\tau>0$. Then $\dkoba_\Omega(z;v)\geq\sqrt{c/M_0}\,\|v\|\,\delta_\Omega(z)^{-\tau/2}$ on $\mathscr U\cap\Omega$. In particular, every SHL domain is of $2$-type.
\end{corollary}
\begin{proof}
The first assertion follows from Proposition~\ref{P:Sibony_estimate}. If $\rho$ is as in Definition~\ref{D:SHL} and $L_\rho$-Lipschitz, then $-\rho(z)=\rho(\xi)-\rho(z)\leq L_\rho\,\delta_\Omega(z)$ for a nearest point $\xi\in\partial\Omega$, so we may take $u=\rho|_\Omega$ and $\tau=1$.
\end{proof}

\begin{example}\label{Ex:SHL}
The following domains are SHL (see \cite[Examples~2.2]{Cha15}).
\begin{enumerate}
\item Bounded \emph{uniformly convex} domains, that is, $\Omega=\{\rho<0\}$ for a Lipschitz function $\rho$ on a convex neighborhood of $\overline\Omega$ with $\rho-c\|z\|^2$ convex.
\item Bounded strongly pseudoconvex domains with $C^2$-smooth boundary, with a strictly plurisubharmonic defining function.
\end{enumerate}
\end{example}

\section{Boundary estimates of the Kobayashi distance and the Hopf lemma}\label{S:Estimates}

\subsection{Logarithmic growth of the Kobayashi distance}

\begin{definition}\label{D:log_growth}
Let $\Omega\subset\C^d$ be a domain, $\mathscr U\subset\C^d$ open, and $\alpha,\beta>0$. We say that $\Omega$ has {\em upper $\alpha$-log growth on $\mathscr U$} (resp. {\em lower $\beta$-log growth on $\mathscr U$}) if for some (hence every) $o\in\Omega$ there exists $C>0$ such that for all $z\in\mathscr U\cap\Omega$
\[
\koba_\Omega(o,z)\leq\alpha\log\frac{1}{\delta_\Omega(z)}+C\qquad\Big(\text{resp. }\koba_\Omega(o,z)\geq\beta\log\frac{1}{\delta_\Omega(z)}-C\Big).
\]
These hold {\em near} $q\in\partial\Omega$ if they hold on a neighborhood of $q$, and {\em globally} if they hold with $\mathscr U=\C^d$.
\end{definition}

If $\Omega$ is bounded and has upper $\alpha_p$-log growth (resp. lower $\beta_p$-log growth) near every $p\in\partial\Omega$, then, covering $\partial\Omega$ by finitely many such neighborhoods, $\Omega$ has upper $\max_j\alpha_{p_j}$-log growth (resp. lower $\min_j\beta_{p_j}$-log growth) globally, since $\koba_\Omega(o,\cdot)$ is bounded and $\delta_\Omega$ is bounded below on the remaining compact set.

\subsection{Upper estimates and the Hopf lemma under an interior cone condition}
Plurisubharmonic functions are assumed $\not\equiv-\infty$. For a unit vector $v\in\C^d$ and $a\in(0,1)$ let $\Gamma(v,\pi a)\defeq\{x\in\C^d:\rprt\langle x,v\rangle>\cos(\pi a/2)\,\|x\|\}$ be the open cone with vertex $0$, axis $v$ and aperture $\pi a$.

\begin{definition}\label{D:interior_cone}
Let $\Omega\subset\C^d$ be a domain, $q\in\partial\Omega$ and $a\in(0,1)$. We say that $\Omega$ satisfies the \emph{interior cone condition with aperture $\pi a$ near $q$} if there are $r>0$ and a bounded open neighborhood $V$ of $q$ such that every $w\in V\cap\Omega$ can be written as $w=\xi_w+t_wv_w$, where $\xi_w\in\partial\Omega$, $v_w$ is a unit vector, $t_w\in(0,r)$, and $\big(\xi_w+\Gamma(v_w,\pi a)\big)\cap B(\xi_w,r)\subset\Omega$.
\end{definition}

This is the local form of the interior cone conditions of Mercer \cite[Definition~1.3]{Mer93a}, of Bharali and Zimmer \cite[Definition~2.2]{BZ17} when the point on the axis is required to lie in the truncated cone, and of Banik \cite[Definition~1.4]{Ban24}. All bounded domains with Lipschitz boundary satisfy the interior cone condition. More precisely, if $\partial\Omega$ is Lipschitz near $q$ with constant $L$, then Definition~\ref{D:interior_cone} holds near $q$ with $a=\frac2\pi\arctan(1/L)$, and if $\partial\Omega$ is $C^1$-smooth near $q$, it holds for every $a\in(0,1)$, that is, with an aperture as close to $\pi$ as we wish. Indeed, in a Lipschitz chart, $\Gamma(\mathbf n,\pi a)=\{\mathcal Ah+\tau\mathbf n: h\in H,\ \tau>L\|h\|\}$, so this follows from the truncated cones of Section~\ref{SS:Lipschitz}, since every point of $\Omega$ near $q$ is of the form $b(\zeta)+t\mathbf n$. The cone condition also holds at some points near which the boundary is not Lipschitz, for instance at the points of a slit in a planar domain.

The following Hopf lemma is due to Mercer \cite[Proposition~1.4]{Mer93a} (see also \cite[Result~4.3]{BMa25}), who states it for bounded domains satisfying his cone condition near every boundary point. Its local form is stated by Banik \cite[Result~3.2]{Ban24}, and a Hopf lemma of this kind is used by Bharali and Zimmer in their extension theorem for proper holomorphic maps \cite[Theorem~1.5]{BZ17}. The proof compares a negative subharmonic function on the planar sectors $\{\xi_w+\omega v_w:|\omega|<r,\ |\arg\omega|<\pi a/2\}\subset\Omega$, mapped onto a half-disc by $\omega\mapsto(\omega/r)^{1/a}$, with a harmonic function.

\begin{result}[{Mercer \cite[Proposition~1.4]{Mer93a}}]\label{R:cone_Hopf}
Let $\Omega\subset\C^d$ be a domain which satisfies the interior cone condition with aperture $\pi a$ near $q\in\partial\Omega$, and let $V$ be as in Definition~\ref{D:interior_cone}. Then for every negative plurisubharmonic function $u$ on $\Omega$ there is $c>0$ with $u\leq-c\,\delta_\Omega^{1/a}$ on $V\cap\Omega$.
\end{result}

The upper estimate for domains with an interior cone condition is due to Bharali and Zimmer \cite[Lemma~2.3]{BZ17}, and its local form to \cite[Lemma~2.2]{BZ23}; in both the exponent is not explicit. We need it with the explicit exponent $\frac1{2a}$.

\begin{lemma}\label{L:cone_growth}
Let $\Omega\subset\C^d$ be a domain which satisfies the interior cone condition with aperture $\pi a$ near $q\in\partial\Omega$, and let $V$ be as in Definition~\ref{D:interior_cone}. Then $\Omega$ has upper $\frac1{2a}$-log growth on $V$. In particular, if $\partial\Omega$ is $C^1$-smooth near $q$, then $\Omega$ has upper $(\frac12+\epsilon)$-log growth near $q$ for every $\epsilon>0$.
\end{lemma}
\begin{proof}
Let $r$ be as in Definition~\ref{D:interior_cone}, $S\defeq\{\omega\in\C:|\omega|<r,\ |\arg\omega|<\pi a/2\}$, and let $E(\omega)\defeq(\omega/r)^{1/a}$, a biholomorphism of $S$ onto $H^+\defeq\{\zeta\in\unitdisk:\rprt\zeta>0\}$. For $w\in V\cap\Omega$ let $\xi_w,v_w,t_w$ be as in Definition~\ref{D:interior_cone} and $\iota_w(\omega)\defeq\xi_w+\omega v_w$. Since $\rprt\langle\omega v_w,v_w\rangle=\rprt\omega$, the map $\iota_w$ sends $S$ into the truncated cone $\big(\xi_w+\Gamma(v_w,\pi a)\big)\cap B(\xi_w,r)\subset\Omega$, and $\delta_\Omega(\iota_w(s))\geq\min\{s\sin(\pi a/2),r-s\}$ for $0<s<r$. Put $b_w\defeq\iota_w(r2^{-a})=\iota_w(E^{-1}(1/2))$. Then $\delta_\Omega(b_w)\geq c_0\defeq r\min\{2^{-a}\sin(\pi a/2),1-2^{-a}\}$ and $\|b_w-w\|<r$, so all $b_w$ lie in the compact set $\{x\in\Omega:\distance(x,V)\leq r,\ \delta_\Omega(x)\geq c_0\}$. Since $B(1/2,1/2)\subset H^+$, we have $\koba_{H^+}(x,1/2)\leq\frac12\big|\log\frac x{1-x}\big|\leq\frac12\log\frac1{\min\{x,1-x\}}$ for $0<x<1$. For $0<s<r$ the point $x\defeq E(s)=(s/r)^{1/a}$ satisfies $1-x\geq1-s/r$, so Result~\ref{R:Kobayashi_facts}(2) gives
\[
\koba_\Omega(\iota_w(s),b_w)\leq\koba_{H^+}\big(E(s),1/2\big)\leq\max\Big\{\frac1{2a}\log\frac rs,\ \frac12\log\frac r{r-s}\Big\}.
\]
Let $\varepsilon\defeq\delta_\Omega(w)\leq t_w$. If $r-t_w\geq\varepsilon/2$, we take $s=t_w$. Otherwise $w^\prime\defeq\iota_w(t_w-\varepsilon/2)\in B(w,\varepsilon)$, so $\koba_\Omega(w,w^\prime)\leq\koba_{B(w,\varepsilon)}(w,w^\prime)=\frac12\log3$, and we take $s=t_w-\varepsilon/2$, for which $s\geq\varepsilon/2$ and $r-s\geq\varepsilon/2$. In both cases $\koba_\Omega(w,b_w)\leq\frac1{2a}\log\frac{2r}\varepsilon+\frac12\log3$, since $a<1$ and $\varepsilon<r$. The last assertion follows, since a $C^1$-smooth boundary satisfies the cone condition for every $a\in(0,1)$.
\end{proof}

At $C^{1,\Dini}$-smooth boundary points the exponent $\frac12$ is attained.

\begin{result}[{Nikolov--Andreev \cite[Theorem~7]{NA17a}}]\label{R:Nikolov_Andreev}
Let $\Omega\subset\C^d$ be a domain and $p\in\partial\Omega$ a point near which $\partial\Omega$ is $C^{1,\Dini}$-smooth. Then for every $c>1+\sqrt2/2$ there is a neighborhood $U$ of $p$ such that $\koba_\Omega(z,w)\leq\log\big(1+c\|z-w\|/\sqrt{\delta_\Omega(z)\delta_\Omega(w)}\big)$ for all $z,w\in U\cap\Omega$.
\end{result}

In particular, $\Omega$ has upper $\frac12$-log growth near such a point $p$.

\subsection{Lower estimates}
For convex and $\C$-convex domains there are better bounds.

\begin{result}[{Mercer \cite[Proposition~2.4]{Mer93b}; see also \cite[(2)]{Nik14}}]\label{L:convex_lower}
Let $\Omega\subsetneq\C^d$ be a convex domain. Then $\koba_\Omega(z,w)\geq c_\Omega(z,w)\geq\frac12\big|\log\frac{\delta_\Omega(z)}{\delta_\Omega(w)}\big|$ for all $z,w\in\Omega$. In particular, $\Omega$ has lower $\frac12$-log growth globally.
\end{result}

A similar bound holds for $\C$-convex domains.

\begin{result}[{Nikolov \cite[Proposition~2]{Nik14}}]\label{R:C_convex_lower}
If $\Omega\subsetneq\C^d$ is $\C$-convex, then $c_\Omega(z,w)\geq\frac14\log\frac{\delta_\Omega(z)}{4\,\delta_\Omega(w)}$ for all $z,w\in\Omega$.
\end{result}

Since $c_\Omega$ is symmetric and $c_\Omega\leq\koba_\Omega$, this gives
\begin{equation}\label{E:C_convex_lower}
\koba_\Omega(z, w)\geq\frac{1}{4}\left|\log\frac{\delta_{\Omega}(z)}{\delta_{\Omega}(w)}\right| - \frac{1}{2}\log 2\qquad\text{for all } z,w\in\Omega ,
\end{equation}
so a $\C$-convex domain $\Omega\subsetneq\C^d$ has lower $\frac14$-log growth globally. Next, we shall see that in the presence of visibility these bounds can be localized. The proof is a simple application of the additive localization of the Kobayashi distance \cite[Theorem~1.3]{Sar23}, see also \cite[Theorem~1.4]{BNT22}.

\begin{proposition}\label{P:localized_lower}
Let $D\subset\C^d$ be a Kobayashi hyperbolic domain which is weakly visible near $p\in\partial D$. If $D$ is convexifiable near $p$, then $D$ has lower $\frac12$-log growth near $p$. If $D$ is $\C$-convexifiable near $p$, and either $\partial D$ is Lipschitz near $p$ or $D$ is a weak visibility domain, then $D$ has lower $\frac14$-log growth near $p$.
\end{proposition}
\begin{proof}
Let $U,\psi$ be as in Definition~\ref{D:convexifiable}, $G\defeq\psi(U\cap D)$, and $U^\prime$ a neighborhood of $p$ such that distinct points of $U^\prime\cap\partial D$ are weakly visible. Choose an open neighborhood $U_1\subset U\cap U^\prime$ of $p$ with $U_1\cap D$ connected. In the convexifiable case take $U_1\defeq\psi^{-1}(B(\psi(p),\varepsilon))$ with $\varepsilon$ small, in the $\C$-convexifiable weak visibility case $U_1\defeq U$, and in the Lipschitz case $U_1\defeq\Psi\big(B_H(0,r^\prime)\times(-s^\prime,s^\prime)\big)$ for a Lipschitz chart. By \cite[Theorem~1.3]{Sar23}, for every open $W\Subset U_1$ containing $p$ there is $C>0$ with $\koba_{U_1\cap D}\leq\koba_D+C$ on $W\cap D$. For fixed $o^\prime\in W\cap D$ and $z\in W\cap D$ we get $\koba_D(o^\prime,z)\geq\koba_{U_1\cap D}(o^\prime,z)-C\geq\koba_{U\cap D}(o^\prime,z)-C=\koba_G(\psi(o^\prime),\psi(z))-C$, and Result~\ref{L:convex_lower} (resp. \eqref{E:C_convex_lower}) and Lemma~\ref{L:delta_comparison_biholo} give the claim.
\end{proof}

\begin{result}[{Bharali--Zimmer \cite[Theorem~1.4 and Lemma~2.3]{BZ17}}]\label{L:Goldilocks}
Let $\Omega\subset\C^d$ be a bounded domain which satisfies a Dini-type lower bound near every boundary point, for instance a bounded domain of $m$-type. If $\Omega$ has upper $\alpha$-log growth globally for some $\alpha>0$, for instance if $\Omega$ satisfies an interior cone condition near every boundary point, then $\Omega$ is a visibility domain.
\end{result}

This is \cite[Theorem~1.4]{BZ17} for Goldilocks domains \cite[Definition~1.1]{BZ17}: by compactness, the Dini-type lower bound gives Condition~1 of that definition, and upper log growth is Condition~2, which an interior cone condition implies by \cite[Lemma~2.3]{BZ17}. In particular, bounded domains of $m$-type with Lipschitz boundary are visibility domains, and so are SHL domains with Lipschitz boundary, which are of $2$-type by Corollary~\ref{C:SHL_two_type}.

\subsubsection*{Local Goldilocks points and local visibility}
The two conditions in Result~\ref{L:Goldilocks} can be localized. Following Bharali and Zimmer \cite[Definition~1.3]{BZ23}, we call $q\in\partial\Omega$ a \emph{local Goldilocks point} of $\Omega$ if there is an open neighborhood $U$ of $q$ such that $\Omega$ satisfies a Dini-type lower bound on $U$ and has upper $\alpha$-log growth on $U$ for some $\alpha>0$. In \cite{BZ23} the lower bound is stated with the non-decreasing function $M_{\Omega,U}(r)\defeq\sup\{1/\dkoba_\Omega(z;v): z\in U\cap\Omega,\ \delta_\Omega(z)\leq r,\ \|v\|=1\}$, which need not be continuous. This makes no difference. Indeed, if $M$ is non-decreasing and finite with $\int_0^1M(r)r^{-1}dr<\infty$, then $\widehat M(r)\defeq r^{-1}\int_r^{2r}M(u)\,du+r$ is continuous, non-decreasing and positive on $(0,\infty)$, $\widehat M\geq M$, $\widehat M(r)\to0$ as $r\to0$, and $\int_0^1\widehat M(r)r^{-1}dr\leq\int_0^2M(u)u^{-1}du+1$ by Tonelli's theorem. By Lemma~\ref{L:cone_growth}, if $\Omega$ satisfies a Dini-type lower bound near $q$ and either an interior cone condition near $q$ or is convexifiable near $q$ (as in the proof of Lemma~\ref{L:m_convexifiable_properties}(3)), then every point of $\partial\Omega$ near $q$ is a local Goldilocks point. 
Local--global principles for visibility were proved by Bracci, Gaussier, Nikolov and Thomas \cite{BGNT24}, for visibility together with Gromov hyperbolicity, and by Nikolov, \"Okten and Thomas \cite{NOT24}, who showed that visibility is a local property of boundary points. Chandel, Gorai, Maitra and the author \cite{CGMS24} showed that a domain is a local weak visibility domain if and only if it is a weak visibility domain, and similarly for visibility, and Rawat and the author \cite[Theorems~2.12 and 2.13]{RS26} proved such a principle for an intrinsic notion of visibility, see also \cite{Sar23}. We use the principle of \cite{NOT24}, which is formulated with the following curves.

\begin{definition}[{\cite[Definitions~3 and 4]{NOT24}}]\label{D:NOT_visible}
Let $G\subset\C^d$ be a Kobayashi hyperbolic domain, $\lambda\geq1$ and $\kappa\geq0$. An absolutely continuous curve $\gamma:I\longrightarrow G$ is a \emph{$(\lambda,\kappa)$-geodesic} if $\int_{t_1}^{t_2}\dkoba_G(\gamma(t);\gamma^\prime(t))\,dt\leq\lambda\,\koba_G(\gamma(t_1),\gamma(t_2))+\kappa$ for all $t_1\leq t_2$ in $I$. A point $p\in\partial G$ is \emph{$\lambda$-visible} if for every $\kappa\geq0$ and every bounded neighborhood $W$ of $p$ there are a neighborhood $V\subset W$ of $p$ and a compact set $K\subset G$ such that every $(\lambda,\kappa)$-geodesic joining a point of $G\cap V$ to a point of $G\setminus W$ meets $K$.
\end{definition}

\begin{result}[{\cite[Theorem~15]{NOT24}}]\label{R:NOT_localization}
Let $\Omega\subset\C^d$ be a bounded domain, $p\in\partial\Omega$, $\lambda\geq1$, and $W$ a bounded neighborhood of $p$ with $\Omega\cap W$ connected. If $p$ is $\lambda$-visible for $\Omega\cap W$, then $p$ is $\lambda$-visible for $\Omega$.
\end{result}

To use Result~\ref{R:NOT_localization} for weak visibility, we need to pass from $(1,\kappa)$-geodesics to $(1,\kappa)$-almost-geodesics. This needs some care. An absolutely continuous curve may be constant on intervals, and, even when it is not, the inverse of its Kobayashi--Royden arc length function need not be absolutely continuous. For $(\lambda,\kappa)$-geodesics, $\kappa>0$, whose derivative is non-vanishing almost everywhere, Chandel, Gorai, Maitra and the author showed that the reparametrization by Kobayashi--Royden arc length is a $(\lambda,\kappa)$-almost-geodesic \cite[Propositions~2.3 and 2.6]{CGMS24}. They also showed that every $(\lambda,\kappa)$-geodesic $\gamma$ on a compact interval can be perturbed, for every small $\varepsilon>0$, to a $(\lambda,\lambda\varepsilon+\kappa)$-geodesic $\widetilde\gamma$ of this kind with $\|\gamma(t)-\widetilde\gamma(t)\|\leq\varepsilon/2$ for all $t$ \cite[Proposition~2.7]{CGMS24}. Bharali and Masanta showed that no perturbation is needed. Their Reparametrization Lemma \cite[Theorem~1.2]{BMa26} says that for every non-constant absolutely continuous curve in a Kobayashi hyperbolic complex manifold there is an absolutely continuous curve with the same image which has unit speed with respect to the Kobayashi--Royden metric. For $(\lambda,\kappa)$-geodesics, which are called $(\lambda,\kappa)$-chord-arc curves in \cite{BMa26}, this gives the following.

\begin{result}[{Bharali--Masanta \cite[Theorem~6.1(a)]{BMa26}}]\label{L:NOT_geodesics}
Let $G\subset\C^d$ be a bounded domain and $\kappa\geq0$. If $\gamma:[a,b]\longrightarrow G$ is a non-constant $(1,\kappa)$-geodesic, then there is a $(1,\kappa)$-almost-geodesic $\sigma_\gamma$ of $G$ with the same image as $\gamma$.
\end{result}

Restricting $\sigma_\gamma$ to a subinterval, and reversing its direction if necessary, we get a $(1,\kappa)$-almost-geodesic which joins the endpoints of $\gamma$ and whose image is contained in that of $\gamma$. Conversely, every $(1,\kappa)$-almost-geodesic $\sigma$ of $G$ is a $(1,\kappa)$-geodesic, since $\dkoba_G(\sigma;\sigma^\prime)\leq1$ almost everywhere, see also \cite[Remark~2.5]{CGMS24} and \cite[Theorem~6.1(b)]{BMa26}.

The following is a form of the local--global principle of \cite{CGMS24} for weak visibility near a boundary point.

\begin{proposition}\label{P:visibility_localization}
Let $\Omega\subset\C^d$ be a bounded domain, $q\in\partial\Omega$, and $U$ an open neighborhood of $q$ such that $G\defeq\Omega\cap U$ is a weak visibility domain. Then every pair $\{q^\prime,q^{\prime\prime}\}$ with $q^\prime\in U\cap\partial\Omega$ and $q^{\prime\prime}\in\partial\Omega\setminus\{q^\prime\}$ is weakly visible for $\Omega$. In particular, $\Omega$ is weakly visible near $q$.
\end{proposition}
\begin{proof}
Let $q^\prime\in U\cap\partial\Omega\subset\partial G$. First, $q^\prime$ is $1$-visible for $G$. Otherwise there are $\kappa\geq0$, a bounded neighborhood $W$ of $q^\prime$, and $(1,\kappa)$-geodesics $\gamma_n$ of $G$ from $x_n\to q^\prime$ to $y_n\in G\setminus W$ which leave every compact subset of $G$. Then a subsequence of $(y_n)$ converges to some $q^{\prime\prime}\in\partial G\setminus\{q^\prime\}$, and by Result~\ref{L:NOT_geodesics} and the remark after it there are, for large $n$, $(1,\kappa)$-almost-geodesics of $G$ joining $x_n$ and $y_n$ whose images are contained in those of the $\gamma_n$, which contradicts the weak visibility of $\{q^\prime,q^{\prime\prime}\}$ for $G$. By Result~\ref{R:NOT_localization}, applied with $W\defeq U\cap B$ for a ball $B\supset\overline\Omega$, $q^\prime$ is $1$-visible for $\Omega$. Now let $q^{\prime\prime}\neq q^\prime$, $\kappa>0$, $2r<\|q^{\prime\prime}-q^\prime\|$, and let $V\subset B(q^\prime,2r)$ and $K$ be as in Definition~\ref{D:NOT_visible} for $W=B(q^\prime,2r)$. If $B(q^\prime,\varrho)\subset V$, every $(1,\kappa)$-almost-geodesic from $B(q^\prime,\varrho)$ to $\C^d\setminus\overline{B(q^\prime,2r)}$ is a $(1,\kappa)$-geodesic by the remark after Result~\ref{L:NOT_geodesics}, so it meets $K$.
\end{proof}

\begin{proposition}\label{P:local_visibility}
Let $\Omega\subset\C^d$ be a Kobayashi hyperbolic domain and $\mathscr U\subset\C^d$ an open set such that $\Omega$ satisfies a Dini-type lower bound on $\mathscr U$ and has upper $\alpha$-log growth on $\mathscr U$ for some $\alpha>0$. Then every pair $\{q^\prime,q^{\prime\prime}\}$ with $q^\prime\in\mathscr U\cap\partial\Omega$ and $q^{\prime\prime}\in\partial\Omega\setminus\{q^\prime\}$ is weakly visible. In particular, $\Omega$ is weakly visible near every local Goldilocks point.
\end{proposition}
\begin{proof}
Let $\phi,c$ be as in Definition~\ref{D:m_type}, $M\defeq\phi/c$, and $o,C$ as in Definition~\ref{D:log_growth}, so that $\|v\|\leq M(\delta_\Omega(z))\,\dkoba_\Omega(z;v)$ and $\koba_\Omega(o,z)\leq\alpha\log\frac1{\delta_\Omega(z)}+C$ for $z\in\mathscr U\cap\Omega$. Since $M$ is non-decreasing, $\frac12M(\varepsilon)\log\frac1\varepsilon\leq\int_\varepsilon^{\sqrt\varepsilon}M(u)u^{-1}du$ for $\varepsilon<1$, so for every $A>0$
\[
F_A(\varepsilon)\defeq2\alpha M(\varepsilon)\log\frac A{\varepsilon^2}+2\alpha\int_0^\varepsilon M(u)u^{-1}du\longrightarrow0\qquad(\varepsilon\to0).
\]
Let $q^\prime,q^{\prime\prime}$ be as above and $\kappa>0$. Choose $\eta>0$ with $\overline{B(q^\prime,\eta)}\subset\mathscr U$ and $2\eta<\|q^{\prime\prime}-q^\prime\|$, put $A\defeq e^{(2C+\kappa)/\alpha}$, and choose $\varepsilon_0\in(0,\min\{1,\sqrt A\})$ with $F_A(\varepsilon)<\eta/2$ for $0<\varepsilon<\varepsilon_0$. Let $\sigma:[a,b]\longrightarrow\Omega$ be a $(1,\kappa)$-almost-geodesic with $\sigma(a)\in B(q^\prime,\eta/2)$ and $\sigma(b)\in B(q^{\prime\prime},\eta/2)$. There is a first $\tau\in(a,b)$ with $\|\sigma(\tau)-q^\prime\|=\eta$, and $\sigma([a,\tau])\subset\mathscr U$. Let $\varepsilon\defeq\max_{[a,\tau]}\delta_\Omega\circ\sigma=\delta_\Omega(\sigma(T))$, and suppose that $\varepsilon<\varepsilon_0$. For $t\in[a,\tau]$, $|t-T|-\kappa\leq\koba_\Omega(\sigma(t),\sigma(T))\leq\alpha\log\frac1{\delta_\Omega(\sigma(t))\,\varepsilon}+2C$, so $\delta_\Omega(\sigma(t))\leq\varepsilon e^{-(|t-T|-S)/\alpha}$ with $S\defeq\alpha\log(A/\varepsilon^2)>0$. Since $\dkoba_\Omega(\sigma;\sigma^\prime)\leq1$ almost everywhere and $\delta_\Omega\circ\sigma\leq\varepsilon$ on $[a,\tau]$,
\[
\frac\eta2\leq\|\sigma(\tau)-\sigma(a)\|\leq\int_a^\tau M\big(\delta_\Omega(\sigma(t))\big)\,dt\leq2S\,M(\varepsilon)+2\int_0^\infty M\big(\varepsilon e^{-s/\alpha}\big)\,ds=F_A(\varepsilon)<\frac\eta2,
\]
a contradiction. Hence $\sigma$ meets the compact set $K\defeq\{x\in\Omega:\|x-q^\prime\|\leq\eta,\ \delta_\Omega(x)\geq\varepsilon_0\}$, and $\{q^\prime,q^{\prime\prime}\}$ has the $(1,\kappa)$-visibility property with $V_{q^\prime}\defeq B(q^\prime,\eta/2)$ and $V_{q^{\prime\prime}}\defeq B(q^{\prime\prime},\eta/2)$.
\end{proof}

The proof localizes the argument of Bharali and Zimmer for Goldilocks domains \cite{BZ17}, see also the proof of \cite[Theorem~1.4]{BZ23}, and needs no convexity and no Lipschitz regularity of $\partial\Omega$. With Proposition~\ref{P:localized_lower}, it gives the following.

\begin{corollary}\label{C:mtype_lower}
Let $D\subset\C^d$ be a Kobayashi hyperbolic domain and $p\in\partial D$. Suppose that $D$ satisfies a Dini-type lower bound near $p$, for instance that $D$ is of $m$-type near $p$, and that $\partial D$ is Lipschitz near $p$. If $D$ is convexifiable (resp. $\C$-convexifiable) near $p$, then $D$ has lower $\frac12$-log growth (resp. lower $\frac14$-log growth) near $p$.
\end{corollary}
\begin{proof}
By Lemma~\ref{L:cone_growth} and Proposition~\ref{P:local_visibility}, $D$ is weakly visible near $p$, and Proposition~\ref{P:localized_lower} applies.
\end{proof}

\begin{remark}\label{R:local_visibility_examples}
Let $\Omega$ be bounded and $q\in\partial\Omega$. If $\mathscr O\cap\Omega$ is log-type convex \cite[Definition~1.1]{LW21} for an open neighborhood $\mathscr O$ of $q$, then $\mathscr O\cap\Omega$ is a bounded convex domain with a Dini-type lower bound (Remark~\ref{R:sources_m_type}(2)) and upper log growth, hence a visibility domain, and $\Omega$ is weakly visible near $q$ by Proposition~\ref{P:visibility_localization}.
\end{remark}

\subsubsection*{Lower estimates for HHR domains}
For HHR domains, lower log growth follows from a theorem of Zimmer and Result~\ref{R:Yeung}.

\begin{corollary}\label{C:HHR_lower_growth}
Every HHR domain $D\subset\C^d$, $d\geq2$, with Lipschitz boundary has lower $\beta$-log growth globally for some $\beta>0$.
\end{corollary}
\begin{proof}
$D$ is pseudoconvex \cite[Theorem~1(b)]{Yeu09} and has Lipschitz boundary, so by a theorem of Harrington \cite{Har08}, which extends the theorem of Diederich and Forn\ae ss \cite{DF77}, there are $\eta\in(0,1)$ and a continuous negative plurisubharmonic function $u$ on $D$ with $-u\lesssim\delta_D^\eta$. Let $g_D$ be the complete K\"ahler--Einstein metric of $D$, rescaled so that its Ricci curvature is $-(2d-1)$. By a theorem of Zimmer \cite[Theorem~1.1]{Zim21}, for every $\varepsilon>0$ and $o\in D$ there is $C>0$ with $d_{g_D}(o,z)\geq\big(\frac{\eta}{2d-1}-\varepsilon\big)\log\frac1{\delta_D(z)}-C$ for all $z\in D$, and $d_{g_D}\lesssim\koba_D$ by Results~\ref{R:Yeung} and \ref{R:Kobayashi_facts}(1).
\end{proof}

\subsubsection*{Finite type domains in \texorpdfstring{$\C^2$}{C2}}
For bounded pseudoconvex domains with smooth boundary of finite type in $\C^2$, lower log growth holds without the HHR hypothesis, by an estimate of Catlin. Let $\Omega\subset\C^2$ have $C^2$-smooth boundary. By \cite[Lemma~2.1]{LPW23} there is $\delta_0>0$ such that every $x\in\Omega$ with $\delta_\Omega(x)<\delta_0$ has a unique nearest point $\pi(x)\in\partial\Omega$ and $\delta_\Omega$ is $C^1$-smooth there with $\nabla\delta_\Omega(x)=-\nu_{\pi(x)}$, where $\nu_p$ is the outer unit normal at $p$. We write $X=X_H+X_N$ with $X_N\defeq\langle X,\nu_{\pi(x)}\rangle\nu_{\pi(x)}$, so that
\begin{equation}\label{E:normal_derivative}
\big|d(\delta_\Omega)_x(X)\big|=\big|\rprt\langle X,\nu_{\pi(x)}\rangle\big|\leq\|X_N\| .
\end{equation}

\begin{result}[{Catlin \cite[Theorem~1]{Cat89}, as quoted in \cite[Theorem~1.11 and (1.7)]{LPW23}}]\label{R:Catlin}
Let $\Omega\subset\C^2$ be a bounded pseudoconvex domain with smooth boundary such that every boundary point is of finite type at most $m$. Then there are $\varepsilon>0$, $C\geq1$ and a function $S\approx1$ on $\Omega\times(\C^2\setminus\{0\})$ such that $\widetilde K\defeq\dkoba_\Omega S$ satisfies $\widetilde K(z;X)\geq\|X_N\|/\delta_\Omega(z)+C^{-1}\|X_H\|/\delta_\Omega(z)^{1/m^\prime}$ for $\delta_\Omega(z)<\min\{\varepsilon,\delta_0\}$ and some $m^\prime\leq m$.
\end{result}

\begin{lemma}\label{L:finite_type_C2}
Let $\Omega\subset\C^2$ be a bounded pseudoconvex domain with smooth boundary such that every boundary point is of finite type at most $m$. Then there are $\varepsilon_0\in(0,\frac12]$ with $2\varepsilon_0\leq\delta_0$ and $c>0$ such that
\begin{enumerate}
\item $\dkoba_\Omega(z;X)\geq c\,\big(\|X_N\|/\delta_\Omega(z)+\|X_H\|/\delta_\Omega(z)^{1/m}\big)$ whenever $\delta_\Omega(z)<2\varepsilon_0$,
\item $\Omega$ is of $m$-type, and
\item $\koba_\Omega(z,w)\geq c\log\big(\min\{\delta_\Omega(w),\varepsilon_0\}/\delta_\Omega(z)\big)$ for all $z,w\in\Omega$. In particular, $\Omega$ has lower $c$-log growth globally.
\end{enumerate}
\end{lemma}
\begin{proof}
(1) follows from Result~\ref{R:Catlin} with $\varepsilon_0\defeq\min\{\varepsilon,\delta_0,1\}/2$ and $c\defeq(C\sup S)^{-1}$, since $\delta_\Omega^{-1/m^\prime}\geq\delta_\Omega^{-1/m}$ for $\delta_\Omega<1$. (2) follows from (1) and $\|X\|\leq\|X_N\|+\|X_H\|$. (3) Let $\eta\defeq\min\{\delta_\Omega(w),\varepsilon_0\}>\delta_\Omega(z)$, let $\gamma$ be a piecewise $C^1$-smooth curve from $z$ to $w$, and let $T$ be the first time with $\delta_\Omega(\gamma(T))=\eta$. By \eqref{E:normal_derivative} and (1), $g\defeq\log(\delta_\Omega\circ\gamma)$ satisfies $|g^\prime|\leq\|\gamma^\prime_N\|/\delta_\Omega(\gamma)\leq c^{-1}\dkoba_\Omega(\gamma;\gamma^\prime)$ on $[0,T]$, so the length of $\gamma$ is at least $c\,(g(T)-g(0))=c\log(\eta/\delta_\Omega(z))$.
\end{proof}
Part (3) is close to \cite[Lemma~2.3]{LPW23}, which gives the same lower bound, near $\partial\Omega$, for the distance of a Catlin-type metric.

\subsection{The Hopf lemma at \texorpdfstring{$C^{1,\Dini}$}{C1,Dini}-smooth boundary points}
At $C^{1,\Dini}$-smooth boundary points the estimate of Lemma~\ref{L:Hopf_Dini} follows from the Hopf--Oleinik boundary point lemma for the positive superharmonic function $-u$, due to Widman \cite{Wid67} and Lieberman \cite{Lie85}, and the Dini condition cannot be dropped \cite{AN16}. It is used in this way by Nikolov and Andreev \cite[proof of Proposition~12]{NA17a}. We include a short proof which slices $\Omega$ along complex normal lines and reduces the estimate to the disc.

\begin{lemma}\label{L:Hopf_Dini}
Let $\Omega\subset\C^d$ be a domain and $p\in\partial\Omega$ a point near which $\partial\Omega$ is $C^{1,\Dini}$-smooth. Then there exist a neighborhood $W$ of $p$, a compact set $K\subset\Omega$ and $c_H>0$ such that every negative plurisubharmonic function $u$ on $\Omega$ satisfies $u\leq c_H\,\big(\max_Ku\big)\,\delta_\Omega$ on $W\cap\Omega$.
\end{lemma}
\begin{proof}
{\em Step 1.} Let $0<r<1$, $M>0$, and $u_1<0$ subharmonic on $\unitdisk$ with $u_1\leq-M$ on $B(-1,r)\cap\unitdisk$. The Poisson inequality on $B(0,\varrho)$, $\varrho\to1$, and the bound $(\varrho-|w|)/(\varrho+|w|)$ for the Poisson kernel give $u_1(w)\leq-\frac{Mr}{2\pi}(1-|w|)$.

{\em Step 2.} Let $G\subset\C$ be a bounded convex domain with $C^{1,\Dini}$-smooth boundary, symmetric with respect to $\R$, with $G\cap\R=(0,\sigma)$. By symmetry and a theorem of Warschawski \cite{War61} (see \cite[Chapter~3]{Pom92}), there is a Riemann map $g:\unitdisk\longrightarrow G$ which extends $C^1$-smoothly to $\overline\unitdisk$ with $g(1)=0$, $g(-1)=\sigma$ and maps $(-1,1)$ onto $(0,\sigma)$. Let $\Lambda_g\defeq\max\{1,\max|g^\prime|\}$. If $u_G<0$ is subharmonic on $G$ with $u_G\leq-M$ on $B(\sigma,r)\cap G$, Step~1 applied to $u_G\circ g$ and $\delta_G(g(w))\leq\Lambda_g(1-|w|)$ give
\begin{equation}\label{E:planar_Hopf}
u_G\leq-\frac{Mr}{2\pi \Lambda_g^2}\,\delta_G\qquad\text{on } G .
\end{equation}

{\em Step 3.} Let $\rho\big(p+\mathcal A(\zeta^\prime+y\,e)\big)\defeq\chi(\zeta^\prime)-y$ be the $C^{1,\Dini}$-smooth defining function on a chart $\mathcal C$ as in Definition~\ref{D:Lipschitz}. Choose a compact neighborhood $\Sigma$ of $p$ in $\partial\Omega$, $r_0>0$ with $V\defeq\{x:\distance(x,\Sigma)\leq r_0\}\subset\mathcal C$, $m_\rho>0$ with $\|\nabla\rho\|\geq m_\rho$ on $\Sigma$, and a non-decreasing subadditive Dini modulus $\omega$ of $D\rho$ on $V$. For $q\in\Sigma$ let $\eta_q\defeq-\nabla\rho(q)/\|\nabla\rho(q)\|$. Since $\sqrt{-1}\,\eta_q$ is tangent to $\partial\Omega$ at $q$, for $\zeta=s+\sqrt{-1}\,t$ with $s\geq0$ and $|\zeta|\leq r_*$, where $\omega(r_*)\leq m_\rho/2$,
\begin{equation}\label{E:normal_Taylor}
\rho(q+\zeta\eta_q)\leq-\frac {m_\rho}2\,s+|t|\int_0^1\omega(x|\zeta|)\,dx ,
\end{equation}
and $\rho(q-x\eta_q)\geq\frac{m_\rho}2x>0$ for $0<x\leq r_*$. Let $h_0(t)\defeq\int_0^{|t|}\omega(x)\,dx$, which is even, convex and $C^{1,\Dini}$-smooth with $h_0(t)=o(|t|)$, and $\alpha_0\defeq8/m_\rho$. Shrinking $r_*$, we may assume that $r_*\leq r_0$ and $\alpha_0\,\omega(a)\leq1$ for $0<a\leq h_0^{-1}(r_*/\alpha_0)$. If $s\geq\alpha_0h_0(t)$ and $|\zeta|\leq r_*$, then $a\defeq h_0^{-1}(s/\alpha_0)$ satisfies $|t|\leq a$, $s=\alpha_0h_0(a)\leq\alpha_0a\,\omega(a)\leq a$, $|\zeta|\leq\sqrt2\,a$, and $|t|\int_0^1\omega(x|\zeta|)\,dx\leq\int_0^a\omega(\sqrt2\,x)\,dx\leq2h_0(a)=\frac{m_\rho}4s$. Hence
\begin{equation}\label{E:normal_region}
\rho(q+\zeta\eta_q)\leq-\frac{m_\rho}4\,s<0\qquad\text{if } q\in\Sigma,\ s>0,\ s\geq\alpha_0h_0(t),\ |\zeta|\leq r_* .
\end{equation}
Fix $0<\varepsilon_1<\varepsilon_2\leq r_*$ and a convex $C^2$-smooth function $h_1\geq0$ with $h_1=0$ on $[0,\varepsilon_1]$ and $h_1(x)>x$ for $x\geq\varepsilon_2$, and let $G\defeq\{\zeta: \alpha_0h_0(t)+h_1(|\zeta|)-s<0\}$. Then $G$ is a bounded convex domain with $C^{1,\Dini}$-smooth boundary, symmetric with respect to $\R$, $G\subset B(0,\varepsilon_2)$, $G\cap\R=(0,\sigma)$ with $\sigma\in(\varepsilon_1,\varepsilon_2)$, and by \eqref{E:normal_region} $q+\big(\overline G\setminus\{0\}\big)\,\eta_q\subset\Omega$ for all $q\in\Sigma$. This is a local version of a construction of Maitra \cite[Proposition~4.2]{Mai20}. Since $h_0(t)=o(|t|)$, there are $c_0,x_0>0$ with $\delta_G(x)\geq c_0x$ for $0<x<x_0$.

{\em Step 4.} Fix $r\in(0,\min\{1,\sigma/2\})$ and let $K\defeq\{q+\zeta\eta_q: q\in\Sigma,\ \zeta\in\overline G\cap\overline{B(\sigma,r)}\}$, a compact subset of $\Omega$. Let $M\defeq-\max_Ku>0$. For $q\in\Sigma$, $u_q(\zeta)\defeq u(q+\zeta\eta_q)$ is negative and subharmonic on $G$ with $u_q\leq-M$ on $B(\sigma,r)\cap G$, so $u_q\leq-\frac{Mr}{2\pi \Lambda_g^2}\delta_G$ by \eqref{E:planar_Hopf}. Let $W$ be so small that $\delta_\Omega<\min\{r_*,\sigma,x_0\}$ on $W\cap\Omega$ and nearest boundary points of points of $W\cap\Omega$ lie in $\Sigma$. For $z\in W\cap\Omega$ with nearest point $q$, $z-q$ is normal to $\partial\Omega$, and $z=q+\delta_\Omega(z)\eta_q$, since $\rho(q-\delta_\Omega(z)\eta_q)>0$. Hence $u(z)=u_q(\delta_\Omega(z))\leq-\frac{c_0r}{2\pi \Lambda_g^2}\,M\,\delta_\Omega(z)$.
\end{proof}

\subsection{Comparison of boundary distances under maps}
If $D,\Omega\subset\C^d$ are domains and $f:D\longrightarrow\Omega$ is a proper holomorphic map, one of the important inequalities used to establish the extension of $f$ is $\delta_\Omega(f(z))\leq C\delta_D(z)^\theta$ for all $z\in D$, where $C$ and $\theta$ are constants that depend only on the domains. To prove such an inequality, one uses the Hopf lemma. However, if the map $f$ is not holomorphic, one cannot use the Hopf lemma.
The following method uses the logarithmic growth of the Kobayashi distance instead, and it also works for holomorphic maps.

\begin{lemma}\label{L:delta_comparison_log}
Let $D \subset \C^{d_1}$ and $\Omega \subset \C^{d_2}$ be domains, $f: D \longrightarrow \Omega$ a map, $o\in D$, and $U,\mathscr U$ open sets with $f(U\cap D)\subset\mathscr U$. Suppose that $D$ has lower $\beta$-log growth on $U$, $\Omega$ has upper $\alpha$-log growth on $\mathscr U$, and $\koba_\Omega(f(o),f(z))\geq\lambda^{-1}\koba_D(o,z)-\kappa$ for $z\in U\cap D$, where $\lambda\geq1$ and $\kappa\geq0$. Then there is $C>0$ with $\delta_{\Omega}(f(z)) \leq C\, \delta_{D}(z)^{\beta/(\alpha \lambda)}$ for all $z \in U\cap D$. In particular, if $\alpha=\beta$ and $\lambda=1$, then $\delta_\Omega(f(z))\leq C\delta_D(z)$.
\end{lemma}
\begin{proof}
For $z\in U\cap D$, $\frac1\lambda\big(\beta\log\frac1{\delta_D(z)}-c\big)-\kappa\leq\koba_\Omega(f(o),f(z))\leq\alpha\log\frac1{\delta_\Omega(f(z))}+c^\prime$, and the claim follows after simplification.
\end{proof}

For proper holomorphic maps we combine the Hopf lemmas with the following classical fact, the push-forward of plurisubharmonic functions. It is used throughout the study of proper holomorphic maps (see \cite{For93, FR87}), for instance in the proof of \cite[Proposition~12]{NA17a}.

\begin{result}[{see \cite[Appendix~PSH]{JP93} and \cite[proof of Theorem~1.5]{BZ17}}]\label{L:push_forward}
Let $f: D\longrightarrow\Omega$ be a proper holomorphic map between domains in $\C^d$, and let $\rho$ be a continuous negative plurisubharmonic function on $D$. Then $\rho_*(w)\defeq\max\{\rho(z): z\in f^{-1}(w)\}$ is a continuous negative plurisubharmonic function on $\Omega$, and $\rho\leq\rho_*\circ f$.
\end{result}

Here $f$ is surjective, since its fibres are compact analytic sets, hence finite, so that $f$ is open, and $f(D)$ is closed in $\Omega$ because $f$ is proper.

\begin{lemma}\label{L:delta_comparison_proper}
Let $f: D\longrightarrow\Omega$ be a proper holomorphic map between domains in $\C^d$, and suppose that there are a continuous negative plurisubharmonic function $\rho$ on $D$, an open set $U$ and $s\in(0,1]$ with $\rho\geq-\delta_D^s$ on $U\cap D$. Let $\mathscr W$ be a bounded open set such that $\Omega$ satisfies an interior cone condition near every point of $\overline{\mathscr W}\cap\partial\Omega$. Then there are $a\in(0,1]$ and $C,\eta>0$ such that $\delta_\Omega(f(z))\leq C\,\delta_D(z)^{sa}$ whenever $z\in U\cap D$, $f(z)\in\mathscr W$ and $\delta_\Omega(f(z))<\eta$. One can take for $\pi a$ the smallest aperture of finitely many cone conditions covering $\overline{\mathscr W}\cap\partial\Omega$, $a=1$ if $\partial\Omega$ is $C^{1,\Dini}$-smooth there, and every $a<1$ if it is $C^1$-smooth there.
\end{lemma}
\begin{proof}
Cover the compact set $\overline{\mathscr W}\cap\partial\Omega$ by finitely many neighborhoods $W_j$ on which Result~\ref{R:cone_Hopf} (resp. Lemma~\ref{L:Hopf_Dini}) gives $\rho_*\leq-c_j\delta_\Omega^{1/a_j}$, and let $a\defeq\min a_j$ and $c\defeq\min c_j$. By compactness there is $\eta\in(0,1)$ such that every $w\in\mathscr W\cap\Omega$ with $\delta_\Omega(w)<\eta$ lies in $\bigcup_jW_j$, and then $\rho_*(w)\leq-c\,\delta_\Omega(w)^{1/a}$. Hence $-\delta_D(z)^s\leq\rho(z)\leq\rho_*(f(z))\leq-c\,\delta_\Omega(f(z))^{1/a}$.
\end{proof}

\begin{corollary}\label{C:proper_partial}
Let $f:D\longrightarrow\Omega$ be a proper holomorphic map between bounded domains in $\C^d$. Suppose that there are $s\in(0,1]$ and a continuous negative plurisubharmonic function $\rho\geq-\delta_D^s$ on $D$, that $\Omega$ satisfies an interior cone condition near every boundary point, and that $D$ has upper $\alpha_D$-log growth and $\Omega$ has lower $\beta_\Omega$-log growth globally. Let $a$ be as in Lemma~\ref{L:delta_comparison_proper} for a ball $\mathscr W\supset\overline\Omega$. Then $f$ is a partial $(\lambda,\kappa)$-quasi-isometry of the Kobayashi distances, with $\lambda\defeq\max\{1,\alpha_D/(\beta_\Omega sa)\}$, base point $o$, for every $o\in D$ and some $\kappa\geq0$.
\end{corollary}
\begin{proof}
Condition (1) of Definition~\ref{D:partial_quasi_isometry} holds with $\lambda=1$. Lemma~\ref{L:delta_comparison_proper} with $U=\C^d$, and the compactness of $f^{-1}(\{\delta_\Omega\geq\eta\})$, give $\delta_\Omega(f(z))\leq C_1\delta_D(z)^{sa}$ on $D$. Hence
\[
\koba_\Omega(f(o),f(z))\geq\beta_\Omega\log\frac1{\delta_\Omega(f(z))}-C^\prime\geq\beta_\Omega sa\log\frac1{\delta_D(z)}-C^{\prime\prime}\geq\frac1\lambda\koba_D(o,z)-C^{\prime\prime\prime}. \qedhere
\]
\end{proof}

\section{The general extension theorem}\label{S:General}

\noindent Throughout, $(X,g)$ and $(Y,h)$ are Riemannian manifolds. For a Finsler pseudometric $F$ on a domain $D\subset X$ we write $L_F(\sigma)\defeq\int F(\sigma(t);\sigma^\prime(t))\,dt$. The hypotheses of Theorem~\ref{T:Main_Theorem_Manifold} on the distances are
\begin{equation}\label{E:distance_hypotheses}
d_D(x,y)\leq L_{F_D}(\sigma)\ \text{ for every piecewise } C^1 \text{ curve } \sigma \text{ in } D \text{ from } x \text{ to } y,\quad d_\Omega(w,w^\prime)\geq\inf_\sigma L_{F_\Omega}(\sigma),
\end{equation}
where the infimum is over piecewise $C^1$-smooth curves in $\Omega$ from $w$ to $w^\prime$. Positivity and the triangle inequality of $d_D,d_\Omega$ are not used, so pseudodistances are allowed. The Kobayashi (pseudo)distance and the Kobayashi--Royden metric satisfy \eqref{E:distance_hypotheses} and $\dkoba_D(z;v)\leq\|v\|/\delta_D(z)$ (Result~\ref{R:Kobayashi_facts}), and so do the Bergman, K\"ahler--Einstein and inner Carath\'eodory distances on HHR domains, up to a constant (Result~\ref{R:Yeung}). We put
\[
G_\theta(r)\defeq\frac{\phi(C_0r^\theta)}{r}\qquad\text{and}\qquad\Phi(t)\defeq\int_0^tG_\theta(r)\,dr=\int_0^t\frac{\phi(C_0r^\theta)}{r}\,dr .
\]

\subsection{The derivative bound}
In Lemmas~\ref{L:comparison_estimates} and \ref{L:Henkin_derivative_bound}, the set $U\cap D$ of Theorem~\ref{T:Main_Theorem_Manifold} is replaced by an open set $V\subset D$. This form is used in Proposition~\ref{P:first_exit}.

\begin{lemma}\label{L:comparison_estimates}
Let $D$, $\Omega$, $d_D$, $d_\Omega$, $F_D$, $F_\Omega$ and $f:D\longrightarrow\Omega$ be as in Theorem~\ref{T:Main_Theorem_Manifold}, let $V\subset D$ and $\mathscr U\subset Y$ be open with $f(V)\subset\mathscr U$, and suppose that hypotheses (2)--(4) of Theorem~\ref{T:Main_Theorem_Manifold} hold with $U\cap D$ replaced by $V$.
\begin{enumerate}
\item For every $x\in V$ and $\varepsilon>0$ there is $\eta>0$ such that every $x^\prime$ with $d_g(x,x^\prime)<\eta$ lies in $V$ and $d_D(x,x^\prime)\leq A(1+\varepsilon)d_g(x,x^\prime)/\big(\delta_D(x)-(1+\varepsilon)d_g(x,x^\prime)\big)$.
\item If $w\in\mathscr U\cap\Omega$ and $B_h(w,\varrho)\subset\mathscr U$, then $d_\Omega(w,w^\prime)\geq c\,\min\{d_h(w,w^\prime),\varrho\}/\phi\big(\delta_\Omega(w)+\varrho\big)$ for all $w^\prime\in\Omega$.
\item The map $f$ is locally Lipschitz on $V$ with respect to $d_g$ and $d_h$.
\end{enumerate}
\end{lemma}
\begin{proof}
(1) Choose $\eta$ with $B_g(x,(1+\varepsilon)\eta)\subset V$ and $(1+\varepsilon)\eta<\delta_D(x)$, and a curve $\sigma$ from $x$ to $x^\prime$ of length $L_g(\sigma)\leq(1+\varepsilon)d_g(x,x^\prime)$. Then $\sigma\subset V$, $\delta_D\geq\delta_D(x)-L_g(\sigma)$ on $\sigma$, and $d_D(x,x^\prime)\leq A\int\|\sigma^\prime\|_g/\delta_D(\sigma)\leq A\,L_g(\sigma)/(\delta_D(x)-L_g(\sigma))$.

(2) While a curve $\sigma$ from $w$ to $w^\prime$ stays in $B_h(w,\varrho)$, $F_\Omega(\sigma;\sigma^\prime)\geq c\|\sigma^\prime\|_h/\phi(\delta_\Omega(w)+\varrho)$, and either $\sigma$ stays in the ball and has length at least $d_h(w,w^\prime)$, or it leaves it after length at least $\varrho$.

(3) Fix $x\in V$ and $\eta>0$ with $\overline{B_g(x,6\eta)}\subset V$ compact and $6\eta<\delta_D(x)/2$. As in (1), $d_\Omega(f(x^\prime),f(x^{\prime\prime}))\leq\lambda d_D(x^\prime,x^{\prime\prime})\leq L_1d_g(x^\prime,x^{\prime\prime})$ for $x^\prime,x^{\prime\prime}\in B_g(x,\eta)$, with $L_1\defeq4A\lambda/\delta_D(x)$. With (2), this shows that $f$ is continuous there, so $K^\prime\defeq f(\overline{B_g(x,\eta/2)})$ is compact in $\mathscr U$, and $B_h(w,\varrho)\subset\mathscr U$ for $w\in K^\prime$ and some $\varrho>0$. With $M\defeq\max_{K^\prime}\delta_\Omega+\varrho$, (2) gives $d_h(f(x^\prime),f(x^{\prime\prime}))\leq\phi(M)L_1c^{-1}d_g(x^\prime,x^{\prime\prime})$ whenever $L_1d_g(x^\prime,x^{\prime\prime})<c\varrho/\phi(M)$.
\end{proof}

The observation given below is due to Henkin \cite{Hen73}, who used it to study the extension of proper holomorphic maps. It has been used for this purpose by several authors, see \cite{For93, FR87, Mer93a, Kha16}. The following is a version of it for maps which are not necessarily smooth.

\begin{lemma}\label{L:Henkin_derivative_bound}
Let $f$, $V$ and $\mathscr U$ be as in Lemma~\ref{L:comparison_estimates}. Then for every absolutely continuous curve $\gamma: [a, b] \longrightarrow V$, the curve $f\circ\gamma$ is absolutely continuous, and at every $s$ where $\gamma$ and $f\circ\gamma$ are differentiable, in particular for almost every $s$,
\begin{equation}\label{I:Derivative_bound}
\|(f\circ \gamma)^{\prime}(s)\|_h  \leq \frac{\lambda A}{c}\,\frac{\phi\big(\delta_\Omega(f(\gamma(s)))\big)}{\delta_{D}(\gamma(s))}\,\|\gamma^{\prime}(s)\|_g\leq \frac{\lambda A}{c}\,G_\theta\big(\delta_D(\gamma(s))\big)\,\|\gamma^{\prime}(s)\|_g .
\end{equation}
In particular, if $\gamma$ joins $z$ to $w$, then $d_h(f(z),f(w))\leq\frac{\lambda A}{c}\int_a^bG_\theta\big(\delta_D(\gamma(s))\big)\,\|\gamma^\prime(s)\|_g\,ds$.
\end{lemma}
\begin{proof}
By Lemma~\ref{L:comparison_estimates}(3), $f\circ\gamma$ is absolutely continuous. At a point $s$ where $\gamma$ and $f\circ\gamma$ are differentiable, put $x\defeq\gamma(s)$ and $w\defeq f(x)$. For $t$ near $s$, Lemma~\ref{L:comparison_estimates}(1), (2) and hypothesis (4) give
\[
\frac{c\,\min\{d_h(w,f(\gamma(t))),\varrho\}}{\phi(\delta_\Omega(w)+\varrho)}\leq\lambda\,d_D\big(x,\gamma(t)\big)\leq\frac{\lambda A(1+\varepsilon)\,d_g(x,\gamma(t))}{\delta_D(x)-(1+\varepsilon)d_g(x,\gamma(t))} .
\]
Dividing by $|t-s|$, letting $t\to s$ and then $\varepsilon,\varrho\to0$ gives the first inequality, and the second follows from (4) and the monotonicity of $\phi$. The last assertion follows by integration, since $f\circ\gamma$ is an absolutely continuous curve from $f(z)$ to $f(w)$.
\end{proof}

\subsection{Integration along the curves of Condition {\bf (*)}}
The Dini condition forces $\phi(0)=0$, and $\Phi(t)=\theta^{-1}\int_0^{C_0t^\theta}\phi(u)u^{-1}\,du$ is finite, continuous, non-decreasing, and positive on $(0,\infty)$. By hypothesis (3), $G_\theta$ is non-increasing on some $(0,r_0]$, where $r_0$ depends only on $\phi$, $\theta$ and $C_0$, and for $a_0\geq0$ and $0<\ell\leq r_0-a_0$,
\begin{equation}\label{E:integral_G}
\ell\, G_\theta(\ell)\leq\int_0^\ell G_\theta(r)\,dr=\Phi(\ell)\qquad\text{and}\qquad \int_{a_0}^{a_0+\ell}G_\theta(r)\,dr\leq\Phi(\ell) .
\end{equation}
The passage from a derivative bound to a modulus of continuity goes back to Hardy and Littlewood \cite{HL32}. We shall give a proof whose ideas are taken from Krantz \cite{Kra76}. Here the bound \eqref{I:Derivative_bound} is used only along the curves of Condition~{\bf (*)}.

\begin{proof}[Proof of Theorem~\ref{T:Main_Theorem_Manifold}]
Let $W_*\Subset U^\prime$ and $C_*$ be as in Definition~\ref{D:Condition_star}. By Remark~\ref{R:Condition_star}, we may assume that $U^\prime\subset U\cap B_g(p,r_0/4)$ and $W_*\subset B_g(p,r_0/4)$. Put $C_2\defeq\lambda A/c$. Let $z,w\in W_*\cap D$, $\ell\defeq d_g(z,w)>0$, and let $\gamma_1,\gamma_2,\gamma_3$ be the curves of Condition~{\bf (*)}. We can write
\[
d_h(f(z),f(w))\leq d_h\big(f(z),f(\gamma_1(1))\big)+d_h\big(f(\gamma_1(1)),f(\gamma_2(1))\big)+d_h\big(f(w),f(\gamma_2(1))\big).
\]
By Lemma~\ref{L:Henkin_derivative_bound}, Condition~{\bf (*)}, the monotonicity of $G_\theta$ and \eqref{E:integral_G},
\[
d_h\big(f(z),f(\gamma_1(1))\big)\leq C_2C_*\ell\int_0^1G_\theta\Big(\frac{\delta_D(z)+t\ell}{C_*}\Big)dt\leq C_2C_*^2\int_{\delta_D(z)/C_*}^{(\delta_D(z)+\ell)/C_*}\!G_\theta(r)\,dr\leq C_2C_*^2\,\Phi(\ell),
\]
and the same bound holds for $d_h\big(f(w),f(\gamma_2(1))\big)$. Along $\gamma_3$ we have $\delta_D\geq\ell/C_*$, so
\[
d_h\big(f(\gamma_1(1)),f(\gamma_2(1))\big)\leq C_2C_*\ell\, G_\theta(\ell/C_*)\leq C_2C_*^2\,\Phi(\ell/C_*)\leq C_2C_*^2\,\Phi(\ell).
\]
Adding, $d_h(f(z),f(w))\leq3C_2C_*^2\,\Phi(d_g(z,w))$, which is the estimate with $W\defeq W_*$ and $C\defeq3\lambda AC_*^2/c$. If $(Y,h)$ is complete, the uniformly continuous map $f|_{W\cap D}$ extends to $\overline{W\cap D}$, and $\delta_\Omega(f(z_n))\leq C_0\delta_D(z_n)^\theta\to0$ as $z_n\to\partial D$.
\end{proof}

\begin{remark}\label{R:conditions_main_theorem}
In \cite[(5.1)]{BZ17}, \cite[Corollary~1.4]{LPW23}, \cite{LiPW24} and \cite{NO24}, Dini-type lower bounds are integrated along (almost-)geodesics. Here they are integrated along images of curves in the source, so the estimate is local.
\end{remark}

\begin{remark}\label{R:Morrey_versus_curves}
Let us mention what the Sobolev embedding can prove, and why we do not use it. If $\partial D$ is Lipschitz near $p$ and $Df\in L^{p_0}$ near $p$ for some $p_0>2d_1$, the real dimension of the source, then Morrey's inequality \cite{Mor38}, \cite[Theorem~4.12, Part~II]{AF03} shows that $f$ is $(1-2d_1/p_0)$-H\"older continuous near $p$. We do not use the Sobolev embedding directly, and it is not applicable in our case directly, since in general we do not have $Df\in L^{p_0}$ for any $p_0>2d_1$. Indeed, consider the power case $\phi(r)=r^{1/m}$ for the Kobayashi distances, and put $\vartheta\defeq\theta/m\in(0,1]$. Lemma~\ref{L:Henkin_derivative_bound} applied to straight segments gives $\|Df\|\leq C\delta_D^{\vartheta-1}$ at every point near $p$ where $f$ is differentiable, that is, almost everywhere by Rademacher's theorem \cite[Theorem~3.2]{EG15}. Since the collar $\{\delta_D<r\}$ near $p$ has measure comparable to $r$, this bound places $Df$ in $L^{p_0}$ for $p_0<1/(1-\vartheta)$ and gives nothing for larger $p_0$. So, from this bound, the Sobolev embedding gives no H\"older estimate when $\vartheta\leq1-1/(2d_1)$.
\end{remark}

\subsection{The global version for the Kobayashi distance}
As a corollary, we have the following.

\begin{theorem}\label{T:Global_Kobayashi}
Let $D\subset\C^{d_1}$ and $\Omega\subset\C^{d_2}$ be bounded domains, $f:D\longrightarrow\Omega$ a map, $\lambda\geq1$, $\theta>0$ and $C_0>0$. Suppose that
\begin{enumerate}
\item $D$ satisfies Condition~{\bf (*)} near every boundary point,
\item $\Omega$ satisfies a $\phi$-lower bound near every point of $\partial\Omega$, where $\phi$ satisfies the Dini condition and $r\mapsto\phi(r^\theta)/r$ is non-increasing near $0$,
\item $\koba_\Omega(f(x),f(y))\leq\lambda\koba_D(x,y)$ for all $x,y\in D$, and $\delta_\Omega(f(z))\leq C_0\delta_D(z)^\theta$ for all $z\in D$.
\end{enumerate}
Then there is $C_1>0$ such that $\|f(z)-f(w)\|\leq C_1\Phi(\|z-w\|)$ for all $z,w\in D$, where $\Phi(t)=\int_0^t\phi(C_0r^\theta)r^{-1}dr$. Consequently, $f$ extends to a continuous map $\overline f:\overline D\longrightarrow\overline\Omega$ with the same modulus of continuity and $\overline f(\partial D)\subset\partial\Omega$. Moreover,
\begin{enumerate}[label=(\roman*)]
\item if $f$ is a partial $(\lambda,\kappa)$-quasi-isometry of the Kobayashi distances, $D$ has lower $\beta$-log growth and $\Omega$ has upper $\alpha$-log growth globally, then (3) holds with $\theta=\beta/(\alpha\lambda)$,
\item if $f$ is a bijection and $f^{-1}$ satisfies the same hypotheses with some $\widetilde\phi$, $\widetilde\theta$ and $\widetilde C_0$, then $\overline f$ is a homeomorphism and $\overline f^{-1}$ has the modulus of continuity $C\widetilde\Phi$.
\end{enumerate}
In particular, if $D$ and $\Omega$ satisfy Condition~{\bf (*)}, are of $m$-type, and have lower $\beta$-log growth and upper $\alpha$-log growth globally, then every surjective $(\lambda,0)$-quasi-isometry of the Kobayashi distances extends to a homeomorphism $\overline f$ such that $\overline f$ and $\overline f^{-1}$ are $\beta/(\alpha\lambda m)$-H\"older continuous.
\end{theorem}
\begin{proof}
Hypotheses \eqref{E:distance_hypotheses} and (2) of Theorem~\ref{T:Main_Theorem_Manifold} hold with the Kobayashi distances and metrics, $A=1$ and $U=\C^{d_1}$. By compactness and Result~\ref{R:Kobayashi_facts}(3), $\Omega$ satisfies a $\phi$-lower bound on all of $\Omega$. So Theorem~\ref{T:Main_Theorem_Manifold} gives neighborhoods $W_p$ and constants $C_p$ for $p\in\partial D$. Choose finitely many $W_{p_j}$ covering $\partial D$, $C_1^\prime\defeq\max_jC_{p_j}$, $\eta_1>0$ such that $\{\delta_D<2\eta_1\}\subset\bigcup_jW_{p_j}$, and a Lebesgue number $\varepsilon<\eta_1/2$ of the cover $\{W_{p_j}\}\cup\{\delta_D>\eta_1\}$ of $\overline D$. If $\|z-w\|<\varepsilon$ and $z,w\in W_{p_j}$, the estimate holds with $C_1^\prime$. If $\|z-w\|<\varepsilon$ and $\delta_D(z),\delta_D(w)>\eta_1$, then $\delta_D\geq\eta_1/2$ on $[z,w]$, and Lemma~\ref{L:Henkin_derivative_bound} gives $\|f(z)-f(w)\|\leq C_3\|z-w\|$. Since $G_\theta$ is non-increasing near $0$, $\Phi(t)\geq tG_\theta(t)\geq G_\theta(r_0)\,t$ for small $t$, so $\|z-w\|\lesssim\Phi(\|z-w\|)$. If $\|z-w\|\geq\varepsilon$, then $\|f(z)-f(w)\|\leq\mathrm{diam}(\Omega)\leq\big(\mathrm{diam}(\Omega)/\Phi(\varepsilon)\big)\Phi(\|z-w\|)$. This proves the estimate.

Assertion (i) is Lemma~\ref{L:delta_comparison_log}. For (ii), the extensions of $f$ and $f^{-1}$ are inverse to each other on dense sets, hence everywhere. For the last assertion, letting $z\to\partial D$ in the two growth bounds of $D$ gives $\beta\leq\alpha$, so $\theta=\beta/(\alpha\lambda)\leq1\leq m$, and (i), (ii) apply with $\phi(r)=r^{1/m}$, for which $\Phi(t)=(m/\theta)C_0^{1/m}t^{\theta/m}$.
\end{proof}

\begin{corollary}\label{C:moduli}
Let $D$, $\Omega$, $f$, $\lambda$, $\theta$, $C_0$ satisfy hypotheses (1) and (3) of Theorem~\ref{T:Global_Kobayashi}.
\begin{enumerate}
\item If $\Omega$ is of $m$-type and $\theta\leq m$, then $f$ extends to a $\theta/m$-H\"older continuous map $\overline f:\overline D\longrightarrow\overline\Omega$.
\item If $\dkoba_\Omega(w;v)\geq c\,\|v\|\,|\log\delta_\Omega(w)|^{1+\nu}$ whenever $\delta_\Omega(w)<r_1$, for some $c,\nu>0$ and $r_1\in(0,1)$, then $f$ extends continuously to $\overline D$ with modulus of continuity $\lesssim|\log t|^{-\nu}$ for small $t$.
\end{enumerate}
\end{corollary}
\begin{proof}
(1) is Theorem~\ref{T:Global_Kobayashi} with $\phi(r)=r^{1/m}$. (2) Let $\phi(r)\defeq|\log r|^{-(1+\nu)}$ for $0<r<r_1$, extended continuously and constantly. Then $\Omega$ satisfies a $\phi$-lower bound, $\phi$ is a Dini function, $r\mapsto\phi(r^\theta)/r=\theta^{-(1+\nu)}\big(r|\log r|^{1+\nu}\big)^{-1}$ is non-increasing near $0$, and $\Phi(t)=(\theta\nu)^{-1}|\log C_0+\theta\log t|^{-\nu}\lesssim|\log t|^{-\nu}$.
\end{proof}

By Remark~\ref{R:sources_m_type}(2), Corollary~\ref{C:moduli}(2) applies to the log-type convex domains of Liu and Wang \cite{LW21}. The monotonicity of $r\mapsto\phi(r^\theta)/r$ can always be achieved.

\begin{lemma}\label{L:Dini_regularization}
Let $\phi:[0,+\infty)\longrightarrow[0,+\infty)$ be continuous and non-decreasing, with $\phi(r)>0$ for $r>0$ and $\int_0^1\phi(r)r^{-1}dr<+\infty$, and let $\theta>0$. Define $\widetilde\phi(u)\defeq u^{1/\theta}\max_{u\leq t\leq1}\phi(t)t^{-1/\theta}$ for $0<u\leq1$, $\widetilde\phi(u)\defeq\phi(u)$ for $u\geq1$ and $\widetilde\phi(0)\defeq0$. Then $\widetilde\phi\geq\phi$, $\widetilde\phi$ is continuous, non-decreasing and satisfies the Dini condition, and $r\mapsto\widetilde\phi(r^\theta)/r$ is non-increasing on $(0,1]$.
\end{lemma}
\begin{proof}
Clearly $\widetilde\phi\geq\phi$, and $\widetilde\phi(r^\theta)/r=\max_{[r^\theta,1]}\phi(t)t^{-1/\theta}$ is non-increasing. If $0<u<u^\prime\leq1$, then $u^{1/\theta}\phi(t)t^{-1/\theta}\leq\phi(t)\leq\phi(u^\prime)$ for $t\in[u,u^\prime]$, so $\widetilde\phi$ is non-decreasing and continuous, and it is non-decreasing on $[0,\infty)$ since $\widetilde\phi(1)=\phi(1)$. Splitting $[u,1]$ into the intervals $[2^ju,2^{j+1}u]$ gives $\widetilde\phi(u)\leq\sum_{j\geq0}2^{-j/\theta}\phi\big(\min\{2^{j+1}u,1\}\big)$, so $\widetilde\phi(u)\to0$ as $u\to0$ and
\[
\int_0^1\frac{\widetilde\phi(u)}{u}\,du\leq\sum_{j\geq0}2^{-j/\theta}\Big(\int_0^1\frac{\phi(v)}{v}\,dv+(j+1)\phi(1)\log2\Big)<+\infty . \qedhere
\]
\end{proof}

\subsection{Localization at a cluster point}
For the Kobayashi distance, the assumption $f(U\cap D)\subset\mathscr U$ of Theorem~\ref{T:Main_Theorem_Manifold} follows from a lower bound near a single cluster point. The estimates can be integrated along the curves of Condition~{\bf (*)} up to the first time at which the image leaves a ball around that point, and they show that this never happens. The idea of localizing at a cluster point goes back to Forstneri\v{c} and Rosay \cite{FR87}.

\begin{proposition}\label{P:first_exit}
Let $D\subset\C^{d_1}$ and $\Omega\subset\C^{d_2}$ be domains, $f:D\longrightarrow\Omega$ a map, $p\in\partial D$ and $q\in C(f,p)$. Suppose that there are an open neighborhood $U$ of $p$, a neighborhood $\mathscr V$ of $q$, and constants $\lambda\geq1$ and $c,C_0,\theta>0$ such that $f$ is continuous on $U\cap D$ and
\begin{enumerate}
\item $D$ satisfies Condition~{\bf (*)} near $p$,
\item $\Omega$ satisfies a $\phi$-lower bound with constant $c$ on $\mathscr V$, where $\phi$ satisfies the Dini condition and $r\mapsto\phi(r^\theta)/r$ is non-increasing near $0$,
\item $\koba_\Omega(f(x),f(y))\leq\lambda\,\koba_D(x,y)$ for $x,y\in U\cap D$, and $\delta_\Omega(f(z))\leq C_0\,\delta_D(z)^\theta$ for $z\in U\cap D$ with $f(z)\in\mathscr V$.
\end{enumerate}
Then there are a neighborhood $W$ of $p$ and $C_1>0$ such that $f(W\cap D)\subset\mathscr V$ and, for all $z,w\in W\cap D$,
\[
\|f(z)-f(w)\|\leq C_1\,\Phi(\|z-w\|)\qquad\text{and}\qquad\|f(z)-q\|\leq C_1\,\Phi(\|z-p\|),
\]
where $\Phi(t)=\int_0^t\phi(C_0r^\theta)r^{-1}dr$. In particular, $C(f,p)=\{q\}$, and $f|_{W\cap D}$ extends continuously to $\overline{W\cap D}$ with $\overline f(p)=q$ and $\overline f(\overline{W\cap D}\cap\partial D)\subset\partial\Omega$.
\end{proposition}
\begin{proof}
Choose $r_q>0$ with $B(q,2r_q)\subset\mathscr V$, and let $U_q\defeq\{z\in U\cap D: f(z)\in B(q,2r_q)\}$, an open set. Lemma~\ref{L:Henkin_derivative_bound} applies with $V=U_q$ and $\mathscr U=B(q,2r_q)$, so for every absolutely continuous curve $\gamma$ in $U_q$,
\begin{equation}\label{E:first_exit_derivative}
\|(f\circ\gamma)^\prime(s)\|\leq C_2\,G_\theta\big(\delta_D(\gamma(s))\big)\,\|\gamma^\prime(s)\|\quad\text{for almost every } s,\qquad C_2\defeq\lambda/c .
\end{equation}

{\em Step 1.} Let $W_*,U^\prime,C_*$ be as in Condition~{\bf (*)}, with $U^\prime\subset U$ small as in the proof of Theorem~\ref{T:Main_Theorem_Manifold}, and $\Theta(\ell)\defeq3C_2C_*^2\,\Phi(\ell)$. For $z,w\in W_*\cap D$ with $\ell\defeq\|z-w\|>0$, let $\Gamma:[0,3]\longrightarrow U^\prime\cap D$ be the concatenation of $\gamma_1$, $\gamma_3$ and the reversed $\gamma_2$, so that $C_2\int_0^3G_\theta(\delta_D(\Gamma))\|\Gamma^\prime\|\leq\Theta(\ell)$ as in that proof. We claim that {\em if $\|f(z)-q\|<r_q$ and $\Theta(\ell)<r_q$, then $\|f(\Gamma(t))-f(z)\|\leq\Theta(\ell)$ for all $t$.} Let $T\defeq\sup\{t: f(\Gamma([0,t]))\subset B(q,2r_q)\}>0$. For $t<T$, $\Gamma([0,t])\subset U_q$, so \eqref{E:first_exit_derivative} gives $\|f(\Gamma(t))-f(z)\|\leq\Theta(\ell)$, and by continuity $\|f(\Gamma(T))-q\|<2r_q$. Hence $T=3$.

{\em Step 2.} Choose a neighborhood $W\subset W_*$ of $p$ with $\Theta(\mathrm{diam}(W))<r_q/2$, and $z_n\in W\cap D$ with $z_n\to p$ and $f(z_n)\to q$. For $w\in W\cap D$ and large $n$, Step~1 gives $\|f(w)-f(z_n)\|\leq\Theta(\|w-z_n\|)$, hence $\|f(w)-q\|\leq\Theta(\|w-p\|)<r_q/2$. So $f(W\cap D)\subset\mathscr V$, and Step~1 gives $\|f(z)-f(w)\|\leq\Theta(\|z-w\|)$ for $z,w\in W\cap D$. The extension is obtained as before.
\end{proof}

\begin{remark}\label{R:first_exit}
No assumption on $\Omega$ away from $q$ is needed, and $\Omega$ need not be bounded. The continuity of $f$ is automatic for holomorphic maps, and for maps satisfying (3) when $\Omega$ is Kobayashi hyperbolic, since $\koba_\Omega$ induces the Euclidean topology \cite{Bar72}.
\end{remark}

\section{Proofs of the global theorems and proper holomorphic maps}\label{S:Proofs_global}

\begin{lemma}\label{L:m_convexifiable_properties}
Let $\Omega\subset\C^d$ be a bounded $m$-convexifiable domain. Then
\begin{enumerate}
\item $\Omega$ satisfies Condition~{\bf (*)} and is of $m$-type,
\item $\Omega$ is a visibility domain and has lower $\frac12$-log growth globally,
\item $\Omega$ has upper $\alpha$-log growth globally for some $\alpha\geq\frac12$, with $\alpha=\frac12$ if $\partial\Omega$ is $C^{1,\Dini}$-smooth and every $\alpha>\frac12$ if $\partial\Omega$ is $C^1$-smooth.
\end{enumerate}
\end{lemma}
\begin{proof}
(1) With $U,\psi$ and $G=\psi(U\cap\Omega)$ as in Definition~\ref{D:convexifiable}, $G$ is convex with Lipschitz boundary, so Lemmas~\ref{L:Lipschitz_Condition_star} and \ref{L:Condition_star_invariance} give Condition~{\bf (*)} near $p$, and Lemma~\ref{L:m_convex_m_type}(2) gives the $m$-type property.
(3) Let $p\in\partial\Omega$ and $U,\psi,G$ be as in Definition~\ref{D:convexifiable}. The bounded convex domain $G$ has Lipschitz boundary, so for $o^\prime\in U\cap\Omega$ and $z$ near $p$, Lemma~\ref{L:cone_growth} for $G$ and Lemma~\ref{L:delta_comparison_biholo} give $\koba_\Omega(o^\prime,z)\leq\koba_{U\cap\Omega}(o^\prime,z)=\koba_G(\psi(o^\prime),\psi(z))\leq\alpha\log\frac1{\delta_\Omega(z)}+C^\prime$ with $\alpha\geq\frac12$, and compactness gives the global bound. In the $C^{1,\Dini}$-smooth (resp. $C^1$-smooth) case, apply Result~\ref{R:Nikolov_Andreev} (resp. Lemma~\ref{L:cone_growth}) to $\Omega$ instead. (2) follows from (1), (3), Result~\ref{L:Goldilocks} and Proposition~\ref{P:localized_lower}.
\end{proof}

\begin{proof}[Proof of Theorem~\ref{T:m_convexifiable}]
By Lemma~\ref{L:m_convexifiable_properties} and the last assertion of Theorem~\ref{T:Global_Kobayashi}, every surjective $(\lambda,0)$-quasi-isometry of the Kobayashi distances extends to a homeomorphism $\overline f$ such that $\overline f$ and $\overline f^{-1}$ are $1/(2\alpha\lambda m)$-H\"older continuous. (1) follows from this and Lemma~\ref{L:HHR_quasi_isometries}. (2) and (3) For isometries $\lambda=1$, and $\alpha=\frac12$ (resp. $\alpha=\frac12+\epsilon^\prime$ with $\epsilon^\prime$ small) gives the exponent $1/m$ (resp. larger than $1/m-\epsilon$).
\end{proof}

\begin{proof}[Proof of Theorem~\ref{T:finite_type}]
By Lemma~\ref{L:HHR_quasi_isometries}, it suffices to consider Kobayashi quasi-isometries. The domains satisfy Condition~{\bf (*)} and have upper $\frac12$-log growth (Lemma~\ref{L:Lipschitz_Condition_star}, Result~\ref{R:Nikolov_Andreev}). If $d\geq2$, they are of $m$-type for some $m$ by Lemma~\ref{L:finite_type_m_type}, and have lower $\beta$-log growth for some $\beta\in(0,\frac12]$ by Corollary~\ref{C:HHR_lower_growth}. If $d=1$, Remark~\ref{R:sources_m_type}(3) give the same conclusions. Theorem~\ref{T:Global_Kobayashi} gives the bi-H\"older extension, with exponent $2\beta/(\lambda m)$.
\end{proof}

\begin{theorem}\label{T:finite_type_C2}
Let $D,\Omega\subset\C^2$ be bounded pseudoconvex domains with smooth boundary such that every boundary point of $D$ (resp. $\Omega$) is of finite type at most $m_D$ (resp. $m_\Omega$), and let $\beta_D,\beta_\Omega\in(0,\frac12]$ be constants of lower log growth of $D$ and $\Omega$ given by Lemma~\ref{L:finite_type_C2}. Then every surjective $(\lambda,0)$-quasi-isometry $f:D\longrightarrow\Omega$ of the Kobayashi distances extends to a homeomorphism $\overline f:\overline D\longrightarrow\overline\Omega$ such that $\overline f$ is $2\beta_D/(\lambda m_\Omega)$-H\"older continuous and $\overline f^{-1}$ is $2\beta_\Omega/(\lambda m_D)$-H\"older continuous.
\end{theorem}
\begin{proof}
The domains satisfy Condition~{\bf (*)}, have upper $\frac12$-log growth (Result~\ref{R:Nikolov_Andreev}), and are of $m_D$-type and $m_\Omega$-type with lower log growth by Lemma~\ref{L:finite_type_C2}. Theorem~\ref{T:Global_Kobayashi}(i), (ii) and Corollary~\ref{C:moduli}(1) apply to $f$ with $\theta=2\beta_D/\lambda\leq1\leq m_\Omega$ and to $f^{-1}$ with $\widetilde\theta=2\beta_\Omega/\lambda\leq1\leq m_D$.
\end{proof}

\begin{proof}[Proof of Theorem~\ref{T:Lipschitz_m_type}]
(1) By Lemma~\ref{L:HHR_quasi_isometries}, it suffices to consider Kobayashi quasi-isometries. The domains satisfy Condition~{\bf (*)} (Lemma~\ref{L:Lipschitz_Condition_star}), satisfy an interior cone condition near every boundary point and hence have upper $\alpha$-log growth for some $\alpha\geq\frac12$ (Lemma~\ref{L:cone_growth}), and have lower $\beta$-log growth for some $\beta>0$ (Corollary~\ref{C:HHR_lower_growth} if $d\geq2$, Remark~\ref{R:sources_m_type}(3) if $d=1$). So Theorem~\ref{T:Global_Kobayashi} applies.

(2) By Corollary~\ref{C:mtype_lower}, $D$ and $\Omega$ have lower $\frac14$-log growth globally, and Theorem~\ref{T:Global_Kobayashi} gives the exponent $1/(4\alpha\lambda m)$. For isometries with $C^{1,\Dini}$-smooth (resp. $C^1$-smooth) boundaries, $\lambda=1$ and $\alpha=\frac12$ (resp. $\alpha=\frac12+\epsilon^\prime$).
\end{proof}

\begin{proof}[Proof of Theorem~\ref{T:different_dimensions}]
By Lemma~\ref{L:cone_growth} and compactness, $\Omega$ has upper $\frac1{2a}$-log growth globally, and $\Omega$ is of $m$-type. In case (a), $D$ satisfies Condition~{\bf (*)} and has lower $\beta$-log growth for some $\beta\in(0,\frac12]$ (Corollary~\ref{C:HHR_lower_growth} or Remark~\ref{R:sources_m_type}(3)). In case (b), Lemma~\ref{L:m_convexifiable_properties} gives Condition~{\bf (*)} and $\beta=\frac12$. In case (c), Lemma~\ref{L:Lipschitz_Condition_star} and Corollary~\ref{C:mtype_lower} give Condition~{\bf (*)} and $\beta=\frac14$. Since $f$ is a partial $(\lambda,0)$-quasi-isometry, Theorem~\ref{T:Global_Kobayashi}(i) and Corollary~\ref{C:moduli}(1) give a $\beta/(\alpha\lambda m)$-H\"older extension with $\alpha=\frac1{2a}$, and $\alpha=\frac12$ (resp. $\alpha=\frac12+\epsilon^\prime$) in the $C^{1,\Dini}$-smooth (resp. $C^1$-smooth) case (Result~\ref{R:Nikolov_Andreev}, Lemma~\ref{L:cone_growth}) gives the stated exponents.
\end{proof}

\begin{remark}\label{R:different_dimensions_literature}
The proof applies to every partial $(\lambda,\kappa)$-quasi-isometry and to any Dini-type lower bound on $\Omega$ (Theorem~\ref{T:Global_Kobayashi} and Lemma~\ref{L:Dini_regularization}). Continuous extension across dimensions was known for Kobayashi isometric embeddings \cite[Theorem~2.18]{Zim17}, \cite[Theorem~1.3]{Mai20}, \cite[Theorem~1.10 and Corollary~5.5]{CMS24} and for continuous quasi-isometric embeddings \cite[Theorem~1.7]{BZ17}, \cite[Theorem~1.6]{BZ23} (Remark~\ref{R:continuous_literature}).
\end{remark}

\subsection{Proper holomorphic maps}
We prove Theorem~\ref{T:proper_Holder} in the following more general form, in which the $m$-type condition is replaced by a Dini-type lower bound near one cluster point.

\begin{theorem}\label{T:proper_Holder_general}
Let $D, \Omega \subset \C^{d}$ be domains, $f : D \longrightarrow \Omega$ a proper holomorphic map, $p \in \partial D$ and $q\in C(f,p)$. Suppose that
\begin{enumerate}
\item $\partial D$ is Lipschitz near $p$, and there are a continuous negative plurisubharmonic function $\rho$ on $D$, an open neighborhood $U$ of $p$ and $s \in (0, 1]$ with $\rho \geq -\delta_D^s$ on $U \cap D$,
\item either $\Omega$ satisfies the interior cone condition with aperture $\pi a$ near $q$ for some $a\in(0,1)$, or $\partial\Omega$ is $C^{1,\Dini}$-smooth near $q$, and then we put $a\defeq1$,
\item $\Omega$ satisfies a $\phi$-lower bound near $q$, where $\phi$ satisfies the Dini condition and $r\mapsto\phi(r^{sa})/r$ is non-increasing near $0$.
\end{enumerate}
Then there are a neighborhood $W$ of $p$ and $C_1>0$ such that, for all $z,w\in W\cap D$,
\[
\|f(z)-f(w)\|\leq C_1\int_0^{\|z-w\|}\frac{\phi(C_1r^{sa})}{r}\,dr\qquad\text{and}\qquad\|f(z)-q\|\leq C_1\int_0^{\|z-p\|}\frac{\phi(C_1r^{sa})}{r}\,dr.
\]
In particular, $C(f,p)=\{q\}$, and $f$ extends continuously to $\overline{W\cap D}$ with $\overline f(p)=q$.
\end{theorem}
\begin{proof}
Let $\rho_*$ be the push-forward of $\rho$ (Result~\ref{L:push_forward}). By Result~\ref{R:cone_Hopf} (resp. Lemma~\ref{L:Hopf_Dini}), $\rho_*\leq-c\,\delta_\Omega^{1/a}$ on $\mathscr V\cap\Omega$ for a neighborhood $\mathscr V$ of $q$ on which the $\phi$-lower bound holds. For $z\in U\cap D$ with $f(z)\in\mathscr V$, $-\delta_D(z)^s\leq\rho(z)\leq\rho_*(f(z))\leq-c\,\delta_\Omega(f(z))^{1/a}$, so $\delta_\Omega(f(z))\leq c^{-a}\delta_D(z)^{sa}$. Since $f$ is $1$-Lipschitz for the Kobayashi (pseudo)distances and $D$ satisfies Condition~{\bf (*)} near $p$, Proposition~\ref{P:first_exit} with $\lambda=1$, $\theta=sa$ and $C_0=c^{-a}$ gives the theorem.
\end{proof}

By Lemma~\ref{L:Dini_regularization}, the monotonicity in (3) can always be achieved by enlarging $\phi$. Hypothesis (1) holds with $s=1$ for bounded convex domains ($\rho=-\delta_D$) and for SHL domains with Lipschitz boundary ($\rho/L_\rho$).

\begin{proof}[Proof of Theorem~\ref{T:proper_Holder}]
For $\phi(r)=r^{1/m}$ and $sa\leq1\leq m$, the function $r\mapsto\phi(r^{sa})/r$ is non-increasing, and $\int_0^t\phi(C_1r^{sa})r^{-1}dr=(m/(sa))C_1^{1/m}t^{sa/m}$. So Theorem~\ref{T:proper_Holder_general} applies.
\end{proof}

\begin{remark}\label{R:proper_comparison}
\begin{enumerate}
\item {\em Convex sources.} For a proper holomorphic map from a bounded convex domain onto a bounded $m$-convex domain, Lemma~\ref{L:delta_comparison_proper} (with $s=1$ and a ball $\mathscr W\supset\overline\Omega$) and Corollary~\ref{C:moduli}(1) give H\"older continuity on $\overline D$ with exponent $a/m$. This recovers the theorem of Mercer \cite[Proposition~2.6]{Mer93a}: his exponent $1/(\alpha_Mm)$, where $\alpha_M$ is the exponent of his Hopf lemma for cones \cite[Proposition~1.4]{Mer93a}, is $a/m$, since $\alpha_M=1/a$ for the same aperture.
\item {\em Strongly pseudoconvex targets.} If $\Omega$ is bounded and $\partial\Omega$ is $C^2$-smooth and strongly pseudoconvex near $q$, then $\Omega$ is of $2$-type near $q$ (Section~\ref{S:Domains} and Lemma~\ref{L:m_convex_m_type}(2)), and Theorem~\ref{T:proper_Holder} with $s=a=1$ gives the exponent $\frac12$. This recovers, locally and for Lipschitz sources, the H\"older-$\frac12$ extension of proper holomorphic maps between bounded strongly pseudoconvex domains due to Henkin \cite{Hen73} and Pinchuk \cite{Pin74} (see also \cite{For93} and \cite[Theorem~4.6]{PSS17}).
\item {\em Log-type targets.} If $\Omega$ is bounded and $\mathscr O\cap\Omega$ is log-type convex for a neighborhood $\mathscr O$ of $q$, then Lemma~\ref{L:Royden_localization} gives a $\phi$-lower bound near $q$ with $\phi(r)=|\log r|^{-(1+\nu)}$, and Theorem~\ref{T:proper_Holder_general}, with the computation in the proof of Corollary~\ref{C:moduli}(2), gives the modulus $\lesssim|\log t|^{-\nu}$ near $p$. The hypotheses of \cite[Theorem~1.5]{Ban24} give (1)--(3) near every $q\in C(f,p)$, after replacing the Dini function by a continuous one as in Section~\ref{S:Estimates}, so Theorem~\ref{T:proper_Holder_general} contains that theorem. For proper holomorphic maps into Goldilocks domains see \cite[Theorem~1.5]{BZ17}.
\end{enumerate}
\end{remark}


\section{Local extension and Gromov products}\label{S:Gromov}

\subsection{Local H\"older extension at a cluster point}\label{SS:local_Holder}
The following is the version of Theorem~\ref{T:local_Holder} for a general Dini-type lower bound.

\begin{theorem}\label{T:local_Holder_Dini}
Let $D$, $\Omega$, $f$, $p$, $q$, $\lambda$, $\alpha$ and $\beta$ be as in Theorem~\ref{T:local_Holder}, except that $\Omega$ is assumed to satisfy a $\phi$-lower bound near $q$ in place of the $m$-type condition, where $\phi$ satisfies the Dini condition and $r\mapsto\phi(r^\theta)/r$ is non-increasing near $0$ for $\theta\defeq\beta/(\alpha\lambda)$. Then there are a neighborhood $W$ of $p$ and $C_1>0$ such that $\|f(z)-f(w)\|\leq C_1\int_0^{\|z-w\|}\phi(C_1r^\theta)r^{-1}dr$ for all $z,w\in W\cap D$, and $f$ extends continuously to $\overline{W\cap D}$ with $\overline f(p)=q$.
\end{theorem}

\begin{proof}[Proof of Theorems~\ref{T:local_Holder} and \ref{T:local_Holder_Dini}]
Let $o$ be the base point of $f$, $U$ a bounded open neighborhood of $p$ on which $D$ has lower $\beta$-log growth, and $\mathscr V$ a neighborhood of $q$ on which $\Omega$ has upper $\alpha$-log growth and the lower bound holds. The map $f$ is continuous (Remark~\ref{R:first_exit}), so Lemma~\ref{L:delta_comparison_log}, applied on $U\cap f^{-1}(\mathscr V)$, gives $\delta_\Omega(f(z))\leq C^\prime\delta_D(z)^{\beta/(\alpha\lambda)}$ for $z\in U\cap D$ with $f(z)\in\mathscr V$. For Theorem~\ref{T:local_Holder} put $\theta\defeq\min\{\beta/(\alpha\lambda),m\}$. Since $\delta_D$ is bounded on $U$, we get $\delta_\Omega(f(z))\leq C_0\,\delta_D(z)^\theta$ for such $z$. Moreover, $\koba_\Omega(f(x),f(y))\leq\lambda\koba_D(x,y)$, and $D$ satisfies Condition~{\bf (*)} near $p$ (Lemma~\ref{L:Lipschitz_Condition_star}). For $\phi(r)=r^{1/m}$, $r\mapsto\phi(r^\theta)/r$ is non-increasing since $\theta\leq m$, and $\int_0^t\phi(C_0r^\theta)r^{-1}dr=(m/\theta)C_0^{1/m}t^{\theta/m}$ with $\theta/m=\vartheta$. Hence Proposition~\ref{P:first_exit} applies, and gives Theorem~\ref{T:local_Holder}. Theorem~\ref{T:local_Holder_Dini} is proved in the same way with $\theta=\beta/(\alpha\lambda)$.
\end{proof}

No assumption is made on $\Omega$ away from $q$. If $D$ is convexifiable and weakly visible near $p$, then $\beta=\frac12$ (Proposition~\ref{P:localized_lower}), and for $\lambda=1$ and $C^{1,\Dini}$-smooth (resp. $C^1$-smooth) $\partial\Omega$ near $q$ the exponent is $1/m$ (resp. $1/m-\epsilon$), as in Theorem~\ref{T:m_convexifiable}.

\subsection{Good compactifications and the modified Gromov product}
The following notion is central for continuous extension without a lower bound for the Kobayashi--Royden metric of the target.

\begin{definition}\label{D:good_compactification}
Let $(X,d)$ be a metric space and $\overline X$ a compact metrizable space which contains $X$ as an open dense subset and induces on $X$ the topology of $d$. Put $\partial X\defeq\overline X\setminus X$ and fix $o\in X$.
\begin{enumerate}
\item $\overline X$ is a \emph{good compactification near} $\xi\in\partial X$ if, for every sequence $(x_n)\subset X$ converging to $\xi$, $\liminf_{m,n\to\infty}\gromov{x_m}{x_n}{o}=+\infty$. It is a \emph{good compactification} if this holds for every $\xi\in\partial X$.
\item $\overline X$ is a \emph{visibility compactification} if, for every pair of distinct points $\xi_1,\xi_2\in\partial X$ and all sequences $y_n\to\xi_1$ and $y_n^\prime\to\xi_2$ in $X$, $\limsup_{n\to\infty}\gromov{y_n}{y_n^\prime}{o}<+\infty$.
\end{enumerate}
\end{definition}

These notions do not depend on $o$. If $x_n\to\xi$ and $y_n\to\xi$, the sequence $x_1,y_1,x_2,y_2,\dots$ also converges to $\xi$, so near a good boundary point $\gromov{x_n}{y_n}{o}\to\infty$, and $d(o,x_n)=\gromov{x_n}{x_n}{o}\to\infty$. For domains we use the Euclidean closure.

\begin{definition}\label{D:good_point}
Let $\Omega\subset\C^d$ be a Kobayashi hyperbolic domain and $o\in\Omega$, and let $\gromov{x}{y}{o}$ be the Gromov product of $\koba_\Omega$. A point $p\in\partial\Omega$ is a {\em good point} of $\Omega$ if $\gromov{x}{y}{o}\to+\infty$ as $x,y\to p$. We say that $\Omega$ has a \emph{good compactification near} $p$ if every point of $\partial\Omega$ near $p$ is a good point.
\end{definition}

If $\Omega$ is bounded, then by \cite{Bar72} the Euclidean closure $\overline\Omega$ satisfies the requirements of Definition~\ref{D:good_compactification} for $(\Omega,\koba_\Omega)$, and $\overline\Omega$ is a good compactification exactly when every boundary point is good. By Lemma~\ref{L:visibility_Gromov}, if $\Omega$ is a bounded weak visibility domain, then $\overline\Omega$ is a visibility compactification.

\begin{remark}\label{R:well_behaved}
If $\sigma$ is a $(1,\kappa)$-almost-geodesic joining $x$ and $y$, then $\gromov{x}{y}{o}\leq\koba_\Omega(o,\sigma(t))+3\kappa/2$ for every $t$, as in the proof of Lemma~\ref{L:visibility_Gromov}. So, at a good point $p$, $(1,\kappa)$-almost-geodesics $\sigma_n$ joining $x_n\to p$ and $y_n\to p$ satisfy $\koba_\Omega(o,\sigma_n)\to+\infty$, that is, $\Omega$ is well-behaved at $p$ in the sense that there are no almost-geodesic loops at $p$. This property, with geodesics in place of almost-geodesics, is used by Bharali and Zimmer \cite[Definitions~6.1 and 6.2]{BZ17}. Using the Gromov product allows us to include domains which may not be Kobayashi complete.
\end{remark}

The {\em modified Gromov product} is
\[
\mgromov{x}{y}{\Omega}\defeq\frac12\Big(\frac12\log\frac1{\delta_\Omega(x)}+\frac12\log\frac1{\delta_\Omega(y)}-\koba_\Omega(x,y)\Big),\qquad x,y\in\Omega .
\]
It is implicit in the proof of \cite[Proposition~12]{NA17a}, where Nikolov and Andreev bound it from above on the target and from below on the source.

\begin{lemma}\label{L:modified_product}
Let $\Omega\subset\C^d$ be a domain and $o\in\Omega$.
\begin{enumerate}
\item If $\partial\Omega$ is $C^{1,\Dini}$-smooth near $p\in\partial\Omega$, then there are a neighborhood $U$ of $p$ and $c>0$ with $\mgromov{x}{y}{\Omega}\geq-\frac12\log\big(\sqrt{\delta_\Omega(x)\delta_\Omega(y)}+c\,\|x-y\|\big)$ for all $x,y\in U\cap\Omega$. In particular, $\mgromov{x_n}{y_n}{\Omega}\to+\infty$ if $x_n,y_n$ converge to the same point of $U\cap\partial\Omega$.
\item If $\Omega$ has lower (resp. upper) $\frac12$-log growth on an open set $\mathscr U$, then $\mgromov{x}{y}{\Omega}\leq\gromov{x}{y}{o}+C$ (resp. $\gromov{x}{y}{o}\leq\mgromov{x}{y}{\Omega}+C$) on $\mathscr U\cap\Omega$.
\end{enumerate}
\end{lemma}
\begin{proof}
(1) follows from Result~\ref{R:Nikolov_Andreev}, since $\log\big(1+c\|x-y\|/\sqrt{\delta_\Omega(x)\delta_\Omega(y)}\big)=\log\big(\sqrt{\delta_\Omega(x)\delta_\Omega(y)}+c\|x-y\|\big)+\frac12\log\frac1{\delta_\Omega(x)}+\frac12\log\frac1{\delta_\Omega(y)}$. (2) follows from $\gromov{x}{y}{o}-\mgromov{x}{y}{\Omega}=\frac12\big(\koba_\Omega(o,x)-\frac12\log\frac1{\delta_\Omega(x)}\big)+\frac12\big(\koba_\Omega(o,y)-\frac12\log\frac1{\delta_\Omega(y)}\big)$.
\end{proof}

\begin{lemma}\label{L:good_points}
Let $\Omega\subset\C^d$ be a Kobayashi hyperbolic domain.
\begin{enumerate}
\item If $\Omega$ is a bounded Gromov model domain, then every point of $\partial\Omega$ is a good point.
\item If $\partial\Omega$ is $C^{1,\Dini}$-smooth near $p\in\partial\Omega$ and $\Omega$ has lower $\frac12$-log growth near $p$, for instance if $\Omega$ is also convexifiable and weakly visible near $p$, or convexifiable with a Dini-type lower bound near $p$, then $\Omega$ has a good compactification near $p$.
\end{enumerate}
\end{lemma}
\begin{proof}
(1) If $x_n,y_n\to p\in\partial\Omega$, then both sequences converge to the corresponding point of $\partial_G\Omega$, and the two sequences are equivalent, that is, $\gromov{x_n}{y_n}{o}\to\infty$. (2) follows from Lemma~\ref{L:modified_product}, and the examples from Proposition~\ref{P:localized_lower} and Corollary~\ref{C:mtype_lower}.
\end{proof}

For instance, every boundary point of a bounded convex domain with $C^{1,\Dini}$-smooth boundary is good (Result~\ref{L:convex_lower}), and for convex domains with Dini-smooth boundary this is due to Liu and Wang \cite[Lemma~4.1]{LW21}. If $f:D\longrightarrow\Omega$ is a partial $(1,\kappa)$-quasi-isometry of the Kobayashi distances with base point $o$, then
\begin{equation}\label{E:partial_Gromov}
\gromov{f(z)}{f(w)}{f(o)}\geq\gromov{z}{w}{o}-\kappa\qquad\text{for all } z,w\in D .
\end{equation}

\subsection{Continuous extension of partial \texorpdfstring{$(1,\kappa)$}{(1,k)}-quasi-isometries}
We start with a result for metric spaces. Note that a partial quasi-isometry need not be a quasi-isometry, and we shall see that proper holomorphic maps also have such a property, which is one of the important observations of this paper.

\begin{proposition}\label{P:metric_extension}
Let $(X,d_X)$ and $(Y,d_Y)$ be metric spaces with compactifications $\overline X$ and $\overline Y$ as in Definition~\ref{D:good_compactification}, such that $\overline X$ is a good compactification and $\overline Y$ is a visibility compactification. Let $f:X\longrightarrow Y$ be a partial $(1,\kappa)$-quasi-isometry. Then $f$ extends to a continuous map $\overline f:\overline X\longrightarrow\overline Y$ with $\overline f(\partial X)\subset\partial Y$.
\end{proposition}
\begin{proof}
Let $o$ be the base point and $o^\prime\defeq f(o)$. Condition (1) of Definition~\ref{D:partial_quasi_isometry} applied to the third term and condition (2) to the first two terms give, as in \eqref{E:partial_Gromov},
\[
\gromov{f(x)}{f(y)}{o^\prime}\geq\gromov{x}{y}{o}-\kappa\qquad\text{for all } x,y\in X .
\]
Let $\xi\in\partial X$ and $x_n\to\xi$. Since $\overline X$ is a good compactification, $d_X(o,x_n)\to\infty$, hence $d_Y(o^\prime,f(x_n))\geq d_X(o,x_n)-\kappa\to\infty$. A point of $Y$ has a neighborhood which is bounded for $d_Y$, so every limit point of $(f(x_n))$ in $\overline Y$ lies in $\partial Y$. If $\eta_1\neq\eta_2$ were two limit points, along subsequences $f(x_{n_k})\to\eta_1$ and $f(x_{m_k})\to\eta_2$, the above inequality would give $\gromov{f(x_{n_k})}{f(x_{m_k})}{o^\prime}\to\infty$, contradicting the visibility of $\overline Y$. Since $\overline Y$ is compact, $(f(x_n))$ converges to a point $\eta\in\partial Y$. If $(y_n)$ is another sequence converging to $\xi$, then so is $x_1,y_1,x_2,y_2,\dots$, so the limit does not depend on the sequence, and we define $\overline f(\xi)\defeq\eta$.

It remains to show that $\overline f$ is continuous at $\xi\in\partial X$. Fix metrics on $\overline X$ and $\overline Y$, and let $\xi_n\to\xi$ in $\overline X$. For each $n$ choose $x_n\in X$ with distance at most $1/n$ from $\xi_n$ and with $f(x_n)$ at distance at most $1/n$ from $\overline f(\xi_n)$, which is possible by the definition of $\overline f$ (take $x_n=\xi_n$ if $\xi_n\in X$). Then $x_n\to\xi$, so $f(x_n)\to\overline f(\xi)$, and hence $\overline f(\xi_n)\to\overline f(\xi)$. Since $f$ is continuous on the open set $X$, $\overline f$ is continuous on $\overline X$.
\end{proof}

\begin{corollary}\label{C:Gromov_model}
Let $D\subset\C^{d_1}$ and $\Omega\subset\C^{d_2}$ be bounded domains, and let $f:D\longrightarrow\Omega$ be a partial $(1,\kappa)$-quasi-isometry of the Kobayashi distances. Suppose that every point of $\partial D$ is a good point of $D$, for instance that $D$ is a Gromov model domain, and that $\Omega$ is a weak visibility domain. Then $f$ extends to a continuous map $\overline f:\overline D\longrightarrow\overline\Omega$ with $\overline f(\partial D)\subset\partial\Omega$. In particular, every isometry between bounded Gromov model domains extends to a homeomorphism between their closures.
\end{corollary}
\begin{proof}
By the discussion after Definition~\ref{D:good_point}, Proposition~\ref{P:metric_extension} applies. For the last assertion, bounded Gromov model domains are weak visibility domains \cite[Theorem~1.11]{BZ23}, their boundary points are good (Lemma~\ref{L:good_points}(1)), and the extensions of $f$ and $f^{-1}$ are inverse to each other.
\end{proof}
The last assertion also follows from the extension of quasi-isometries between proper geodesic Gromov hyperbolic spaces to their Gromov compactifications \cite[Theorem~III.H.3.9]{BH99}, see also \cite[Section~1]{BGZ21}, since bounded Gromov model domains are Cauchy complete \cite[Theorem~1.11]{BZ23}.

\begin{remark}\label{R:continuous_literature}
Continuous extension of isometric and quasi-isometric embeddings was proved earlier by Zimmer \cite[Theorem~2.18]{Zim17} and Maitra \cite[Theorem~1.3]{Mai20} for isometric embeddings of convex domains into $\C$-strictly convex targets (with Dini-smooth boundaries in \cite{Mai20}), by Chandel, Maitra and Sarkar \cite[Theorem~1.10 and Corollary~5.5]{CMS24} for isometric embeddings of complete Gromov hyperbolic sources into visibility and weak visibility targets, by Bharali and Zimmer \cite[Theorem~1.7]{BZ17}, \cite[Theorem~1.6]{BZ23} for continuous quasi-isometric embeddings into visibility domains, and by Chandel and Mandal \cite[Theorem~1.4]{CM25}. These allow $\lambda>1$, which our argument does not, while in Proposition~\ref{P:metric_extension} the map is only a partial $(1,\kappa)$-quasi-isometry.
\end{remark}

\subsection{Local continuous extension}
We need the following elementary facts about cluster sets.

\begin{lemma}\label{L:cluster}
Let $D\subset\C^{d_1}$ be a domain, $\Omega\subset\C^{d_2}$ a bounded domain, and $f:D\longrightarrow\Omega$ continuous.
\begin{enumerate}
\item If $\partial D$ is Lipschitz near $p\in\partial D$, then $C(f,p)$ is a non-empty compact connected set.
\item If $C(f,p)=\{q\}$, then for every neighborhood $\mathscr U$ of $q$ there is a neighborhood $U$ of $p$ with $f(U\cap D)\subset\mathscr U$.
\item If $V$ is open and $C(f,p^\prime)$ is a single point $\overline f(p^\prime)$ for every $p^\prime\in V\cap\partial D$, then $\overline f$, defined as $f$ on $D$, is continuous on $D\cup(V\cap\partial D)$.
\end{enumerate}
\end{lemma}
\begin{proof}
(1) For a Lipschitz chart, the sets $V_j\cap D=\Psi\big(B_H(0,r/j)\times(0,s_0/j)\big)$ are connected and form a basis at $p$, so $C(f,p)=\bigcap_j\overline{f(V_j\cap D)}$ is a decreasing intersection of non-empty compact connected sets. (2) Otherwise a subsequence of $f(z_n)$, $z_n\to p$, $f(z_n)\notin\mathscr U$, converges to a point of $C(f,p)\setminus\mathscr U$. (3) If $x_n\to p^\prime\in V\cap\partial D$, choose $y_n\in D$ with $\|y_n-x_n\|<1/n$ and $\|f(y_n)-\overline f(x_n)\|<1/n$. Every limit point of $f(y_n)$ lies in $C(f,p^\prime)=\{\overline f(p^\prime)\}$.
\end{proof}

The next theorem is the local form of Proposition~\ref{P:metric_extension}. In case (b) the Gromov product of the source is replaced by the modified Gromov product, which allows us to treat proper holomorphic maps.

\begin{theorem}\label{T:modified_local}
Let $D\subset\C^{d_1}$ be a domain, $\Omega\subset\C^{d_2}$ a bounded domain, $f:D\longrightarrow\Omega$ a continuous map, $p\in\partial D$ and $q\in C(f,p)$. Suppose that $\partial D$ is Lipschitz near $p$, that $\Omega$ is weakly visible near $q$, and that there are open neighborhoods $U_0$ of $p$ and $\mathscr U_0$ of $q$, a point $o\in D$ and $\kappa\geq0$ such that $\koba_\Omega(f(z),f(w))\leq\koba_D(z,w)$ for $z,w\in U_0\cap D$, and one of the following holds.
\begin{enumerate}[label=(\alph*)]
\item $D$ is Kobayashi hyperbolic, every point of $U_0\cap\partial D$ is a good point of $D$, and $\koba_\Omega(f(o),f(z))\geq\koba_D(o,z)-\kappa$ for all $z\in U_0\cap D$ with $f(z)\in\mathscr U_0$.
\item For every $p^\prime\in U_0\cap\partial D$, $\mgromov{z}{w}{D}\to+\infty$ as $z,w\to p^\prime$, and $\koba_\Omega(f(o),f(z))\geq\frac12\log\frac1{\delta_D(z)}-\kappa$ for all $z\in U_0\cap D$ with $f(z)\in\mathscr U_0$.
\end{enumerate}
Then there exist neighborhoods $U$ of $p$ and $\mathscr{U}$ of $q$ such that $f(U \cap D) \subset \mathscr{U}\cap\Omega$ and $f$ extends to a continuous map $\overline f: U \cap \overline D \longrightarrow \mathscr{U} \cap \overline \Omega$.
\end{theorem}
\begin{proof}
Shrinking $\mathscr U_0$, we may assume that distinct points of $\mathscr U_0\cap\partial\Omega$ are weakly visible. Let $g(z,w)\defeq\gromov{z}{w}{o}$ in case (a) and $g(z,w)\defeq\mgromov{z}{w}{D}$ in case (b). In both cases, the two inequalities of the hypothesis give
\begin{equation}\label{E:g_inequality}
\gromov{f(z)}{f(w)}{f(o)}\geq g(z,w)-\kappa\qquad\text{for } z,w\in U_0\cap D \text{ with } f(z),f(w)\in\mathscr U_0 .
\end{equation}

{\em Step 1.} Let $p^\prime\in U_0\cap\partial D$. Then $C(f,p^\prime)\cap\mathscr U_0\subset\partial\Omega$, and it has at most one point. Indeed, if $z_n\to p^\prime$ and $f(z_n)\to\xi\in\mathscr U_0$, then $g(z_n,z_n)\to\infty$, since $g(z_n,z_n)$ is $\koba_D(o,z_n)$ in case (a) and $\frac12\log(1/\delta_D(z_n))$ in case (b), so \eqref{E:g_inequality} with $z=w=z_n$ gives $\koba_\Omega(f(o),f(z_n))\to\infty$ and $\xi\in\partial\Omega$. If $\xi\neq\eta$ belong to $C(f,p^\prime)\cap\mathscr U_0$, with $z_n,w_n\to p^\prime$, $f(z_n)\to\xi$ and $f(w_n)\to\eta$, then $g(z_n,w_n)\to\infty$ by hypothesis, and \eqref{E:g_inequality} gives $\gromov{f(z_n)}{f(w_n)}{f(o)}\to\infty$, contradicting Lemma~\ref{L:visibility_Gromov}.

{\em Step 2.} $C(f,p)=\{q\}$. Indeed, $C(f,p)$ is connected (Lemma~\ref{L:cluster}(1)) and contains $q$. If $C(f,p)\neq\{q\}$, then $q$ is not an isolated point of $C(f,p)$, so $C(f,p)$ contains a second point of $\mathscr U_0$, contradicting Step~1.

{\em Step 3.} Choose a neighborhood $\mathscr U^\prime$ of $q$ with $\overline{\mathscr U^\prime}\subset\mathscr U_0$, and, by Lemma~\ref{L:cluster}(2), a neighborhood $U\subset U_0$ of $p$ with $f(U\cap D)\subset\mathscr U^\prime$. For $p^\prime\in U\cap\partial D$, the set $C(f,p^\prime)\subset\overline{\mathscr U^\prime}$ is non-empty, since $\Omega$ is bounded, and it is a single point by Step~1. Lemma~\ref{L:cluster}(3) gives the continuous extension to $U\cap\overline D$, with values in $\mathscr U_0\cap\overline\Omega$, so the theorem holds with $\mathscr U\defeq\mathscr U_0$.
\end{proof}

\begin{proof}[Proof of Theorem~\ref{T:local_continuous}]
A partial $(1,\kappa)$-quasi-isometry is continuous and $1$-Lipschitz for the Kobayashi distances, and it satisfies the lower bound of case (a) on all of $D$. Since $D$ has a good compactification near $p$, Theorem~\ref{T:modified_local}(a) applies.
\end{proof}

\begin{remark}\label{R:local_continuous_literature}
Liu and Wang \cite[Corollary~1.5]{LW21} proved continuous extension at a cluster point of rough isometric embeddings when $D\cap U_1$ is log-type convex and $\Omega\cap U_2$ is log-type $\C$-convex, both with Dini-smooth boundary. Their method, divergence of Gromov products near $p$ and boundedness near $q$, is the one used above, and it applies to continuous rough isometric embeddings, which satisfy \eqref{E:partial_Gromov} with $3\kappa/2$ in place of $\kappa$. Hence, for continuous maps, bounded $D$ and $\Omega$, open $U_1,U_2$ and $C^{1,\Dini}$-smooth boundaries, the proof of Theorem~\ref{T:local_continuous} also gives \cite[Corollary~1.5]{LW21}. Indeed, $D\cap U_1$ is a visibility domain (Remark~\ref{R:local_visibility_examples}), and so is $\Omega\cap U_2$, since it is a bounded $\C$-convex domain with $C^{1,\Dini}$-smooth boundary which satisfies a Dini-type lower bound by \cite[Proposition~1]{NPZ11} and has upper $\frac12$-log growth by Result~\ref{R:Nikolov_Andreev} (Result~\ref{L:Goldilocks}). So $D$ is weakly visible near $p$ and $\Omega$ near $q$ (Proposition~\ref{P:visibility_localization}), and $D$ has a good compactification near $p$ (Proposition~\ref{P:localized_lower} and Lemma~\ref{L:good_points}(2)).
\end{remark}

\subsection{Proper holomorphic maps into weakly visible domains}\label{SS:proper_visible}
We now prove Theorem~\ref{T:proper_visible} by the method of Nikolov and Andreev \cite[Proposition~12]{NA17a}. Their proof combines the upper estimate of Result~\ref{R:Nikolov_Andreev} on $D$, an upper bound for the modified Gromov product on a convex target, the push-forward of a plurisubharmonic function and the Hopf lemma at Dini-smooth boundary points \cite{Wid67}. Here the upper bound near $q$ comes from weak visibility near $q$, through Theorem~\ref{T:modified_local}(b).

\begin{proof}[Proof of Theorem~\ref{T:proper_visible}]
Shrinking the neighborhood $U$ of hypothesis (1), we may assume that $\partial D$ is $C^{1,\Dini}$-smooth near every point of $U\cap\partial D$, so that $\mgromov{z}{w}{D}\to+\infty$ as $z,w\to p^\prime$ for every $p^\prime\in U\cap\partial D$ (Lemma~\ref{L:modified_product}(1)). Lemma~\ref{L:Hopf_Dini} applied to the push-forward $\rho_*$ of $\rho$ (Result~\ref{L:push_forward}) gives a neighborhood $\mathscr U_1$ of $q$ and $c\in(0,1]$ with $\rho_*\leq-c\,\delta_\Omega$ on $\mathscr U_1\cap\Omega$. Hence, for $z\in U\cap D$ with $f(z)\in\mathscr U_1$,
\[
-\delta_D(z)\leq\rho(z)\leq\rho_*(f(z))\leq-c\,\delta_\Omega(f(z)),\qquad\text{that is,}\qquad\delta_\Omega(f(z))\leq c^{-1}\delta_D(z).
\]
By Proposition~\ref{P:localized_lower}, $\Omega$ has lower $\frac12$-log growth on a neighborhood $\mathscr U_0\subset\mathscr U_1$ of $q$. Fix $o\in D$. For $z\in U\cap D$ with $f(z)\in\mathscr U_0$,
\[
\koba_\Omega(f(o),f(z))\geq\frac12\log\frac1{\delta_\Omega(f(z))}-C\geq\frac12\log\frac1{\delta_D(z)}-\frac12\log\frac1c-C .
\]
Since $f$ is continuous and $1$-Lipschitz for the Kobayashi distances, Theorem~\ref{T:modified_local}(b) gives the continuous extension near $p$. Finally, if $\Omega$ is of $m$-type near $q$, hypotheses (1)--(3) of Theorem~\ref{T:proper_Holder} hold with $s=a=1$, since $C^{1,\Dini}$-smooth boundaries are Lipschitz, and $f$ is $1/m$-H\"older continuous near $p$.
\end{proof}

\begin{remark}\label{R:proper_visible_remarks}
The modified Gromov product is used because the Hopf lemma controls $\delta_\Omega\circ f$, so no lower growth and no visibility of $D$ are assumed. The hypotheses on $\Omega$ in (2) hold, for example, if $\partial\Omega$ is $C^{1,\Dini}$-smooth near $q$ and $\Omega$ is $m$-convexifiable or log-type convex near $q$ (Proposition~\ref{P:local_visibility} and Remark~\ref{R:local_visibility_examples}). In particular, Theorem~\ref{T:proper_visible} gives back \cite[Theorem~1.7]{Ban24}, and Theorem~\ref{T:proper_Holder_general} adds the modulus $\lesssim|\log t|^{-\nu}$ there (Remark~\ref{R:proper_comparison}(3)).
\end{remark}

\begin{corollary}\label{C:proper_global}
Let $D\subset\C^d$ be a bounded domain with $C^{1,\Dini}$-smooth boundary which admits a continuous negative plurisubharmonic function $\rho\geq-C\delta_D$, and let $\Omega\subset\C^d$ be a bounded convexifiable weak visibility domain with $C^{1,\Dini}$-smooth boundary. Then every proper holomorphic map $f:D\longrightarrow\Omega$ extends to a continuous map $\overline f:\overline D\longrightarrow\overline\Omega$ with $\overline f(\overline D)=\overline\Omega$ and $\overline f(\partial D)=\partial\Omega$.
\end{corollary}
\begin{proof}
We may assume $\rho\geq-\delta_D$. For $p\in\partial D$ and $q\in C(f,p)$, Theorem~\ref{T:proper_visible} gives continuous extensions near $p$, which agree on overlaps. Since proper holomorphic maps between domains of the same dimension are surjective, $\overline f(\overline D)$ is a compact set containing $\Omega$, so $\overline f(\overline D)=\overline\Omega$ and $\overline f(\partial D)=\partial\Omega$.
\end{proof}

The hypothesis on $D$ holds for bounded convex domains with $C^{1,\Dini}$-smooth boundary ($\rho=-\delta_D$) and for bounded strongly pseudoconvex domains with $C^2$-smooth boundary. The hypothesis on $\Omega$ holds for convexifiable Gromov model domains with $C^{1,\Dini}$-smooth boundary \cite[Theorem~1.11]{BZ23}, for instance for bounded strongly pseudoconvex domains with $C^2$-smooth boundary. Corollary~\ref{C:proper_global} is a global analogue, for weak visibility targets, of the theorem of Nikolov and Andreev \cite[Proposition~12]{NA17a} on proper holomorphic maps into convex domains with Dini-smooth boundary whose boundary meets every complex tangent hyperplane only at the point of tangency.

\subsection{AI Declaration}
The results of this paper were obtained and proved by the author two and half years back. Claude was used for typesetting, for editing and shortening the text, for checking and correcting of some citations, and for correcting or completing some arguments. The author has checked all results, proofs and references and takes full responsibility for the content of the paper.

\subsection*{Data availability}
Data sharing is not applicable to this article, as no datasets were generated or analyzed during the current study.

\subsection*{Competing interests}
The author has no competing interests to declare.

\end{document}